\documentclass[11pt,a4paper,reqno]{amsart}

\usepackage[a4paper,margin=1in]{geometry}
\usepackage[utf8]{inputenc}
\usepackage[T1]{fontenc}
\usepackage{lmodern}
\usepackage{amsmath,amssymb,amsthm,mathtools}
\usepackage{enumitem}
\usepackage{cite}
\usepackage{xcolor}
\usepackage[colorlinks=true,linkcolor=blue,citecolor=blue,urlcolor=blue]{hyperref}

\numberwithin{equation}{section}
\allowdisplaybreaks[4]

\newtheorem{thm}{Theorem}[section]
\newtheorem{note}{Remark}[section]
\newtheorem{cor}{Corollary}[section]
\newtheorem{Def}{Definition}[section]
\newtheorem{lemma}{Lemma}[section]
\newtheorem{prop}{Proposition}[section]
\makeatletter
\renewcommand{\@makefntext}{\noindent\@makefnmark}
\makeatother
\begin{document}

\title[]{Invasion Forced Waves in a Delayed Predator--Prey System: A Perturbation Method, Sharp Speed Thresholds, and Front Separation}

\author[X. Chen]{Xiaoyi Chen$^{1}$}, \author[J. Wang]{Jie Wang$^{2}$}
\author[L. Zhang]{Liang Zhang$^{3,*}$}

\thanks{$^1$School of General Education, Chengdu Jincheng College, Chengdu, Sichuan 611731, China.\\
	$^2$Department of Applied Mathematics, Lanzhou University of Technology,	Lanzhou, Gansu 730050,  China.\\
	$^3$School of Mathematics and Statistics, Lanzhou University, Lanzhou, Gansu 730000, China.\\
	$^*$Corresponding author: lz@lzu.edu.cn.}
\date{}
\maketitle
\begin{abstract}
	We study forced waves for a diffusive predator--prey system in a shifting environment. The model incorporates prey stage structure and a conversion delay $\tau$, with the environmental shift affecting only the predator's conversion efficiency. The prey can establish throughout the habitat, whereas the predator has a negative net growth rate in the absence of prey. Co-invasion waves of speed $c_1$ into an empty habitat exist exactly for $c_v^* \leq c_1 < c_*(\tau)$. When prey are already established, predator-invasion waves exist exactly for $c_1\geq c_*(\tau)$. The prey threshold $c_v^*$ is independent of $\tau$, while $c_*(\tau)$ decreases strictly to zero as $\tau\to\infty$. We propose a new perturbation method for constructing co-invasion waves. The perturbation ensures the positivity of the predator component while keeping its lower solution identically zero. To rule out prey-only limits as the perturbation vanishes, we combine a uniform long-plateau estimate for the family of candidate prey-only waves with a finite-interval estimate for a delayed differential inequality. When the conversion efficiency is nonconstant, we obtain uncountably many co-invasion waves at each admissible speed, no two of which are spatial translates. As $c_1$ approaches $c_*(\tau)$ from below, the profiles converge uniformly to the prey-only state on intervals of length at least $C/\sqrt{c_*(\tau)-c_1}$ between the two fronts. We also give conditions for convergence to the prey-only or coexistence equilibrium behind both types of waves. We further extend the perturbation method to a general class of predator--prey systems, including the classical diffusive Lotka--Volterra model, and determine the exact range of admissible co-invasion speeds.
\end{abstract}
\setcounter{tocdepth}{2} 
\tableofcontents
\section{Introduction}
\hspace*{\parindent}Environmental changes such as global warming and habitat shifts are commonly modeled by reaction--diffusion equations with spatial heterogeneity moving at a constant speed. Regarding species persistence, spreading speeds, and forced waves (i.e., traveling wave solutions moving synchronously with the shifting environment), the theory for scalar equations has been systematically developed \cite{21,22,6,34,30,32}. In multi-species ecosystems, prey stage structure (such as differentiation between immature and mature stages) and predation conversion delay can significantly alter interspecific coupling and propagation mechanisms \cite{18,19,20,35}; in particular, for stage-structured predator--prey systems in a persistently favorable shifting environment, Chen et al.~\cite{3} characterized the asymptotic spreading speed of the predator and constructed predator-invasion forced waves under a bilinear functional response, and Chen et al.~\cite{5} further extended these results to general functional responses. When the predator is a specialist (having a negative net growth rate in the absence of prey), whether an established prey population is already present ahead of the invasion leads to fundamentally different propagation mechanisms: if prey is already present ahead, scarce predators can directly utilize the existing resource to reproduce; if both species co-invade an empty habitat, predator growth relies entirely on newly established prey within the wave. This naturally raises three core analytical questions: How are the exact admissible speed intervals of the two types of invasion forced waves determined and connected? How do the conversion delay and the heterogeneous shifting environment affect wave existence and multiplicity? What quantitative front separation behavior emerges between the two species as the co-invasion wave speed approaches its upper bound?

In reaction--diffusion predator--prey systems, the construction of traveling or forced waves connecting the extinction state to a positive coexistence state depends heavily on the linearized structure of the predator near extinction and on whether the environment degenerates at one end. For generalist predators (which maintain a positive intrinsic growth rate in the absence of prey), nontrivial predator lower solutions can be constructed directly to exclude degeneracy \cite{25,26,27,28,33,4}; as pointed out by Huang and Lin~\cite{28}, this construction fails when the intrinsic growth rate of the predator is negative. For waves describing predator invasion into an already established prey population, the predator possesses a positive linear growth rate at the prey-only state, and thus standard linearization and upper--lower solution methods apply \cite{29,3,5,37,39,14}. On the other hand, in deteriorating shifting environments, forced waves approaching the zero equilibrium at the unfavorable end were constructed in \cite{23,11,13,38}. In such models, the unfavorable environmental conditions ensure this limiting behavior, which allows one to take constant vectors as upper solutions and successively construct lower solutions via scalar equations. In homogeneous non-degenerate environments, Hong and Weng~\cite{15} studied an age-structured model with a nonlocal adult recruitment term; for degenerate plant--consumer systems where the consumer has zero linear growth rate at extinction, Chen et al.~\cite{16} constructed co-invasion waves, and Chen et al. \cite{17} further derived upper and lower bounds for the finite propagation-speed window in multi-species models. However, in the autonomous undelayed models treated in \cite{17,16}, the consumer has zero linear growth at extinction, whereas the predator in our model has strictly negative linear growth. The speed bounds obtained in \cite{17} leave open whether the minimal plant speed is attained and do not, in general, determine the supremum of admissible speeds. Moreover, the upper-bound exclusion in \cite{17} relies on center-manifold and Riccati comparison arguments for undelayed autonomous systems, which cannot be directly extended to specialist predator--prey systems with conversion delay and non-autonomous shifting environments.

Motivated by these works, we consider a stage-structured predator--prey reaction--diffusion system in which the shifting environment acts solely on the predation conversion rate and conversion involves a discrete time delay $\tau\ge 0$:
\begin{equation}\label{(1.1)}
	\begin{cases}
		\partial_tu=d\partial_{xx}u+k(x-c_1t)f(u(t-\tau,x)) v_1-bu, & (t,x)\in (0, \infty) \times \mathbb{R},\\
		\partial_tv_1=d_1\partial_{xx}v_1+a_0v_2-a_1v_1-a_2v_{1}^{2}-f(u)v_1,  & (t,x)\in (0, \infty) \times \mathbb{R},\\
		\partial_tv_2=d_2\partial_{xx}v_2+r_1v_1-r_2v_2,  & (t,x)\in (0, \infty) \times \mathbb{R},
	\end{cases}
\end{equation}
where $u$ denotes the predator density, $v_1$ and $v_2$ denote the densities of the two prey stages, the conversion efficiency function $k(x-c_1 t)$ shifts at speed $c_1\ge 0$, and all parameters $d, d_1, d_2, a_0, a_1$,   
$a_2, r_1, r_2, b$ are positive constants. Without loss of generality, we set $d=r_1=r_2=1$, assume $a_0>a_1$, and denote $M=(a_0-a_1)/a_2>0$. In the moving coordinate $z=c_1t-x$, $z=-\infty$ corresponds to the ahead-of-front region and $z=\infty$ corresponds to the behind-wave region. We refer to waves with left-hand limiting state $E_0=(0,0,0)$ (the extinction state) as co-invasion forced waves, and waves with left-hand limiting state $E_1=(0,M,M)$ (the prey-only state) as predator-invasion forced waves. System \eqref{(1.1)} combines three analytical obstacles simultaneously: first, the prey is persistently sustainable throughout space, while the linearized predator wave equation at $E_0$ is $\phi_1''-c_1\phi_1'-b\phi_1=0$ ($b>0$), so the standard construction of a nontrivial predator lower solution based on positive linear growth is unavailable, whereas taking the zero lower solution permits the limit to degenerate into a prey-only wave; second, the spatially heterogeneous coefficient $k(-z)$ breaks translation invariance of the wave system; third, the linearized characteristic equation at $E_1$ is transcendental whenever $c_1\tau > 0$, so classical ODE phase-plane or center-manifold techniques cannot be applied directly.

In this paper, we completely resolve these difficulties and establish a comprehensive theory of forced waves for system \eqref{(1.1)}. Under the basic hypotheses in Section 2, we first identify a common critical speed separating the two types of invasion forced waves. Specifically, a co-invasion forced wave exists if and only if $c_v^*\le c_1<c_*(\tau)$, whereas a predator-invasion forced wave exists if and only if $c_1\ge c_*(\tau)$, where $c_v^*$ is determined by the linearization of the prey subsystem at $E_0$, and $c_*(\tau)$ is the critical speed at which the characteristic equation of the predator linearized around $E_1$ in the ahead-of-front limiting environment $k(\infty)$,
\[
\Delta(\lambda,c_1):=\lambda^2-c_1\lambda-b+k(\infty)Mf'(0)e^{-\lambda c_1\tau}=0,
\]
admits a positive double root. In particular, $c_*(\tau)$ strictly decreases to zero as $\tau$ increases, so whenever $c_v^*<c_*(0)$ there exists a unique critical delay $\tau_{\mathrm{crit}}>0$ governing the opening and closing of the co-invasion speed window. To overcome the zero lower-solution degeneracy obstacle, we propose a novel perturbation method in Section 5: we add to the predator wave equation a perturbation term that is strictly positive at the zero lower solution and vanishes at the upper solution, thereby constructing a family of positive perturbed waves with left-hand limit $E_0$; when removing the perturbation, we establish a uniform long-plateau lower bound for the entire family of candidate prey-only waves and average the delayed differential inequality satisfied by the predator logarithmic derivative over this plateau, obtaining a contradiction with the strict spectral gap $\min_{\lambda\ge 0}\Delta(\lambda,c_1)>0$ for $c_1<c_*(\tau)$, which rules out degenerate limits. The perturbation method does not rely on the presence of stage structure, conversion delay, or spatial heterogeneity. In particular, it yields a complete characterization of the admissible co-invasion speeds for the classical diffusive Lotka--Volterra predator--prey system, as shown in Appendix~A. Furthermore, varying the shift of the upper and lower solutions relative to the heterogeneous environment $k(-z)$ strictly alters the ahead-of-front asymptotic coefficient, yielding uncountably many co-invasion forced waves that are pairwise non-translates of one another for each admissible speed whenever $k$ is nonconstant. For any sequence of co-invasion forced waves with speeds $c_n\to(c_*(\tau))^-$, Theorem \ref{dl2.6} reveals a quantitative front separation phenomenon. More precisely, the wave profiles converge uniformly to $E_1$ on transition intervals of length $2C/\sqrt{c_*(\tau)-c_n}$ between the prey and predator fronts, where $C>0$ is independent of the choice of wave sequence. Here, the positions of the two fronts are defined by the first crossings of fixed density thresholds, as specified in Theorem \ref{dl2.6}. Consequently, the distance between the two fronts tends to infinity. If $k(-\infty)<k(\infty)$, then in the wave variable $z=c_n t-x$, both the prey front and the entire transition interval diverge to $-\infty$. Finally, by combining persistence estimates with a Lyapunov functional, we investigate the asymptotic behavior of both types of waves as $z\to\infty$. If $f'(0)k(-\infty)M\leq b$, both types of waves converge to $E_1$. If $f'(0)k(-\infty)M>b$, the predator persists and, under the additional integrability condition \textbf{(H3)}, both types of waves converge to the positive coexistence equilibrium $E_*$. In particular, taking $k$ to be constant yields a complete speed classification of both types of traveling waves in homogeneous environments for specialist predator--prey systems.

The rest of this paper is organized as follows. Section 2 states the basic hypotheses and main results. Section 3 establishes preliminary results, including a priori bounds for bounded positive solutions and a fluctuation lemma. Section 4 investigates the existence and minimal wave speed of predator-invasion forced waves. Section 5 constructs co-invasion forced waves, determines their exact speed interval, and proves uncountable multiplicity and front separation. Section 6 analyzes the persistence and convergence of forced waves as $z\to\infty$. Section 7 discusses extensions of our method and several open problems. Finally, Appendix A outlines the general perturbation framework and applies it to a class of general predator--prey systems as well as the classical diffusive Lotka--Volterra model.

\section{Main results}
\hspace*{\parindent}By definition, a forced wave of system \eqref{(1.1)} is a bounded traveling wave solution of the form
\[
(u(t,x),v_1(t,x),v_2(t,x))=(\phi_1,\phi_2,\phi_3)(z),\quad z=c_1t-x.
\]
For any $z\in\mathbb{R}$, it follows from \eqref{(1.1)} that $(\phi_1,\phi_2,\phi_3)$ satisfies
\begin{equation}\label{(1.3)}
	\begin{cases}
		c_1 \phi_1^{\prime}(z)=\phi_1^{\prime \prime}(z)+k(-z)f(\phi_1(z-c_1\tau))\phi_2(z)-b\phi_1(z), & z \in \mathbb{R}, \\
		c_1 \phi_2^{\prime}(z)=d_1 \phi_2^{\prime \prime}(z)+a_0\phi_3(z)-a_1\phi_2(z)-a_2\phi_2^2(z)-f(\phi_1(z))\phi_2(z), & z \in \mathbb{R},\\
		c_1 \phi_3^{\prime}(z)=d_2 \phi_3^{\prime \prime}(z)+\phi_2(z)-\phi_3(z), & z \in \mathbb{R}.
	\end{cases}
\end{equation}
We make the following hypotheses:
\begin{enumerate}
	\item[\textbf{(H1)}] The function $k(\cdot)$ is continuous on $\mathbb{R}$ and satisfies
	\[k(\infty)>0,\quad 0\leq k(-\infty)\leq k(z)\leq k(\infty)<\infty.\]
	\item[\textbf{(H2)}] There exist constants $C>0$, $\rho>0$, and $K>0$ such that $k(\infty)-k(z)\leq Ce^{-\rho z}$ for all $z\geq K$.
	\item[\textbf{(H3)}] $k(-z) - k(-\infty)$ is integrable on $[0,\infty)$, i.e.,
	\[\int_{0}^{\infty}(k(-z) - k(-\infty))\,dz<\infty.\]
	\item[\textbf{(H4)}] $f$ is a nondecreasing locally Lipschitz function differentiable at $0$ such that
	\[f'(0)k(\infty)M>b,\quad 0\leq f(u)\leq uf'(0), \quad \forall u\geq 0.\]
	\item[\textbf{(H5)}] The function
	\[g(u)=\begin{cases}
		f'(0), & u=0,\\
		\dfrac{f(u)}{u}, & u>0
	\end{cases}\]
	is strictly decreasing on $[0,\infty)$ and satisfies $\lim\limits_{u\rightarrow \infty}g(u)<\frac{b}{k(\infty)M}$.
	\item[\textbf{(H6)}] $s:=\dfrac{a_0-a_1-\alpha f'(0)}{a_2}>0$, where $\alpha$ is the unique positive root of $k(\infty)Mg(u)=b$.
	\item[\textbf{(H7)}] For any $\delta_f>0$, there exist $\alpha_f>0$ and $C_f > 0$ such that
	\[0\le f'(0)u-f(u)\le C_fu^{1+\alpha_f},\quad 0\le u\le\delta_f.\]
\end{enumerate}

\begin{note}
	By hypotheses \textbf{(H4)} and \textbf{(H5)}, we have $\lim\limits_{u\rightarrow \infty}g(u)<\frac{b}{k(\infty)M}<f'(0)=g(0)$, so the equation $k(\infty)Mg(u)=b$ admits a unique positive root $\alpha$. This ensures that hypothesis \textbf{(H6)} is well posed.
\end{note}

\begin{note}
	In fact, for suitably chosen system parameters, the functions $f(u)=\frac{u}{1+u}$, $f(u)=1-e^{-u}$, and $f(u)=\ln(1+u)$ satisfy all of the hypotheses \textbf{(H4)}--\textbf{(H7)}.
\end{note}

\begin{note}
	If $f\in C^2([0,\delta_f])$, then \textbf{(H7)} holds automatically. By Taylor's formula,
	\[f(u) = f(0) + f'(0)u + \frac{1}{2}f''(\xi_u)u^2 = f'(0)u + \frac{1}{2}f''(\xi_u)u^2\]
	for some $\xi_u \in (0, u)$. Therefore,
	\[|f'(0)u - f(u)| \leq \frac{1}{2} \sup_{0 \leq \theta \leq \delta_f} |f''(\theta)| u^2.\]
	Combining this with $f(u) \leq f'(0)u$ yields
	\[0 \leq f'(0)u - f(u) \leq C_f u^2,\]
	where
	\[C_f = \frac{1}{2} \sup_{0 \leq \theta \leq \delta_f} |f''(\theta)|.\]
\end{note}

Throughout the remainder of this paper, unless otherwise stated, we always assume that \textbf{(H1)}, \textbf{(H2)}, and \textbf{(H4)}--\textbf{(H7)} hold.

Before stating our main results, we first verify the existence of a positive equilibrium of system \eqref{(1.1)} at $\infty$ under the condition $f'(0)k(-\infty)M>b$. Let
\[
h(u)=k(-\infty)f(u)\left(M-\frac{f(u)}{a_2}\right) -bu.
\]
Since $h(0)=0$ and
\[
h'(0)=\lim_{u\rightarrow 0} \frac{h(u)}{u}=k(-\infty)\lim_{u\rightarrow 0} \frac{f(u)}{u}\left( M-\frac{f(u)}{a_2} \right) -b= f'(0)k(-\infty)M-b>0,
\]
there exists $u_1>0$ such that $h(u_1)>0$. On the other hand, by hypothesis \textbf{(H6)}, we have
\begin{align*}
	h(\alpha) &= k(-\infty)f(\alpha)\left(M - \frac{f(\alpha)}{a_2}\right) - b\alpha \\
	&= k(-\infty)f(\alpha)\left(M - \frac{f(\alpha)}{a_2}\right) - k(\infty)Mf(\alpha) \\
	&= f(\alpha)\left[ (k(-\infty) - k(\infty))M - \frac{k(-\infty)f(\alpha)}{a_2} \right] < 0.
\end{align*}
By the intermediate value theorem, there exists $u^*\in (u_1,\alpha)$ such that $h(u^*)=0$. Since $u^*>0$, we have $f(u^*)>0$. Noting that any positive root of $h(u)=0$ satisfies $k(-\infty)g(u)\big(M-\frac{f(u)}{a_2}\big)=b$, and combining the monotonicity of $f$ with \textbf{(H5)}, we deduce that $h(u)=0$ has a unique positive root $u^*$. Setting $v^*=\frac{bu^*}{k(-\infty)f(u^*)}>0$, we obtain
\begin{equation}\label{(1.4)}
	k(-\infty)f(u^*)v^*=bu^*,\quad a_0-a_1-a_2v^*-f(u^*)=0.
\end{equation}
Consequently, the equilibria of system \eqref{(1.1)} at $\infty$ are
\[
E_0=(0,0,0),\quad E_1=(0,M,M),\quad E_*=(u^*,v^*,v^*),
\]
where $u^*$ and $v^*$ satisfy \eqref{(1.4)}.

Define
\[
\Delta(\lambda,c_1)=\lambda^2-c_1\lambda+f'(0)k(\infty)Me^{-\lambda c_1 \tau}-b.
\]
Similarly to \cite[Lemma~3.5]{9}, we have the following result.

\begin{lemma}\label{yl1.1}
	There exist positive constants $\lambda_*(\tau) > 0$ and $c_*(\tau) > 0$ such that
	\begin{equation}\label{(2.3)}
		\Delta(\lambda_*(\tau),c_*(\tau)) = 0, \qquad \frac{\partial \Delta}{\partial \lambda}(\lambda,c_1)\big|_{(\lambda_*(\tau),c_*(\tau))} = 0.
	\end{equation}
	Moreover,
	\begin{enumerate}
		\item[(1)] if $0\leq c_1 <c_*(\tau)$, then $\Delta(\lambda,c_1) > 0$ for all $\lambda \in [0,\infty)$;
		\item[(2)] if $c_1>c_*(\tau)$, then the equation $\Delta(\lambda,c_1) = 0$ has two positive roots $\lambda_1(c_1),\lambda_2(c_1)$ satisfying $0 < \lambda_1(c_1) < \lambda_*(\tau) < \lambda_2(c_1)$, and
		\[\Delta(\lambda,c_1)
		\begin{cases}
			> 0, & \forall \lambda \in [0,\lambda_1(c_1)) \cup (\lambda_2(c_1),\infty), \\
			< 0, & \forall \lambda \in (\lambda_1(c_1),\lambda_2(c_1)).
		\end{cases}\]
	\end{enumerate}
\end{lemma}

In the sequel, we abbreviate $c_*(\tau)$ and $\lambda_*(\tau)$ as $c_*$ and $\lambda_*$, respectively, and use the full notation only when emphasizing their dependence on the delay $\tau$. Our main results are stated as follows.

\begin{thm}\label{dl2.3}
	For $c_1\geq 0$, system \eqref{(1.1)} admits a positive forced wave $(\phi_1, \phi_2, \phi_3)$ satisfying
	\begin{equation}\label{(1.5)}
		(\phi_1, \phi_2, \phi_3)(-\infty)=E_1,\quad \liminf_{z \rightarrow \infty}\phi_i(z)>0 \quad (i=2,3)
	\end{equation}
	if and only if $c_1\geq c_*$. Moreover, when $c_1\geq c_*$, the following assertions hold:
	\begin{enumerate}
		\item[(1)] If $f'(0)k(-\infty)M\leq b$, then
		\[(\phi_1, \phi_2, \phi_3)(\infty)=E_1.\]
		\item[(2)] If $f'(0)k(-\infty)M>b$, then
		\[\liminf_{z \rightarrow \infty}\phi_1(z)>0.\]
		If in addition \textbf{(H3)} holds, then
		\[(\phi_1, \phi_2, \phi_3)(\infty)=E_*.\]
	\end{enumerate}
	On the other hand, system \eqref{(1.1)} admits no positive forced wave $(\phi_1, \phi_2, \phi_3)$ satisfying
	\[(\phi_1, \phi_2, \phi_3)(-\infty)=E_1,\quad (\phi_1, \phi_2, \phi_3)(\infty)=E_0.\]
\end{thm}

Define the linearized prey matrix
\[
A(\lambda)= \begin{pmatrix}
	d_1\lambda^2-a_1 & a_0\\
	1 & d_2\lambda^2-1
\end{pmatrix},
\]
whose principal eigenvalue is given by
\[
\rho(\lambda)= \frac{(d_1+d_2)\lambda^2-(a_1+1)+\sqrt{[(d_1-d_2)\lambda^2+1-a_1]^2+4a_0}}{2}.
\]
Direct computation shows that
\[
\rho'(\lambda)\ge\lambda\bigl(d_1+d_2-|d_1-d_2|\bigr)=2\min\{d_1,d_2\}\lambda>0,\quad \lambda>0,
\]
so $\rho$ is increasing on $[0,\infty)$, and hence
\[
\rho(\lambda)\ge \rho(0)=\frac{\sqrt{(1-a_1)^2+4a_0}-(a_1+1)}{2}=\frac{2(a_0-a_1)}{\sqrt{(1-a_1)^2+4a_0}+(a_1+1)}>0, \quad \lambda>0.
\]
From
\[
\rho(\lambda)\geq \frac{(d_1+d_2)\lambda^2-(a_1+1)+(d_1-d_2)\lambda^2+1-a_1}{2}= d_1\lambda^2-a_1,
\]
it follows that $\frac{\rho(\lambda)}{\lambda} \ge d_1\lambda-\frac{a_1}{\lambda}$, and thus $\lim\limits_{\lambda\to\infty}\frac{\rho(\lambda)}{\lambda}=\infty$. Since we also have $\lim\limits_{\lambda\to 0^+}\frac{\rho(\lambda)}{\lambda}=\infty$, there exists $\lambda_0>0$ such that
\begin{equation}\label{(2.5)}
	c_v^*=\inf_{\lambda>0}\frac{\rho(\lambda)}{\lambda}=\frac{\rho(\lambda_0)}{\lambda_0}>0.
\end{equation}

\begin{thm}\label{dl2.5}
	For $c_1\geq 0$, system \eqref{(1.1)} admits a positive forced wave $(\phi_1, \phi_2, \phi_3)$ satisfying
	\begin{equation}\label{(1.7)}
		(\phi_1, \phi_2, \phi_3)(-\infty)=E_0,\quad \liminf_{z \rightarrow \infty}\phi_i(z)>0 \quad (i=2,3)
	\end{equation}
	if and only if $c_v^*\leq c_1< c_*$. Moreover, when $c_v^*\leq c_1< c_*$, the following assertions hold:
	\begin{enumerate}
		\item[(1)] If $f'(0)k(-\infty)M\leq b$, then
		\[(\phi_1, \phi_2, \phi_3)(\infty)=E_1.\]
		\item[(2)] If $f'(0)k(-\infty)M>b$, then
		\[\liminf_{z \rightarrow \infty}\phi_1(z)>0.\]
		If in addition \textbf{(H3)} holds, then
		\[(\phi_1, \phi_2, \phi_3)(\infty)=E_*.\]
	\end{enumerate}
	On the other hand, system \eqref{(1.1)} admits no positive forced wave $(\phi_1, \phi_2, \phi_3)$ satisfying
	\[(\phi_1, \phi_2, \phi_3)(-\infty)=E_0,\quad (\phi_1, \phi_2, \phi_3)(\infty)=E_0.\]
\end{thm}

\begin{note}[Critical delay for co-invasion]
	It follows from \eqref{(2.5)} that the lower speed bound $c_v^*$ for co-invasion forced waves is independent of the conversion delay $\tau$. Fixing all parameters other than $\tau$, we deduce from \eqref{(2.3)} and the implicit function theorem that $c_*(\tau)$ is continuously differentiable in $\tau$ and
	\[\frac{dc_*(\tau)}{d\tau}=-\frac{f'(0)k(\infty)M c_*e^{-\lambda_*c_*\tau}}{1+f'(0)k(\infty)M\tau e^{-\lambda_*c_*\tau}}<0,\quad \tau\geq 0,\]
	so $c_*(\tau)$ is strictly decreasing for $\tau\ge 0$. When $\tau=0$, $\lambda_*(0)$ is a double root of $\Delta(\lambda,c_1)=0$, whence $c_*(0)=2\sqrt{f'(0)k(\infty)M-b}$. For any fixed $c>0$, since
	\[\Delta(c/2,c)=-\frac{c^2}{4}-b+f'(0)k(\infty)M e^{-c^2\tau/2}\rightarrow -\frac{c^2}{4}-b<0 \quad (\tau\to\infty),\]
	Lemma \ref{yl1.1} implies that $0<c_*(\tau)<c$ for all sufficiently large $\tau$. By the arbitrariness of $c$, we obtain $\lim\limits_{\tau\to\infty}c_*(\tau)=0$.

	Therefore, if $c_v^*<c_*(0)$, there exists a unique $\tau_{\mathrm{crit}}>0$ such that $c_*(\tau_{\mathrm{crit}})=c_v^*$. In this case, the speed interval $[c_v^*,c_*(\tau))$ for co-invasion forced waves is nonempty if and only if $0\le\tau<\tau_{\mathrm{crit}}$. If $c_v^*\ge c_*(0)$, then the speed interval for co-invasion forced waves is empty for every $\tau\ge 0$.
\end{note}

\begin{thm}\label{dl2.6}
	Fix $\tau\ge 0$ and assume $c_v^*< c_*$. Let $c_n\in[c_v^*,c_*)$ with $c_n\to (c_*)^-$, and let $\Phi^n=(u_n,v_n,w_n)$ be any positive co-invasion forced wave with speed $c_n$. Then the following statements hold:
	\begin{enumerate}
		\item[(1)] For fixed $k$, $\tau$, and $c_v^*\le c_1<c_*(\tau)$, system \eqref{(1.3)} admits uncountably many co-invasion forced waves with speed $c_1$. If $k$ is nonconstant, these waves can be chosen to be pairwise non-translates of one another.
		\item[(2)] There exists a constant $C>0$, independent of the choice of wave sequence, such that for any sequence $\{\Phi^n\}$ as above, one can choose $z_n\in\mathbb{R}$ satisfying
		\[\lim_{n\to\infty}\sup_{|z|\le L_n}\big|\Phi^n(z_n+z)-E_1\big|=0,\quad \lim_{n\to\infty}\sup_{z\le z_n+L_n}u_n(z)= 0,\]
		where $L_n=\frac{C}{\sqrt{c_*-c_n}}$.
		\item[(3)] For $0<\theta<M$ and $\delta>0$, define
		\[x_n=\inf\{z:v_n(z)\ge\theta\},\quad y_n=\inf\{z:u_n(z)\ge\delta\},\quad \inf\varnothing=\infty.\]
		Then for all sufficiently large $n$, we have $x_n\in\mathbb{R}$ and
		\[x_n\le z_n-L_n<z_n+L_n\le y_n,\quad y_n-x_n\ge 2L_n\rightarrow \infty.\]
		If $k(-\infty)<k(\infty)$, then moreover
		\[x_n\le z_n-L_n<z_n<z_n+L_n\rightarrow-\infty.\]
	\end{enumerate}
\end{thm}

\section{Preliminaries}
\begin{lemma}\label{yl3.5}
	If system \eqref{(1.3)} admits a bounded positive solution $(\phi_1,\phi_2,\phi_3)$, then
	\[\phi_1(z)\leq \alpha,\quad \phi_2(z)\leq M,\quad \phi_3(z)\leq M,\quad z\in \mathbb{R}.\]
\end{lemma}
\begin{proof}
	Let $w\in C^2(\mathbb{R})$ be bounded, and define
	\[F_n(z)=w(z)-\frac{1}{n}\sqrt{1+z^2}.\]
	Since $w(z)$ is bounded, we have $F_n(z)\to-\infty$ as $|z|\to\infty$, so $F_n$ attains its maximum at some point $z_n\in\mathbb{R}$. For any $\xi\in\mathbb{R}$, we have
	\[w(\xi)-\frac{1}{n} \sqrt{1+\xi^2}\leq w(z_n)-\frac{1}{n} \sqrt{1+z_n^2}\leq w(z_n).\]
	Taking the limit inferior as $n\to\infty$ yields
	\[w(\xi)\leq \liminf_{n\to\infty}w(z_n) \leq \limsup_{n\to\infty} w(z_n)\leq \sup_{z\in\mathbb{R}}w(z).\]
	By the arbitrariness of $\xi$, we obtain
	\[\sup_{z\in\mathbb{R}}w(z)=\lim_{n \rightarrow \infty}w(z_n).\]
	By the necessary conditions for a local maximum, $F_n'(z_n)=0$ and $F_n''(z_n)\leq 0$, that is,
	\[|w'(z_n)|=\left|\frac{z_n}{n \sqrt{1+z_n^2}}\right| \leq \frac{1}{n},\quad w''(z_n) \leq \frac{1}{n(1+z_n^2)^{3/2}} \leq \frac{1}{n}.\]

	Applying the above argument to $\phi_i$ ($i=1,2,3$), there exist sequences $\{z_n^{(i)}\}$ such that
	\[\sup_{z\in\mathbb{R}}\phi_i(z)=\lim_{n \rightarrow \infty}\phi_i(z_n^{(i)}),\quad |\phi_i'(z_n^{(i)})|\leq \frac{1}{n},\quad \phi_i''(z_n^{(i)}) \leq \frac{1}{n}.\]
	Evaluating the $\phi_3$-equation of \eqref{(1.3)} at $z_n^{(3)}$ gives
	\begin{align*}
		0 = d_2\phi_3''(z_n^{(3)})-c_1\phi_3'(z_n^{(3)})+\phi_2(z_n^{(3)})-\phi_3(z_n^{(3)})
		&\le d_2\phi_3''(z_n^{(3)})+c_1\left|\phi_3'(z_n^{(3)})\right|+\phi_2(z_n^{(3)})-\phi_3(z_n^{(3)})\\
		&\le \frac{d_2+c_1}{n}+\sup_{z\in\mathbb{R}}\phi_2(z)-\phi_3(z_n^{(3)}).
	\end{align*}
	Letting $n\to\infty$ gives $\sup_{z\in\mathbb{R}}\phi_3(z)\leq\sup_{z\in\mathbb{R}}\phi_2(z)$. Evaluating the $\phi_2$-equation of \eqref{(1.3)} at $z_n^{(2)}$ yields
	\begin{align*}
		0&= d_1\phi_2''(z_n^{(2)})-c_1\phi_2'(z_n^{(2)})+a_0\phi_3(z_n^{(2)})-a_1\phi_2(z_n^{(2)})-a_2\phi_2^2(z_n^{(2)})-f\bigl(\phi_1(z_n^{(2)})\bigr)\phi_2(z_n^{(2)})\\
		&\le \frac{d_1+c_1}{n}+a_0\sup_{z\in\mathbb{R}}\phi_3(z)-a_1\phi_2(z_n^{(2)})-a_2\phi_2^2(z_n^{(2)})\\
		&\le \frac{d_1+c_1}{n}+a_0\sup_{z\in\mathbb{R}}\phi_2(z)-a_1\phi_2(z_n^{(2)})-a_2\phi_2^2(z_n^{(2)}).
	\end{align*}
	Letting $n\to\infty$, we obtain $\sup_{z\in\mathbb{R}}\phi_2(z)\bigl(a_0-a_1-a_2\sup_{z\in\mathbb{R}}\phi_2(z)\bigr)\geq 0$, and hence $\sup_{z\in\mathbb{R}}\phi_3(z)\le\sup_{z\in\mathbb{R}}\phi_2(z)\le M$. Thus $\phi_i(z)\leq M$ for all $z\in \mathbb{R}$ and $i=2,3$. Evaluating the $\phi_1$-equation of \eqref{(1.3)} at $z_n^{(1)}$ gives
	\begin{align*}
		0&=\phi_1''(z_n^{(1)})-c_1 \phi_1'(z_n^{(1)})+k(-z_n^{(1)})f(\phi_1(z_n^{(1)}-c_1\tau))\phi_2(z_n^{(1)})-b\phi_1(z_n^{(1)})\\
		&\leq \frac{1+c_1}{n}+k(\infty)Mf\big(\sup_{z\in\mathbb{R}}\phi_1(z)\big)-b\phi_1(z_n^{(1)}).
	\end{align*}
	Letting $n\to\infty$, we have $k(\infty)Mf\big(\sup_{z\in\mathbb{R}}\phi_1(z)\big)-b\sup_{z\in\mathbb{R}}\phi_1(z)\geq 0$. If $\sup_{z\in\mathbb{R}}\phi_1(z)=0$, then clearly $\sup_{z\in\mathbb{R}}\phi_1(z)<\alpha$. If $\sup_{z\in\mathbb{R}}\phi_1(z)>0$, then $g\big(\sup_{z\in\mathbb{R}}\phi_1(z)\big)\geq \frac{b}{k(\infty)M}=g(\alpha)$. Since $g$ is strictly decreasing, it follows that $\sup_{z\in\mathbb{R}}\phi_1(z)\leq \alpha$, and hence $\phi_1(z)\leq \alpha$ for all $z\in \mathbb{R}$.
\end{proof}

\begin{lemma}\label{yl4.5}
	Let $w \in C^2(\mathbb{R})$ be a bounded positive function satisfying $d_0 w'' - c w' - \ell w \leq 0$ on $\mathbb{R}$ with $d_0, \ell > 0$ and $c \in \mathbb{R}$. Then
	\[\lambda_- \leq \frac{w'(z)}{w(z)} \leq \lambda_+, \qquad z \in \mathbb{R},\]
	where $\lambda_- < 0 < \lambda_+$ are the two roots of $d_0 \lambda^2 - c\lambda - \ell = 0$.
\end{lemma}
\begin{proof}
	Let $L(z) = w'(z) - \lambda_+ w(z)$. Then $w''(z) = L'(z) + \lambda_+ L(z) + \lambda_+^2 w(z)$. By $d_0 \lambda_+^2 - c\lambda_+ - \ell = 0$ and $d_0(\lambda_+ + \lambda_-) = c$, we have
	\begin{align*}
		0\geq{}&d_0 w''(z) - c w'(z) - \ell w(z)\\
		={}& d_0\big[L'(z) + \lambda_+ L(z) + \lambda_+^2 w(z)\big] - c\big(L(z) + \lambda_+ w(z)\big) - \ell w(z)\\
		={}& d_0 L'(z) + (d_0 \lambda_+ - c)L(z) + (d_0 \lambda_+^2 - c\lambda_+ - \ell)w(z)\\
		={}& d_0 L'(z) + (d_0 \lambda_+ - c)L(z)\\
		={}& d_0 L'(z) - d_0 \lambda_- L(z).
	\end{align*}
	Since $d_0 > 0$, it follows that $(e^{-\lambda_- z} L(z))' \leq 0$. Suppose to the contrary that there exists $\bar{z} \in \mathbb{R}$ such that $L(\bar{z}) > 0$. Then for all $z < \bar{z}$, we have $e^{-\lambda_- z} L(z) \geq e^{-\lambda_- \bar{z}} L(\bar{z})$, i.e., $L(z) \geq L(\bar{z}) e^{\lambda_-(z-\bar{z})}$, and hence
	\[w'(z) = \lambda_+ w(z) + L(z) \geq L(\bar{z}) e^{\lambda_-(z-\bar{z})}, \qquad z < \bar{z}.\]
	Integrating the above inequality over $[Z, \bar{z}]$, we obtain
	\[w(\bar{z}) - w(Z) = \int_Z^{\bar{z}} w'(s)\,ds \geq L(\bar{z})\int_Z^{\bar{z}} e^{\lambda_-(s-\bar{z})}\,ds = \frac{L(\bar{z})}{-\lambda_-}\left[e^{\lambda_-(Z-\bar{z})} - 1\right].\]
	Since $\lambda_- < 0$ and $L(\bar{z}) > 0$, letting $Z \to -\infty$, we see that the right-hand side tends to $\infty$ while the left-hand side remains bounded, which is a contradiction. Hence $L(z) \leq 0$, that is, $w'(z)/w(z) \leq \lambda_+$ for all $z \in \mathbb{R}$.
	
	Similarly, let $\widetilde{L}(z) = w'(z) - \lambda_- w(z)$. By the same computation, we obtain $d_0 \widetilde{L}'(z) - d_0 \lambda_+ \widetilde{L}(z) \leq 0$, which implies $(e^{-\lambda_+ z}\widetilde{L}(z))' \leq 0$. Suppose to the contrary that there exists $\tilde{z} \in \mathbb{R}$ such that $\widetilde{L}(\tilde{z}) < 0$. Then $\widetilde{L}(z) \leq \widetilde{L}(\tilde{z}) e^{\lambda_+(z-\tilde{z})}$ for all $z > \tilde{z}$. Since $\lambda_- < 0$ and $w(z) > 0$, we have
	\[w'(z) = \lambda_- w(z) + \widetilde{L}(z) \leq \widetilde{L}(\tilde{z}) e^{\lambda_+(z-\tilde{z})}, \qquad z > \tilde{z}.\]
	Integrating the above inequality over $[\tilde{z}, Z]$, we deduce that
	\[w(Z) - w(\tilde{z}) = \int_{\tilde{z}}^Z w'(s)\,ds \leq \widetilde{L}(\tilde{z})\int_{\tilde{z}}^Z e^{\lambda_+(s-\tilde{z})}\,ds = \frac{\widetilde{L}(\tilde{z})}{\lambda_+}\left[e^{\lambda_+(Z-\tilde{z})} - 1\right].\]
	Since $\lambda_+ > 0$ and $\widetilde{L}(\tilde{z}) < 0$, letting $Z \to \infty$, we see that the right-hand side tends to $-\infty$ while the left-hand side remains bounded, which is a contradiction. Therefore, $\widetilde{L}(z) \geq 0$, that is, $w'(z)/w(z) \geq \lambda_-$ for all $z \in \mathbb{R}$.
\end{proof}
    For any bounded positive solution $(\phi_1, \phi_2, \phi_3)$ of \eqref{(1.3)}, fix $\ell > \max\{b, a_1 + a_2 M + \alpha f'(0), 1\}$ and set $\mu_1 = 1$, $\mu_2 = d_1$, $\mu_3 = d_2$. It follows from Lemma \ref{yl3.5} and \eqref{(1.3)} that
    \begin{align*}
    	\mu_1\phi_1'' - c_1\phi_1' - \ell\phi_1 ={}& -\big[k(-z)f(\phi_1(z - c_1\tau))\phi_2 + (\ell - b)\phi_1\big] \leq 0,\\
    	\mu_2\phi_2'' - c_1\phi_2' - \ell\phi_2 ={}& -\big[a_0\phi_3 + \big(\ell - a_1 - a_2\phi_2 - f(\phi_1)\big)\phi_2\big] \leq 0,\\
    	\mu_3\phi_3'' - c_1\phi_3' - \ell\phi_3 ={}& -\big[\phi_2 + (\ell - 1)\phi_3\big] \leq 0.
    \end{align*}
    For $i = 1, 2, 3$, let $\lambda_i^- < 0 < \lambda_i^+$ be the two roots of $\mu_i\lambda^2 - c_1\lambda - \ell = 0$. Taking $\Lambda = \max\limits_{i=1,2,3}\{\lambda_i^+ - \lambda_i^-\}$, we obtain from Lemma~\ref{yl4.5} that
    \begin{equation}\label{(3.1)}
    	\left|\frac{\phi_i'(z)}{\phi_i(z)}\right| \leq \Lambda, \qquad z \in \mathbb{R}, \quad i = 1, 2, 3.
    \end{equation}
    \hspace*{\parindent}For convenience in the subsequent analysis, we introduce the following fluctuation lemma.

\begin{lemma}\label{yl4.7}
	Let $w\in C^2(\mathbb{R})$ be bounded. Then
	\begin{enumerate}
		\item[(1)] there exists a sequence $\{\xi_n\}$ such that
		\[\lim_{n\to\infty} \xi_n=\infty,\quad \lim_{n\to\infty} w(\xi_n)=\limsup_{z\to\infty} w(z),\quad \lim_{n \rightarrow \infty}w'(\xi_n)= 0,\quad \limsup_{n \rightarrow \infty} w''(\xi_n)\leq 0;\]
		\item[(2)] there exists a sequence $\{\zeta_n\}$ such that
		\[\lim_{n\to\infty} \zeta_n=\infty,\quad \lim_{n\to\infty} w(\zeta_n)=\liminf_{z\to\infty} w(z),\quad \lim_{n \rightarrow \infty}w'(\zeta_n)= 0,\quad \liminf_{n \rightarrow \infty} w''(\zeta_n)\geq 0.\]
	\end{enumerate}
\end{lemma}
\begin{proof}
	(1) Assume $|w(z)|\leq K$ for all $z\in\mathbb{R}$, where $K>0$. Let $L:=\limsup_{z\to\infty} w(z)$. Passing to a subsequence if necessary, we may assume that there exists $\{z_n\}$ such that
	\[z_n>2K n,\quad z_n\to \infty,\quad w(z_n)\to L \quad (n\to\infty).\]
	Define
	\[\varphi_n(z)=w(z)-\frac{(z-z_n)^2}{n}.\]
	Since $w$ is bounded and $-\frac{(z-z_n)^2}{n}\to -\infty$ as $|z|\to \infty$, $\varphi_n$ attains its maximum on $\mathbb{R}$ at some point $\xi_n$. Thus,
	\[w(z_n)\leq w(\xi_n)-\frac{(\xi_n-z_n)^2}{n}\leq w(\xi_n).\]
	Consequently, $w(z_n)\leq w(\xi_n)$ and
	\begin{gather*}
		\frac{(\xi_n-z_n)^2}{n^2}\leq\frac{w(\xi_n)-w(z_n)}{n}\leq\frac{2K}{n}\to 0\quad (n\to\infty),\\
		\xi_n\ge z_n-\sqrt{\left( w(\xi_n)-w(z_n) \right) n}\geq 2K n-\sqrt{2K n}.
	\end{gather*}
	Hence, as $n\to\infty$, we have $\frac{\xi_n-z_n}{n}\to 0$ and $\xi_n\to\infty$, which implies $\lim_{n\to\infty} w(\xi_n)=L$. Since $\xi_n$ is a maximum point of $\varphi_n$, we have $\varphi_n'(\xi_n)=0$ and $\varphi_n''(\xi_n)\leq 0$, i.e.,
	\[w'(\xi_n)=\frac{2(\xi_n-z_n)}{n},\quad w''(\xi_n)\leq \frac{2}{n}.\]
	Taking the limit and the limit superior, respectively, yields
	\[\lim_{n \rightarrow \infty}w'(\xi_n)= 0,\quad \limsup_{n \rightarrow \infty} w''(\xi_n)\leq 0.\]

	(2) Let $\ell:=\liminf_{z\to\infty} w(z)$. Passing to a subsequence if necessary, there exists $\{z_n\}$ such that
	\[z_n>2K n,\quad z_n\to \infty,\quad w(z_n)\to \ell \quad (n\to\infty).\]
	Defining
	\[\varphi_n(z)=-w(z)-\frac{(z-z_n)^2}{n},\]
	the remaining argument is analogous to (1) and yields a sequence $\{\zeta_n\}$ satisfying
	\[\lim_{n\to\infty} \zeta_n=\infty,\quad \lim_{n\to\infty} w(\zeta_n)=\liminf_{z\to\infty} w(z),\quad \lim_{n \rightarrow \infty}w'(\zeta_n)= 0,\quad \liminf_{n \rightarrow \infty} w''(\zeta_n)\geq 0.\]
	This completes the proof.
\end{proof}

\section{Forced waves for predator invasion}
\subsection{Existence of predator-invasion forced waves}
\hspace*{\parindent}To establish the existence of forced waves, we first introduce the definition of upper and lower solutions for system \eqref{(1.3)}.

\begin{Def}
	Bounded continuous functions $(\overline{\phi}_1, \overline{\phi}_2, \overline{\phi}_3)$ and $(\underline{\phi}_1, \underline{\phi}_2, \underline{\phi}_3)$ are called a pair of upper and lower solutions of system \eqref{(1.3)} if $0 \leq \underline{\phi}_i\leq \overline{\phi}_i (i=1,2,3)$ and
	\begin{align}
		\mathcal{U}_1(z):&=\overline{\phi}_1''(z)-c_1 \overline{\phi}_1'(z)+ k(-z)f(\overline{\phi}_1(z-c_1\tau))\overline{\phi}_2(z)-b\overline{\phi}_1(z)\leq 0,\label{(4.1)}\\
		\mathcal{U}_2(z):&=d_1 \overline{\phi}_2''(z)-c_1 \overline{\phi}_2'(z)+a_0\overline{\phi}_3(z)-a_1\overline{\phi}_2(z)-a_2\overline{\phi}_2^2(z)-f(\underline{\phi}_1(z))\overline{\phi}_2(z)\leq 0,\label{(4.2)}\\
		\mathcal{U}_3(z):&=d_2 \overline{\phi}_3''(z)-c_1 \overline{\phi}_3'(z)+\overline{\phi}_2(z)-\overline{\phi}_3(z)\leq 0,\label{(4.3)}\\
		\mathcal{L}_1(z):&=\underline{\phi}_1''(z)-c_1 \underline{\phi}_1'(z)+ k(-z)f(\underline{\phi}_1(z-c_1\tau))\underline{\phi}_2(z)-b\underline{\phi}_1(z)\geq 0,\label{(4.4)}\\
		\mathcal{L}_2(z):&=d_1 \underline{\phi}_2''(z)-c_1 \underline{\phi}_2'(z)+a_0\underline{\phi}_3(z)-a_1\underline{\phi}_2(z)-a_2\underline{\phi}_2^2(z)-f(\overline{\phi}_1(z))\underline{\phi}_2(z)\geq 0,\label{(4.5)}\\
		\mathcal{L}_3(z):&=d_2 \underline{\phi}_3''(z)-c_1 \underline{\phi}_3'(z)+\underline{\phi}_2(z)-\underline{\phi}_3(z)\geq 0 \label{(4.6)}
	\end{align}
	hold on $\mathbb{R}\setminus E$, where $E$ is a finite subset of $\mathbb{R}$.
\end{Def}

Using upper and lower solutions, we have the following existence lemma for forced waves.

\begin{lemma}\label{yl4.1}
	Given $c_1>0$, if $(\overline{\phi}_1, \overline{\phi}_2, \overline{\phi}_3)$ and $(\underline{\phi}_1, \underline{\phi}_2, \underline{\phi}_3)$ form a pair of upper and lower solutions of system \eqref{(1.3)} satisfying
	\[\overline{\phi}_i'(z-) \geq \overline{\phi}_i'(z+),\quad \underline{\phi}_i'(z-) \leq \underline{\phi}_i'(z+),\quad z\in E,\ i=1,2,3,\]
	then \eqref{(1.3)} admits a solution $(\phi_1,\phi_2,\phi_3)$ satisfying
	\[\underline{\phi}_i(z) \leq \phi_i(z) \leq \overline{\phi}_i(z),\quad z\in \mathbb{R},\ i=1,2,3.\]
\end{lemma}

Since the proof of Lemma \ref{yl4.1} is standard and is based primarily on Schauder's fixed point theorem, we omit it here and refer the reader to \cite{10,12}.

When $c_1> c_*$, by Lemma \ref{yl1.1}, the equation $\Delta(\lambda,c_1) = 0$ admits two positive roots $\lambda_1,\lambda_2$ satisfying $0 < \lambda_1< \lambda_2$. In view of hypothesis \textbf{(H2)}, choosing $C'>C$ sufficiently large yields
\begin{equation}\label{(4.15)}
	k(\infty)-k(z)\leq C'e^{-\rho z},\quad \forall z\geq 0.
\end{equation}
Take $\delta_f=\alpha$ and define
\begin{align*}
	&\overline{\phi}_1(z)=\min\{e^{\lambda_1z},\alpha\},\quad \overline{\phi}_2(z)=\overline{\phi}_3(z)=M,\\
	&\underline{\phi}_1(z)=\max\{e^{\lambda_1z}-qe^{\eta\lambda_1z},0\},\quad \underline{\phi}_2(z)= \underline{\phi}_3(z)=\max\{s,M-pe^{\lambda z}\},
\end{align*}
where $\lambda,\eta,p,q$ satisfy
\begin{align*}
	& 0 <\lambda \leq \min \left\{\frac{c_1}{d_1}, \frac{c_1}{d_2},\lambda_1\right\}, \\
	& 1< \eta <\min \left\{\frac{\lambda_2}{\lambda_1},1+\alpha_f,1+\frac{\rho}{\lambda_1},1+\frac{\lambda}{\lambda_1}\right\}, \\
	& p >\max\left\{M,\frac{f'(0)}{a_2}\right\},\\
	& q>\max\left\{1,\alpha^{1-\eta},-\frac{k(\infty)MC_f+pf'(0) k(\infty) +C'f'(0) M}{\Delta(\eta \lambda_1,c_1)}\right\}.
\end{align*}
It follows from \eqref{(4.15)} that
\begin{equation}\label{(4.7)}
	k(-z)-k(\infty)\geq -C'e^{(\eta-1)\lambda_1 z},\quad \forall z\leq 0.
\end{equation}

Based on the existence result in Lemma \ref{yl4.1}, we obtain the following lemma.

\begin{lemma}\label{yl4.2}
	Assume $c_1> c_*$. Then system \eqref{(1.3)} admits a positive solution $(\phi_1,\phi_2,\phi_3)$ satisfying
	\[\underline{\phi}_1(z) \leq \phi_1(z) \leq \overline{\phi}_1(z),\quad \underline{\phi}_2(z) \leq \phi_2(z) \leq \overline{\phi}_2(z),\quad \underline{\phi}_3(z) \leq \phi_3(z) \leq \overline{\phi}_3(z),\quad z\in \mathbb{R},\]
	and
	\[(\phi_1, \phi_2, \phi_3)(-\infty)=E_1.\]
\end{lemma}
\begin{proof}
	For $z>\frac{1}{\lambda_1}\ln \alpha$, we have $\overline{\phi}_1(z)=\alpha$. Since $f$ is nondecreasing, we obtain
	\begin{align*}
		\mathcal{U}_1(z) &= \overline{\phi}_1''(z) - c_1 \overline{\phi}_1'(z) + k(-z)f(\overline{\phi}_1(z - c_1\tau))\overline{\phi}_2(z) - b\overline{\phi}_1(z) \\
		&\leq k(-z)f(\alpha)M - b\alpha = (k(-z) - k(\infty))Mf(\alpha) \leq 0,
	\end{align*}
	so \eqref{(4.1)} holds for $z>\frac{1}{\lambda_1}\ln \alpha$. For $z<\frac{1}{\lambda_1}\ln \alpha$, we have $\overline{\phi}_1(z)=e^{\lambda_1z}$, and combining this with $\Delta(\lambda_1,c_1) = 0$ yields
	\begin{align*}
		\mathcal{U}_1(z) &= \overline{\phi}_1''(z) - c_1 \overline{\phi}_1'(z) + k(-z)f(\overline{\phi}_1(z - c_1\tau))\overline{\phi}_2(z) - b\overline{\phi}_1(z) \\
		&= (\lambda_1^2 - c_1\lambda_1 - b)e^{\lambda_1 z} + k(-z)f(e^{\lambda_1(z - c_1\tau)})M \\
		&= -f'(0)k(\infty)Me^{\lambda_1(z - c_1\tau)} + k(-z)f(e^{\lambda_1(z - c_1\tau)})M \\
		&\leq -f'(0)k(\infty)Me^{\lambda_1(z - c_1\tau)} + k(-z)f'(0)e^{\lambda_1(z - c_1\tau)}M \leq 0.
	\end{align*}
	By the definition of $\overline{\phi}_1$, it is not differentiable at $\frac{1}{\lambda_1}\ln \alpha$, and thus \eqref{(4.1)} holds for all $z\ne \frac{1}{\lambda_1}\ln \alpha$.

	Since $\overline{\phi}_2=M=\frac{a_0-a_1}{a_2}$, we have
	\[d_1 \overline{\phi}_2''(z)-c_1 \overline{\phi}_2'(z)+a_0\overline{\phi}_3(z)-a_1\overline{\phi}_2(z)-a_2\overline{\phi}_2^2(z)-f(\underline{\phi}_1(z))\overline{\phi}_2(z)=-f(\underline{\phi}_1(z))M\leq 0,\]
	so \eqref{(4.2)} holds for all $z\in\mathbb{R}$. Since $\overline{\phi}_2=\overline{\phi}_3=M$, \eqref{(4.3)} obviously holds for all $z\in\mathbb{R}$.

	For $z>\frac{1}{(\eta-1)\lambda_1}\ln \frac{1}{q}$, we clearly have $\mathcal{L}_1(z)\geq 0$. For $z<\frac{1}{(\eta-1)\lambda_1}\ln \frac{1}{q}$, using $\underline{\phi}_2(z)\geq M-pe^{\lambda z}$ ($z\in\mathbb{R}$), \eqref{(4.7)}, \textbf{(H7)}, and the choice of $\lambda_1,\eta,q$, we deduce that
	\begin{align*}
		\mathcal{L}_1(z) ={}& \underline{\phi}_1''(z) - c_1 \underline{\phi}_1'(z) + k(-z)f(\underline{\phi}_1(z - c_1\tau))\underline{\phi}_2(z) - b\underline{\phi}_1(z) \\
		={}& (\lambda_1^2 - c_1\lambda_1 - b)e^{\lambda_1 z} - q(\eta^2\lambda_1^2 - c_1\eta\lambda_1 - b)e^{\eta\lambda_1 z} + k(-z)f(\underline{\phi}_1(z - c_1\tau))\underline{\phi}_2(z) \\
		={}& \Delta(\lambda_1, c_1)e^{\lambda_1 z} - q\Delta(\eta\lambda_1, c_1)e^{\eta\lambda_1 z} + k(-z)f(\underline{\phi}_1(z - c_1\tau))\underline{\phi}_2(z) - f'(0)k(\infty)M\underline{\phi}_1(z - c_1\tau) \\
		={}& -q\Delta(\eta\lambda_1, c_1)e^{\eta\lambda_1 z} + k(\infty)f(\underline{\phi}_1(z - c_1\tau))\underline{\phi}_2(z) - f'(0)k(\infty)M\underline{\phi}_1(z - c_1\tau) \\
		{}& + (k(-z) - k(\infty))f(\underline{\phi}_1(z - c_1\tau))\underline{\phi}_2(z) \\
		\geq{}& -q\Delta(\eta\lambda_1, c_1)e^{\eta\lambda_1 z} + k(\infty)f(\underline{\phi}_1(z - c_1\tau))(M - pe^{\lambda z}) - f'(0)k(\infty)M\underline{\phi}_1(z - c_1\tau) \\
		{}& + (k(-z) - k(\infty))f(\underline{\phi}_1(z - c_1\tau))\underline{\phi}_2(z) \\
		={}& -q\Delta(\eta\lambda_1, c_1)e^{\eta\lambda_1 z} + k(\infty)M[f(\underline{\phi}_1(z - c_1\tau)) - f'(0)\underline{\phi}_1(z - c_1\tau)]  \\
		{}& - pk(\infty)e^{\lambda z}f(\underline{\phi}_1(z - c_1\tau))+ (k(-z) - k(\infty))f(\underline{\phi}_1(z - c_1\tau))\underline{\phi}_2(z) \\
		\geq{}& -q\Delta(\eta\lambda_1, c_1)e^{\eta\lambda_1 z} - k(\infty)MC_f \underline{\phi}_1^{1+\alpha_f}(z - c_1\tau) - pk(\infty)e^{\lambda z}f'(0)\underline{\phi}_1(z - c_1\tau) \\
		{}& + (k(-z) - k(\infty))f(\underline{\phi}_1(z - c_1\tau))\underline{\phi}_2(z) \\
		\geq{}& -q\Delta(\eta\lambda_1, c_1)e^{\eta\lambda_1 z} - k(\infty)MC_f e^{-(1+\alpha_f)\lambda_1 c_1 \tau} e^{(1+\alpha_f)\lambda_1 z} - pf'(0)k(\infty)e^{-\lambda_1 c_1 \tau}e^{(\lambda + \lambda_1)z} \\
		{}& - C'f'(0)e^{(\eta - 1)\lambda_1 z} \underline{\phi}_1(z - c_1\tau)\underline{\phi}_2(z) \\
		\geq{}& -q\Delta(\eta\lambda_1, c_1)e^{\eta\lambda_1 z} - k(\infty)MC_f e^{-(1+\alpha_f)\lambda_1 c_1 \tau} e^{(1+\alpha_f)\lambda_1 z} - pf'(0)k(\infty)e^{-\lambda_1 c_1 \tau}e^{(\lambda + \lambda_1)z} \\
		{}& - C'f'(0)Me^{-\lambda_1 c_1 \tau}e^{\eta\lambda_1 z} \\
		\geq{}& e^{\eta\lambda_1 z} \big[ -q\Delta(\eta\lambda_1, c_1) - k(\infty)MC_f - pf'(0)k(\infty) - C'f'(0)M \big] \geq 0.
	\end{align*}
	Hence \eqref{(4.4)} holds for all $z\ne \frac{1}{(\eta-1)\lambda_1}\ln \frac{1}{q}$.

	For $z>\frac{1}{\lambda}\ln\frac{M-s}{p}$, we have $\underline{\phi}_2(z)=\underline{\phi}_3(z)=s$, and thus
	\begin{align*}
		\mathcal{L}_2(z)={}&d_1 \underline{\phi}_2''(z)-c_1 \underline{\phi}_2'(z)+a_0\underline{\phi}_3(z)-a_1\underline{\phi}_2(z)-a_2\underline{\phi}_2^2(z)-f(\overline{\phi}_1(z))\underline{\phi}_2(z)\\
		={}&a_0 s-a_1 s-a_2 s^2-f(\overline{\phi}_1(z))s
		\geq a_0 s-a_1 s-a_2 s^2-f'(0)\alpha s=0,
	\end{align*}
	so \eqref{(4.5)} holds for $z>\frac{1}{\lambda}\ln\frac{M-s}{p}$. For $z<\frac{1}{\lambda}\ln\frac{M-s}{p}$, using $a_2M=a_0-a_1$ and the choice of $p,\lambda$, we obtain
	\begin{align*}
		\mathcal{L}_2(z)={}&d_1 \underline{\phi}_2''(z)-c_1 \underline{\phi}_2'(z)+a_0\underline{\phi}_3(z)-a_1\underline{\phi}_2(z)-a_2\underline{\phi}_2^2(z)-f(\overline{\phi}_1(z))\underline{\phi}_2(z)\\
		={}&-p(d_1 \lambda^2-c_1 \lambda) e^{\lambda z}+(M-p e^{\lambda z})\big[a_0-a_1-a_2(M-p e^{\lambda z})-f(\overline{\phi}_1(z))\big] \\
		\geq{}& p \lambda(c_1-d_1 \lambda) e^{\lambda z}+(M-p e^{\lambda z})(a_2 p e^{\lambda z}-f'(0) \overline{\phi}_1(z)) \\
		\geq{}& p \lambda(c_1-d_1 \lambda) e^{\lambda z}+(M-p e^{\lambda z})(a_2 p e^{\lambda z}-f'(0) e^{\lambda_1 z}) \\
		\geq{}& p \lambda(c_1-d_1 \lambda) e^{\lambda z}+(M-p e^{\lambda z})(a_2 p e^{\lambda z}-f'(0) e^{\lambda z}) \\
		={}&\big[p \lambda(c_1-d_1 \lambda)+(M-p e^{\lambda z})(a_2 p-f'(0))\big] e^{\lambda z} \geq 0.
	\end{align*}
	Therefore \eqref{(4.5)} holds for all $z\ne \frac{1}{\lambda}\ln\frac{M-s}{p}$.

	For $z> \frac{1}{\lambda}\ln\frac{M-s}{p}$, we have $\underline{\phi}_2(z)=\underline{\phi}_3(z)=s$, so \eqref{(4.6)} clearly holds. For $z<\frac{1}{\lambda}\ln\frac{M-s}{p}$, we have $\underline{\phi}_2(z)=\underline{\phi}_3(z)=M-pe^{\lambda z}$, and by the choice of $\lambda$,
	\[d_2 \underline{\phi}_3''(z)-c_1 \underline{\phi}_3'(z)+\underline{\phi}_2(z)-\underline{\phi}_3(z)=p\lambda(c_1-d_2\lambda)e^{\lambda z}\geq 0.\]
	Thus \eqref{(4.6)} holds for all $z\ne \frac{1}{\lambda}\ln\frac{M-s}{p}$.

	Clearly $\underline{\phi}_i\leq \overline{\phi}_i$ for $i=1,2,3$. Hence the above verification shows that $(\overline{\phi}_1, \overline{\phi}_2, \overline{\phi}_3)$ and $(\underline{\phi}_1, \underline{\phi}_2, \underline{\phi}_3)$ form a pair of upper and lower solutions of system \eqref{(1.3)}. By Lemma \ref{yl4.1}, there exists a solution $(\phi_1,\phi_2,\phi_3)$ satisfying
	\[\underline{\phi}_1(z) \leq \phi_1(z) \leq \overline{\phi}_1(z),\quad \underline{\phi}_2(z) \leq \phi_2(z) \leq \overline{\phi}_2(z),\quad \underline{\phi}_3(z) \leq \phi_3(z) \leq \overline{\phi}_3(z),\quad z\in \mathbb{R}.\]
	Letting $z\rightarrow -\infty$ yields
	\[\lim_{z \rightarrow-\infty}(\phi_1(z), \phi_2(z), \phi_3(z))=(0,M,M).\]

	By the construction of the lower solutions, we have $\phi_2(z)>0$ and $\phi_3(z)>0$ for all $z\in\mathbb{R}$. It follows from \eqref{(1.3)} that
	\[\phi_1''(z)-c_1\phi_1'(z)-b\phi_1(z)\leq 0,\quad z\in \mathbb{R}.\]
	Suppose there exists $z_0\in\mathbb{R}$ such that $\phi_1(z_0)=0$. Then $z_0$ is a minimum point of $\phi_1$, so $\phi_1'(z_0)=0$. Since $b>0$, let $\lambda_{+}>0$ and $\lambda_{-}<0$ be the two roots of $\lambda^2-c_1 \lambda-b=0$. Setting $\psi(z)=\phi_1'(z)-\lambda_{-} \phi_1(z)$, we have $\psi'(z)-\lambda_{+} \psi(z) \leq 0$, whence $(e^{-\lambda_{+} z} \psi(z))' \leq 0$. Thus $e^{-\lambda_{+} z} \psi(z)$ is nonincreasing. Since $\psi(z_0)=0$, we obtain
	\[e^{-\lambda_{+} z} \psi(z) \leq e^{-\lambda_{+} z_0} \psi(z_0)=0 \quad (z \geq z_0),\qquad e^{-\lambda_{+} z} \psi(z) \geq e^{-\lambda_{+} z_0} \psi(z_0)=0 \quad (z < z_0),\]
	so $\psi(z) \leq 0$ for $z \geq z_0$ and $\psi(z) \geq 0$ for $z<z_0$. Consequently, $(e^{-\lambda_{-} z} \phi_1(z))' \leq 0$ for $z \geq z_0$ and $(e^{-\lambda_{-} z} \phi_1(z))' \geq 0$ for $z < z_0$, which implies $e^{-\lambda_{-} z} \phi_1(z) \leq e^{-\lambda_{-} z_0} \phi_1(z_0)=0$ for all $z\in\mathbb{R}$, i.e., $\phi_1(z) \leq 0$ on $\mathbb{R}$. Since $\phi_1(z) \geq 0$, we obtain $\phi_1(z)\equiv 0$ on $\mathbb{R}$, contradicting $\phi_1(z)\geq e^{\lambda_1z}-qe^{\eta\lambda_1z}$ for $z<\frac{1}{(\eta-1)\lambda_1}\ln \frac{1}{q}$. Hence $\phi_1(z)>0$ for all $z\in\mathbb{R}$.
\end{proof}

For the critical case $c_1=c_*$, Lemma \ref{yl1.1} implies that $\Delta(\lambda,c_1) = 0$ has a unique positive root $\lambda_*$. Choosing $1<\eta<1+\frac{\rho}{\lambda_*}$, we have
\begin{equation}\label{(4.8)}
	k(-z)-k(\infty)\geq -C'e^{\rho z}\geq -C'e^{(\eta-1)\lambda_* z},\quad \forall z\leq 0.
\end{equation}
Set $L=e\lambda_* \alpha$, take $\delta_f=\alpha$, and let
\[\nu =\max \left\{ k(\infty)MC_f(2L)^{1+\alpha_f}e^{-(1+\alpha_f)\lambda_*c_*\tau},\ 2pf'(0) k(\infty)Le^{-\lambda_*c_*\tau},\ 2C'f'(0) MLe^{-\lambda_*c_*\tau} \right\},\]
where
\[p > \max\left\{M e^{\frac{\lambda}{\lambda_*}}, \frac{L f'(0)}{e(\lambda_*-\lambda)a_2}\right\},\quad 0 <\lambda < \min \left\{\frac{c_*}{d_1}, \frac{c_*}{d_2},\lambda_*\right\}.\]
Define
\begin{align*}
	&\overline{\phi}_1(z)=\begin{cases}
		L(-z) e^{\lambda_* z}, & z<-\frac{1}{\lambda_*},\\
		\alpha, & z\geq -\frac{1}{\lambda_*},
	\end{cases}
	\qquad \overline{\phi}_2(z)=\overline{\phi}_3(z)=M,\\
	&\underline{\phi}_1(z)=\begin{cases}
		L(-z) e^{\lambda_*z}-\zeta(-z)^{\frac{1}{2}}e^{\lambda_*z}, & z<-\left(\frac{\zeta}{L}\right)^2,\\
		0, & z\geq-\left(\frac{\zeta}{L}\right)^2,
	\end{cases}
	\qquad \underline{\phi}_2(z)= \underline{\phi}_3(z)=\max\{s,M-pe^{\lambda z}\},
\end{align*}
where $\zeta$ satisfies
\[\zeta \geq \max\left\{L\sqrt{c_*\tau},\ 4\nu \left( \frac{5+2\alpha_f}{2\alpha_f\lambda_*e} \right)^{\frac{5}{2}+\alpha_f}+4\nu \left( \frac{5}{2\lambda e} \right)^{\frac{5}{2}}+4\nu \left( \frac{5}{2(\eta -1)\lambda_*e} \right)^{\frac{5}{2}}\right\}.\]

In this case, we have the following existence result for forced waves.

\begin{lemma}\label{yl4.3}
	Assume $c_1=c_*$. Then system \eqref{(1.3)} admits a positive solution $(\phi_1,\phi_2,\phi_3)$ satisfying
	\[(\phi_1, \phi_2, \phi_3)(-\infty)=E_1.\]
\end{lemma}
\begin{proof}
	For $z<-\frac{1}{\lambda_*}$, we have $\overline{\phi}_1(z)=L(-z) e^{\lambda_* z}$. Since $\Delta(\lambda_*,c_*) = \frac{\partial \Delta}{\partial \lambda}(\lambda_*,c_*)= 0$, it follows that
	\begin{align*}
		\mathcal{U}_1(z) &= \overline{\phi}_1''(z) - c_* \overline{\phi}_1'(z) + k(-z)f(\overline{\phi}_1(z - c_*\tau))\overline{\phi}_2(z) - b\overline{\phi}_1(z) \\
		&= (\lambda_*^2 - c_*\lambda_* - b)L(-z)e^{\lambda_* z} + (c_* - 2\lambda_*)Le^{\lambda_* z} + k(-z)f(\overline{\phi}_1(z - c_*\tau))M \\
		&\leq (\lambda_*^2 - c_*\lambda_* - b)L(-z)e^{\lambda_* z} + (c_* - 2\lambda_*)Le^{\lambda_* z} + k(-z)f'(0)M\overline{\phi}_1(z - c_*\tau) \\
		&= (k(-z) - k(\infty))(-z + c_*\tau)f'(0)Me^{-\lambda_* c_* \tau} Le^{\lambda_* z} \leq 0.
	\end{align*}

	For $z<-\big(\frac{\zeta}{L}\big)^2$, we have $\underline{\phi}_1(z)=L(-z) e^{\lambda_*z}-\zeta(-z)^{\frac{1}{2}}e^{\lambda_* z}$. By the tangent inequality for $x^{\frac{1}{2}}$, namely $(x+x_0)^{\frac{1}{2}}\leq x^{\frac{1}{2}}+\frac{1}{2}x^{-\frac{1}{2}}x_0$ for $x>0$ and $x_0\geq 0$, we obtain
	\begin{align*}
		&(\lambda_*^2 - c_*\lambda_* - b)\underline{\phi}_1(z) + (2\lambda_* - c_*)\left(\frac{\zeta}{2}(-z)^{-\frac{1}{2}} - L\right)e^{\lambda_* z} + f'(0)k(\infty)M\underline{\phi}_1(z - c_*\tau) \\
		={}& -f'(0)k(\infty)Me^{-\lambda_* c_*\tau}\left[L(-z) - \zeta(-z)^{\frac{1}{2}}\right]e^{\lambda_* z} + c_*\tau f'(0)k(\infty)Me^{-\lambda_* c_*\tau}\left(\frac{\zeta}{2}(-z)^{-\frac{1}{2}} - L\right)e^{\lambda_* z} \\
		{}& + f'(0)k(\infty)Me^{-\lambda_* c_*\tau}\left[L(-z + c_*\tau) - \zeta(-z + c_*\tau)^{\frac{1}{2}}\right]e^{\lambda_* z} \\
		={}& \zeta f'(0)k(\infty)Me^{-\lambda_* c_*\tau}e^{\lambda_* z}\left[(-z)^{\frac{1}{2}} - (-z + c_*\tau)^{\frac{1}{2}} + \frac{c_*\tau}{2}(-z)^{-\frac{1}{2}}\right] \geq 0.
	\end{align*}
	By the choice of the lower solution, $\underline{\phi}_2(z)\geq M-pe^{\lambda z}$ for all $z\in\mathbb{R}$. Combining this with \textbf{(H7)}, \eqref{(4.8)}, and the choice of $\nu,\zeta$, we have
	\begin{align*}
		&k(-z)f(\underline{\phi}_1(z - c_*\tau))\underline{\phi}_2(z) - f'(0)k(\infty)M\underline{\phi}_1(z - c_*\tau) \\
		={}& k(\infty)[f(\underline{\phi}_1(z - c_*\tau))\underline{\phi}_2(z) - f'(0)M\underline{\phi}_1(z - c_*\tau)] + (k(-z) - k(\infty))f(\underline{\phi}_1(z - c_*\tau))\underline{\phi}_2(z) \\
		\geq{}& k(\infty)M[f(\underline{\phi}_1(z - c_*\tau)) - f'(0)\underline{\phi}_1(z - c_*\tau)] - pk(\infty)e^{\lambda z}f(\underline{\phi}_1(z - c_*\tau))\\
		{}& + (k(-z) - k(\infty))f(\underline{\phi}_1(z - c_*\tau))\underline{\phi}_2(z) \\
		\geq{}& -k(\infty)MC_f \underline{\phi}_1^{1+\alpha_f}(z - c_*\tau) - pf'(0)k(\infty)e^{\lambda z}\underline{\phi}_1(z - c_*\tau) + (k(-z) - k(\infty))f'(0)M\underline{\phi}_1(z - c_*\tau) \\
		\geq{}& -\nu(-z)^{1+\alpha_f}e^{(1+\alpha_f)\lambda_* z} - \nu(-z)e^{(\lambda_* + \lambda)z} - \nu(-z)e^{\eta\lambda_* z}.
	\end{align*}
	Using the inequality
	\[(-z)^{\epsilon}e^{\delta z}\le \left( \frac{\epsilon}{\delta e} \right)^{\epsilon},\quad z\le 0,\]
	which holds for any positive constants $\epsilon,\delta$, we deduce that
	\begin{align*}
		\mathcal{L}_1(z) ={}& \underline{\phi}_1''(z) - c_* \underline{\phi}_1'(z) + k(-z)f(\underline{\phi}_1(z - c_*\tau))\underline{\phi}_2(z) - b\underline{\phi}_1(z) \\
		={}& \frac{1}{4}\zeta(-z)^{-\frac{3}{2}}e^{\lambda_* z} + (\lambda_*^2 - c_*\lambda_* - b)\underline{\phi}_1(z) + (2\lambda_* - c_*)\left(\frac{\zeta}{2}(-z)^{-\frac{1}{2}} - L\right)e^{\lambda_* z} \\
		{}& + k(-z)f(\underline{\phi}_1(z - c_*\tau))\underline{\phi}_2(z) \\
		={}& \frac{1}{4}\zeta(-z)^{-\frac{3}{2}}e^{\lambda_* z} + (\lambda_*^2 - c_*\lambda_* - b)\underline{\phi}_1(z) + (2\lambda_* - c_*)\left(\frac{\zeta}{2}(-z)^{-\frac{1}{2}} - L\right)e^{\lambda_* z} \\
		{}& + f'(0)k(\infty)M\underline{\phi}_1(z - c_*\tau) + k(-z)f(\underline{\phi}_1(z - c_*\tau))\underline{\phi}_2(z) - f'(0)k(\infty)M\underline{\phi}_1(z - c_*\tau) \\
		\geq{}& \frac{1}{4}\zeta(-z)^{-\frac{3}{2}}e^{\lambda_* z} - \nu(-z)^{1+\alpha_f}e^{(1+\alpha_f)\lambda_* z} - \nu(-z)e^{(\lambda_* + \lambda)z} - \nu(-z)e^{\eta\lambda_* z} \\
		={}& \frac{1}{4}(-z)^{-\frac{3}{2}}e^{\lambda_* z} \left[ \zeta - 4\nu(-z)^{\frac{5}{2} + \alpha_f}e^{\alpha_f\lambda_* z} - 4\nu(-z)^{\frac{5}{2}}e^{\lambda z} - 4\nu(-z)^{\frac{5}{2}}e^{(\eta-1)\lambda_* z} \right] \\
		\geq{}& \frac{1}{4}(-z)^{-\frac{3}{2}}e^{\lambda_* z} \left[ \zeta - 4\nu\left(\frac{5 + 2\alpha_f}{2\alpha_f\lambda_* e}\right)^{\frac{5}{2} + \alpha_f} - 4\nu\left(\frac{5}{2\lambda e}\right)^{\frac{5}{2}} - 4\nu\left(\frac{5}{2(\eta-1)\lambda_* e}\right)^{\frac{5}{2}} \right] \geq 0.
	\end{align*}

	For $z<\frac{1}{\lambda}\ln\frac{M-s}{p}$, using the inequality $xe^{-ax}\leq \frac{1}{ea}$ ($x\geq 0$, $a>0$) together with the choice of $\lambda,p$, we obtain
	\begin{align*}
		\mathcal{L}_2(z) &= d_1 \underline{\phi}_2''(z) - c_* \underline{\phi}_2'(z) + a_0 \underline{\phi}_3(z) - a_1 \underline{\phi}_2(z) - a_2 \underline{\phi}_2^2(z) - f(\overline{\phi}_1(z)) \underline{\phi}_2(z) \\
		&= - p (d_1 \lambda^2 - c_* \lambda) e^{\lambda z} + (M - p e^{\lambda z})[a_0 - a_1 - a_2(M - p e^{\lambda z}) - f(\overline{\phi}_1(z))] \\
		&\ge p \lambda (c_* - d_1 \lambda) e^{\lambda z} + (M - p e^{\lambda z})(a_2 p e^{\lambda z} - f'(0) \overline{\phi}_1(z)) \\
		&= p \lambda (c_* - d_1 \lambda) e^{\lambda z} + (M - p e^{\lambda z})(a_2 p e^{\lambda z} - f'(0) L (-z) e^{(\lambda_* - \lambda)z} e^{\lambda z}) \\
		&\ge p \lambda (c_* - d_1 \lambda) e^{\lambda z} + (M - p e^{\lambda z}) \left( a_2 p e^{\lambda z} - \frac{L f'(0)}{e (\lambda_* - \lambda)} e^{\lambda z} \right) \\
		&= \left[ p \lambda (c_* - d_1 \lambda) + (M - p e^{\lambda z}) \left( a_2 p - \frac{L f'(0)}{e (\lambda_* - \lambda)} \right) \right] e^{\lambda z} \ge 0.
	\end{align*}
	The remainder of the proof is identical to that of Lemma \ref{yl4.2}.
\end{proof}

\subsection{Wave speed of predator-invasion forced waves}
\hspace*{\parindent}By modifying the proof of \cite[Proposition~4.3]{11}, we establish the following result on the minimal wave speed of predator-invasion forced waves for system \eqref{(1.1)}.

\begin{prop}\label{mt4.1}
	System \eqref{(1.3)} admits a bounded positive solution $(\phi_1,\phi_2,\phi_3)$ satisfying \eqref{(1.5)} only if $c_1\geq c_*$.
\end{prop}
\begin{proof}
	Suppose that $(\phi_1, \phi_2, \phi_3)$ is a bounded positive solution of \eqref{(1.3)} satisfying
	\[(\phi_1, \phi_2, \phi_3)(-\infty)=E_1,\quad \liminf_{z \rightarrow \infty}\phi_i(z)>0 \quad (i=2,3).\]
	Set $\zeta(z)=\phi_1'(z)/\phi_1(z)$ for $z\in\mathbb{R}$. Then
	\[\zeta'(z)+ \zeta^2(z)-c_1 \zeta(z)-b+Q(z) \exp \left(-\int_{z-c_1 \tau}^z \zeta(r)\,dr\right)=0,\]
	where
	\[Q(z)=k(-z)\frac{f(\phi_1(z-c_1\tau))}{\phi_1(z-c_1\tau)}\phi_2(z).\]
	It follows from \eqref{(3.1)} that $|\zeta(z)| \leq \Lambda$ for all $z \in \mathbb{R}$. Letting $\zeta^{+}=\limsup_{z \rightarrow-\infty} \zeta(z)$, we immediately have $|\zeta^{+}|\le\Lambda<\infty$.
	
	Choose $\delta>0$ sufficiently small such that $f'(0)k(\infty)M-\delta>b$. Then there exists $\varepsilon'>0$ sufficiently small such that $\eta:= c_1 \varepsilon'+b-(f'(0)k(\infty)M-\delta) e^{-\varepsilon' c_1 \tau}<0$. Suppose $\zeta^{+} \leq 0$; then there exists $z_1<0$ sufficiently small such that $\zeta(z) \leq \varepsilon'$ for all $z \leq z_1$. Since $Q(z) \rightarrow f'(0)k(\infty)M$ as $z \rightarrow-\infty$, there exists $z_2<0$ such that $Q(z) \geq f'(0)k(\infty)M-\delta$ for all $z \leq z_2$. Setting $z_0=\min \{z_1, z_2\}$, we obtain
	\[\zeta'(z)=- \zeta^2(z)+c_1 \zeta(z)+b-Q(z) \exp \left(-\int_{z-c_1 \tau}^z \zeta(r)\,dr\right) \leq c_1 \varepsilon'+b-(f'(0)k(\infty)M-\delta) e^{-\varepsilon' c_1 \tau}, \quad z \leq z_0,\]
	i.e., $\zeta'(z) \leq \eta$ for all $z \leq z_0$. Integrating over $[Z, z_0]$ gives
	\[\zeta(z_0)-\zeta(Z)=\int_Z^{z_0} \zeta'(r)\,dr \leq \eta(z_0-Z),\]
	so $\zeta(Z) \geq \zeta(z_0)-\eta(z_0-Z)$ for all $Z \leq z_0$. Letting $Z \rightarrow-\infty$ yields $\zeta(Z) \rightarrow \infty$, contradicting the boundedness of $\zeta$. Hence $\zeta^{+}>0$.
	
	Passing to a subsequence if necessary, there exists $\{z_n\}$ such that
	\[z_n< -2\Lambda n,\quad z_n\to -\infty,\quad \zeta(z_n)\to \zeta^{+} \quad (n\to\infty).\]
	Define
	\[\varphi_n(z)=\zeta(z)-\frac{(z-z_n)^2}{n}.\]
	Since $\zeta$ is bounded and $-\frac{(z-z_n)^2}{n}\to -\infty$ as $|z|\to \infty$, $\varphi_n$ attains its maximum on $\mathbb{R}$ at some point $\xi_n$. Thus
	\begin{equation}\label{(4.17)}
		\zeta(z_n)\leq \zeta(\xi_n)-\frac{(\xi_n-z_n)^2}{n}\leq \zeta(\xi_n).
	\end{equation}
	Consequently, $\zeta(z_n)\leq \zeta(\xi_n)$ and
	\begin{gather*}
		\frac{(\xi_n-z_n)^2}{n^2}\leq\frac{\zeta(\xi_n)-\zeta(z_n)}{n}\leq\frac{2\Lambda}{n}\to 0 \quad (n\to\infty),\\
		\xi_n\le z_n+\sqrt{(\zeta(\xi_n)-\zeta(z_n)) n}\leq -2\Lambda n+\sqrt{2\Lambda n},
	\end{gather*}
	so $\frac{\xi_n-z_n}{n}\to 0$ and $\xi_n\to-\infty$ as $n\to\infty$. Since $\xi_n$ is a maximum point of $\varphi_n$, we have $\varphi_n'(\xi_n)=0$, i.e., $\zeta'(\xi_n)=\frac{2(\xi_n-z_n)}{n}$, whence $\lim_{n \rightarrow \infty}\zeta'(\xi_n)= 0$. Taking the limit inferior in \eqref{(4.17)} yields
	\[\zeta^+=\liminf_{n \rightarrow \infty}\zeta(z_n)\leq \liminf_{n \rightarrow \infty}\zeta(\xi_n)\leq \limsup_{n \rightarrow \infty}\zeta(\xi_n) \leq \zeta^+,\]
	so $\lim_{n \rightarrow \infty}\zeta(\xi_n)=\zeta^+$. By the definition of the limit superior, for any $\varepsilon>0$, we have $\zeta(z) \leq \zeta^{+}+\varepsilon$ for all $z \in [\xi_n-c_1 \tau, \xi_n]$ when $n$ is sufficiently large. Therefore,
	\begin{align*}
		0 &= \zeta'(\xi_n) + \zeta^2(\xi_n) - c_1 \zeta(\xi_n) - b + Q(\xi_n) \exp \left( -\int_{\xi_n - c_1\tau}^{\xi_n} \zeta(s)\,ds \right) \\
		&\geq \zeta'(\xi_n)+\zeta^2(\xi_n)-c_1\zeta(\xi_n)-b+Q(\xi_n)e^{-(\zeta^++\varepsilon)c_1\tau}.
	\end{align*}
	Letting $n \rightarrow \infty$ and then $\varepsilon \rightarrow 0^{+}$ gives $(\zeta^+)^2-c_1\zeta^+-b+f'(0)k(\infty)M e^{-\zeta^+c_1\tau}\le 0$, i.e., $\Delta(\zeta^{+}, c_1) \leq 0$. Since $\Delta(0, c_1) = f'(0)k(\infty)M-b > 0$, there exists $\lambda > 0$ such that $\Delta(\lambda, c_1) = 0$. It follows from Lemma \ref{yl1.1} that $c_1\geq c_*$.
\end{proof}

\section{Forced waves for co-invasion}
\subsection{Existence of co-invasion forced waves}
\hspace*{\parindent}Set $\sigma=\frac{c_1}{2}$. For any $0<\varepsilon<1$ and $\eta\in\mathbb{R}$, consider the following perturbed system:
\begin{equation}\label{(6.1)}
	\tag*{$(5.1)_{\varepsilon,\eta}$}
	\begin{cases}
		-u''+c_1u'+bu =k(-z)f\bigl(u(z-c_1\tau)\bigr)v +\varepsilon\bigl(\min\{\alpha, \alpha e^{\sigma (z+\eta)}\}-u\bigr), & z\in\mathbb{R},\\
		d_1v''-c_1v'+a_0w-a_1v-a_2v^2-f(u)v=0, & z\in\mathbb{R},\\
		d_2w''-c_1w'+v-w=0, & z\in\mathbb{R}.
	\end{cases}
\end{equation}
\stepcounter{equation}
We now give the definition of upper and lower solutions for system \ref{(6.1)}.

\begin{Def}
	Bounded continuous functions $(\overline{\phi}_1, \overline{\phi}_2, \overline{\phi}_3)$ and $(\underline{\phi}_1, \underline{\phi}_2, \underline{\phi}_3)$ are called a pair of upper and lower solutions of system \ref{(6.1)} if $0 \leq\underline{\phi}_i\leq \overline{\phi}_i (i=1,2,3)$ and
	\begin{align}
		&\overline{\phi}_1''(z)-c_1 \overline{\phi}_1'(z)+ k(-z)f(\overline{\phi}_1(z-c_1\tau))\overline{\phi}_2(z)-b\overline{\phi}_1(z)+\varepsilon\bigl(\min\{\alpha, \alpha e^{\sigma (z+\eta)}\}-\overline{\phi}_1(z)\bigr)\leq 0,\label{(5.19)}\\
		&d_1 \overline{\phi}_2''(z)-c_1 \overline{\phi}_2'(z)+a_0\overline{\phi}_3(z)-a_1\overline{\phi}_2(z)-a_2\overline{\phi}_2^2(z)-f(\underline{\phi}_1(z))\overline{\phi}_2(z)\leq 0,\label{(5.20)}\\
		&d_2 \overline{\phi}_3''(z)-c_1 \overline{\phi}_3'(z)+\overline{\phi}_2(z)-\overline{\phi}_3(z)\leq 0,\label{(5.21)}\\
		&\underline{\phi}_1''(z)-c_1 \underline{\phi}_1'(z)+ k(-z)f(\underline{\phi}_1(z-c_1\tau))\underline{\phi}_2(z)-b\underline{\phi}_1(z)+\varepsilon\bigl(\min\{\alpha, \alpha e^{\sigma (z+\eta)}\}-\underline{\phi}_1(z)\bigr)\geq 0,\label{(5.22)}\\
		&d_1 \underline{\phi}_2''(z)-c_1 \underline{\phi}_2'(z)+a_0\underline{\phi}_3(z)-a_1\underline{\phi}_2(z)-a_2\underline{\phi}_2^2(z)-f(\overline{\phi}_1(z))\underline{\phi}_2(z)\geq 0,\label{(5.23)}\\
		&d_2 \underline{\phi}_3''(z)-c_1 \underline{\phi}_3'(z)+\underline{\phi}_2(z)-\underline{\phi}_3(z)\geq 0 \label{(5.24)}
	\end{align}
	hold on $\mathbb{R}\setminus E$, where $E$ is a finite subset of $\mathbb{R}$.
\end{Def}

By a standard argument combining upper and lower solutions with Schauder's fixed point theorem, we obtain the following existence lemma.

\begin{lemma}\label{yl5.4}
	Given $c_1>0$, if $(\overline{\phi}_1, \overline{\phi}_2, \overline{\phi}_3)$ and $(\underline{\phi}_1, \underline{\phi}_2, \underline{\phi}_3)$ form a pair of upper and lower solutions of system \ref{(6.1)} satisfying
	\[\overline{\phi}_i'(z-) \geq \overline{\phi}_i'(z+),\quad \underline{\phi}_i'(z-) \leq \underline{\phi}_i'(z+),\quad z\in E,\ i=1,2,3,\]
	then \ref{(6.1)} admits a solution $(\phi_1,\phi_2,\phi_3)$ satisfying
	\[\underline{\phi}_i(z) \leq \phi_i(z) \leq \overline{\phi}_i(z),\quad z\in \mathbb{R},\ i=1,2,3.\]
\end{lemma}

When $c_1\geq c_v^*$, consider
\[\chi(\lambda)=\rho(\lambda)-c_1\lambda.\]
Direct computation shows that
\[\chi'(0)=-c_1\leq -c_v^*<0,\qquad \chi'(\lambda)\ge 2\min\{d_1,d_2\}\lambda-c_1 \rightarrow \infty,\quad \chi''(\lambda)\geq 0 \quad (\lambda\geq 0).\]
Hence there exists a unique $\hat{\lambda}>0$ such that $\chi$ is decreasing on $[0,\hat{\lambda}]$ and increasing on $[\hat{\lambda},\infty)$.

When $c_1> c_v^*$, it follows from \eqref{(2.5)} that
\[\chi(\hat{\lambda}) <\chi(\lambda_0) =\rho(\lambda_0)-c_1\lambda_0<\rho(\lambda_0)-c_v^*\lambda_0=0.\]
Combining this with
\[\chi(0)=\rho(0) >0,\quad \chi(\lambda)\ge d_1\lambda^2-c_1\lambda -a_1\rightarrow \infty \quad (\lambda\to\infty),\]
we deduce that $\chi(\lambda)=0$ has two positive roots $\nu,\nu'$ satisfying $\nu<\nu'$.  Choose $\mu$ such that $\nu<\mu<\min\{\nu',2\nu,\nu+\sigma\}$ and let $\mathbf{p}=(p_2,p_3)^{\mathsf T}$ and $\mathbf{q}=(q_2,q_3)^{\mathsf T}$ be positive eigenvectors of $A(\nu)$ and $A(\mu)$ associated with their principal eigenvalues $\rho(\nu)$ and $\rho(\mu)$, respectively; then
\begin{equation}\label{(5.25)}
	\bigl(A(\nu)-c_1\nu I_2\bigr)\mathbf{p}=0,\quad \bigl(A(\mu)-c_1\mu I_2\bigr)\mathbf{q}=\chi(\mu)\mathbf{q},
\end{equation}
where $I_2$ denotes the $2\times 2$ identity matrix. Define
\begin{align*}
	&\overline{\phi}_1(z)=\alpha\min\{1, e^{\sigma z}\},\quad \overline{\phi}_2(z)=\min\{M,p_2e^{\nu z}\},\quad \overline{\phi}_3(z)=\min\{M,p_3e^{\nu z}\},\\
	&\underline{\phi}_1(z)=0,\quad \underline{\phi}_2(z)=\max \{0,p_2e^{\nu z}-Dq_2e^{\mu z}\},\quad \underline{\phi}_3(z)=\max \{0,p_3e^{\nu z}-Dq_3e^{\mu z}\},
\end{align*}
where
\begin{align*}
	&0< p_2\le \frac{c_1^2+4b}{4k(\infty)f'(0)},\quad 0<p_2,p_3\le M,\quad D\ge \max\left\{\frac{p_2}{q_2},\frac{p_3}{q_3},\frac{a_2p_2^2+\alpha f'(0)p_2}{-\chi(\mu)q_2}\right\}.
\end{align*}

\begin{lemma}\label{yl5.1}
	If $c_1> c_v^*$, then system \ref{(6.1)} admits a positive solution $(u_{\varepsilon,\eta},v_{\varepsilon,\eta},w_{\varepsilon,\eta})$ satisfying
	\[\underline{\phi}_1(z+\eta) \leq u_{\varepsilon,\eta}(z) \leq \overline{\phi}_1(z+\eta),\, \underline{\phi}_2(z+\eta) \leq v_{\varepsilon,\eta}(z) \leq \overline{\phi}_2(z+\eta),\, \underline{\phi}_3(z+\eta) \leq w_{\varepsilon,\eta}(z) \leq \overline{\phi}_3(z+\eta),\, z\in \mathbb{R},\]
	and
	\[(u_{\varepsilon,\eta},v_{\varepsilon,\eta},w_{\varepsilon,\eta})(-\infty)=E_0.\]
\end{lemma}
\begin{proof}
	For $z>-\eta$, we have $\overline\phi_1(z+\eta)=\alpha$, and thus
	\begin{align*}
		&\overline\phi_1''(z+\eta)-c_1\overline\phi_1'(z+\eta)-b\overline\phi_1(z+\eta)+k(-z)f\bigl(\overline\phi_1(z+\eta-c_1\tau)\bigr)\overline\phi_2(z+\eta)\\
		{}&+\varepsilon\bigl(\min\{\alpha,\alpha e^{\sigma(z+\eta)}\}-\overline\phi_1(z+\eta)\bigr)\\
		={}&k(-z)f\bigl(\overline\phi_1(z+\eta-c_1\tau)\bigr)\overline\phi_2(z+\eta)-b\alpha\\
		\le{}& k(\infty)f(\alpha)M-b\alpha=0,
	\end{align*}
	so \eqref{(5.19)} holds for $z>-\eta$. For $z<-\eta$, we have $\overline{\phi}_1(z+\eta)=\alpha e^{\sigma(z+\eta)}$, and by the choice of $\sigma,p_2$,
	\begin{align*}
		&\overline\phi_1''(z+\eta)-c_1\overline\phi_1'(z+\eta)-b\overline\phi_1(z+\eta)+k(-z)f\bigl(\overline\phi_1(z+\eta-c_1\tau)\bigr)\overline\phi_2(z+\eta)\\
		{}&+\varepsilon\bigl(\min\{\alpha,\alpha e^{\sigma(z+\eta)}\}-\overline\phi_1(z+\eta)\bigr)\\
		={}&(\sigma^2-c_1\sigma-b)\alpha e^{\sigma(z+\eta)} +k(-z)f\bigl(\alpha e^{\sigma(z+\eta-c_1\tau)}\bigr)\overline\phi_2(z+\eta)\\
		\le{}&(\sigma^2-c_1\sigma-b)\alpha e^{\sigma(z+\eta)}+k(\infty)f'(0)\alpha e^{\sigma(z+\eta-c_1\tau)}p_2e^{\nu(z+\eta)}\\
		={}&\left[\sigma^2-c_1\sigma-b +k(\infty)f'(0)p_2e^{\nu(z+\eta)-\sigma c_1\tau}\right]\alpha e^{\sigma(z+\eta)}\\
		\le{}&\left[-\frac{c_1^2}{4}-b+k(\infty)f'(0)p_2\right]\alpha e^{\sigma(z+\eta)}\le 0.
	\end{align*}
	By the definition of $\overline{\phi}_1$, $\overline{\phi}_1(z+\eta)$ is not differentiable at $-\eta$, so \eqref{(5.19)} holds for all $z\ne -\eta$.

	For $z>\frac{1}{\nu}\ln \frac{M}{p_2}-\eta$, we have $\overline\phi_2(z+\eta)=M$, whence
	\begin{align*}
		&d_1\overline\phi_2''(z+\eta)-c_1\overline\phi_2'(z+\eta)+a_0\overline\phi_3(z+\eta)-a_1\overline\phi_2(z+\eta)-a_2\overline\phi_2(z+\eta)^2-f\big(\underline\phi_1(z+\eta)\big)\overline\phi_2(z+\eta) \\
		={}& a_0 \overline{\phi}_3(z+\eta) - a_1 M - a_2 M^2 \\
		\le{}& a_0 M - a_1 M - a_2 M^2 = 0.
	\end{align*}
	For $z<\frac{1}{\nu}\ln \frac{M}{p_2}-\eta$, we have $\overline\phi_2(z+\eta)=p_2e^{\nu(z+\eta)}$, and by the choice of $\nu,p_2,p_3$ together with \eqref{(5.25)},
	\begin{align*}
		&d_1\overline\phi_2''(z+\eta)-c_1\overline\phi_2'(z+\eta)+a_0\overline\phi_3(z+\eta)-a_1\overline\phi_2(z+\eta)-a_2\overline\phi_2(z+\eta)^2-f\big(\underline\phi_1(z+\eta)\big)\overline\phi_2(z+\eta) \\
		={}&(d_1\nu^2-c_1\nu-a_1)p_2e^{\nu(z+\eta)}+a_0\overline\phi_3(z+\eta)-a_2p_2^2e^{2\nu(z+\eta)}\\
		\le{}&\big[(d_1\nu^2-c_1\nu-a_1)p_2+a_0p_3\big]e^{\nu(z+\eta)}-a_2p_2^2e^{2\nu(z+\eta)}\\
		={}&-a_2p_2^2e^{2\nu(z+\eta)}\leq 0.
	\end{align*}
	Thus \eqref{(5.20)} holds for all $z\ne \frac{1}{\nu}\ln \frac{M}{p_2}-\eta$.

	For $z>\frac{1}{\nu}\ln \frac{M}{p_3}-\eta$, we have $\overline{\phi}_3(z+\eta)=M$, and hence
	\[d_2 \overline{\phi}_3''(z+\eta) - c_1 \overline{\phi}_3'(z+\eta) + \overline{\phi}_2(z+\eta) - \overline{\phi}_3(z+\eta) = \overline{\phi}_2(z+\eta) - M \le 0.\]
	For $z<\frac{1}{\nu}\ln \frac{M}{p_3}-\eta$, we have $\overline{\phi}_3(z+\eta)=p_3e^{\nu (z+\eta)}$, and by the choice of $\nu,p_2,p_3$ together with \eqref{(5.25)},
	\begin{align*}
		&d_2 \overline{\phi}_3''(z+\eta) - c_1 \overline{\phi}_3'(z+\eta) + \overline{\phi}_2(z+\eta) - \overline{\phi}_3(z+\eta)\\
		={}&(d_2\nu^2-c_1\nu-1)p_3e^{\nu(z+\eta)}+\overline\phi_2(z+\eta)\\
		\le{}&\big[(d_2\nu^2-c_1\nu-1)p_3+p_2\big]e^{\nu(z+\eta)}=0.
	\end{align*}
	Hence \eqref{(5.21)} holds for all $z\ne \frac{1}{\nu}\ln \frac{M}{p_3}-\eta$.

	Since $\underline{\phi}_1(z)=0$ and $f(0)=0$, we obtain
	\begin{align*}
		&\underline\phi_1''(z+\eta)-c_1\underline\phi_1'(z+\eta)-b\underline\phi_1(z+\eta)+k(-z)f\big(\underline\phi_1(z+\eta-c_1\tau)\big)\underline\phi_2(z+\eta)\\
		{}&+\varepsilon\big(\min\{\alpha,\alpha e^{\sigma(z+\eta)}\}-\underline\phi_1(z+\eta)\big)\\
		={}&\varepsilon\min\{\alpha,\alpha e^{\sigma(z+\eta)}\}\ge 0,
	\end{align*}
	so \eqref{(5.22)} holds for all $z\in\mathbb{R}$.

	For $z>\frac{1}{\mu-\nu}\ln\frac{p_2}{Dq_2}-\eta$, we have $\underline\phi_2(z+\eta)=0$, and thus
	\begin{align*}
		&d_1\underline\phi_2''(z+\eta)-c_1\underline\phi_2'(z+\eta)+a_0\underline\phi_3(z+\eta)-a_1\underline\phi_2(z+\eta)\\
		{}&-a_2\underline\phi_2(z+\eta)^2-f\big(\overline\phi_1(z+\eta)\big)\underline\phi_2(z+\eta)\\
		={}&a_0\underline\phi_3(z+\eta)\geq 0.
	\end{align*}
	For $z<\frac{1}{\mu-\nu}\ln\frac{p_2}{Dq_2}-\eta$, we have $\underline\phi_2(z+\eta)=p_2e^{\nu(z+\eta)}-Dq_2e^{\mu(z+\eta)}$, and by the choice of $\mu,\nu,p_2,q_2$ together with \eqref{(5.25)},
	\begin{align*}
		&d_1\underline\phi_2''(z+\eta)-c_1\underline\phi_2'(z+\eta)+a_0\underline\phi_3(z+\eta)-a_1\underline\phi_2(z+\eta)\\
		{}&-a_2\underline\phi_2(z+\eta)^2-f\big(\overline\phi_1(z+\eta)\big)\underline\phi_2(z+\eta)\\
		\ge{}& d_1\bigl(\nu^2p_2e^{\nu(z+\eta)}-D\mu^2q_2e^{\mu(z+\eta)}\bigr)-c_1\bigl(\nu p_2e^{\nu(z+\eta)}-D\mu q_2e^{\mu(z+\eta)}\bigr)+a_0\bigl(p_3e^{\nu(z+\eta)}-Dq_3e^{\mu(z+\eta)}\bigr)\\
		{}&-a_1\bigl(p_2e^{\nu(z+\eta)}-Dq_2e^{\mu(z+\eta)}\bigr)-a_2p_2^2e^{2\nu(z+\eta)} -\alpha f'(0)p_2e^{(\nu+\sigma)(z+\eta)}\\
		={}&\bigl[(d_1\nu^2-c_1\nu-a_1)p_2+a_0p_3\bigr]e^{\nu(z+\eta)} -D\bigl[(d_1\mu^2-c_1\mu-a_1)q_2+a_0q_3\bigr]e^{\mu(z+\eta)}\\
		{}& -a_2p_2^2e^{2\nu(z+\eta)} -\alpha f'(0)p_2e^{(\nu+\sigma)(z+\eta)}\\
		={}&-D\chi(\mu)q_2e^{\mu(z+\eta)} -a_2p_2^2e^{2\nu(z+\eta)} -\alpha f'(0)p_2e^{(\nu+\sigma)(z+\eta)}\\
		\ge{}& e^{\mu (z+\eta)}\left(-D\chi(\mu)q_2-a_2p_2^2-\alpha f'(0)p_2\right)\geq 0.
	\end{align*}
	Thus \eqref{(5.23)} holds for all $z\ne \frac{1}{\mu-\nu}\ln\frac{p_2}{Dq_2}-\eta$.

	For $z>\frac{1}{\mu-\nu}\ln\frac{p_3}{Dq_3}-\eta$, we have $\underline\phi_3(z+\eta)=0$, so
	\[d_2\underline\phi_3''(z+\eta)-c_1\underline\phi_3'(z+\eta)+\underline\phi_2(z+\eta)-\underline\phi_3(z+\eta)=\underline\phi_2(z+\eta)\ge 0.\]
	For $z<\frac{1}{\mu-\nu}\ln\frac{p_3}{Dq_3}-\eta$, we have $\underline\phi_3(z+\eta)=p_3e^{\nu(z+\eta)}-Dq_3e^{\mu(z+\eta)}$, and by the choice of $\mu,\nu,p_3,q_3$ together with \eqref{(5.25)},
	\begin{align*}
		&d_2\underline\phi_3''(z+\eta)-c_1\underline\phi_3'(z+\eta)+\underline\phi_2(z+\eta)-\underline\phi_3(z+\eta)\\
		\ge{}&d_2\bigl(\nu^2p_3e^{\nu(z+\eta)}-D\mu^2q_3e^{\mu(z+\eta)}\bigr)-c_1\bigl(\nu p_3e^{\nu(z+\eta)}-D\mu q_3e^{\mu(z+\eta)}\bigr)\\
		{}&+\bigl(p_2e^{\nu(z+\eta)}-Dq_2e^{\mu(z+\eta)}\bigr)-\bigl(p_3e^{\nu(z+\eta)}-Dq_3e^{\mu(z+\eta)}\bigr)\\
		={}&\bigl[p_2+(d_2\nu^2-c_1\nu-1)p_3\bigr]e^{\nu(z+\eta)}-D\bigl[q_2+(d_2\mu^2-c_1\mu-1)q_3\bigr]e^{\mu(z+\eta)}\\
		={}&-D\chi(\mu)q_3e^{\mu(z+\eta)}>0.
	\end{align*}
	Hence \eqref{(5.24)} holds for all $z\ne \frac{1}{\mu-\nu}\ln\frac{p_3}{Dq_3}-\eta$.

	By Lemma \ref{yl5.4}, there exists a nonnegative solution $(u_{\varepsilon,\eta},v_{\varepsilon,\eta},w_{\varepsilon,\eta})$ satisfying
	\[\underline{\phi}_1(z+\eta) \leq u_{\varepsilon,\eta}(z) \leq \overline{\phi}_1(z+\eta),\quad \underline{\phi}_2(z+\eta) \leq v_{\varepsilon,\eta}(z) \leq \overline{\phi}_2(z+\eta),\quad \underline{\phi}_3(z+\eta) \leq w_{\varepsilon,\eta}(z) \leq \overline{\phi}_3(z+\eta),\quad z\in \mathbb{R},\]
	and
	\[(u_{\varepsilon,\eta},v_{\varepsilon,\eta},w_{\varepsilon,\eta})(-\infty)=E_0.\]
	If $u_{\varepsilon,\eta}(z_0)=0$ for some $z_0\in\mathbb{R}$, then $u_{\varepsilon,\eta}'(z_0)=0$ and $u_{\varepsilon,\eta}''(z_0)\ge 0$. Evaluating \ref{(6.1)} at $z_0$ gives
	\begin{align*}
		0&\geq -u_{\varepsilon,\eta}''(z_0)+c_1u_{\varepsilon,\eta}'(z_0)+bu_{\varepsilon,\eta}(z_0)\\
		&=k(-z_0)f\bigl(u_{\varepsilon,\eta}(z_0-c_1\tau)\bigr)v_{\varepsilon,\eta}(z_0)+\varepsilon\bigl(\min\{\alpha,\alpha e^{\sigma(z_0+\eta)}\}-u_{\varepsilon,\eta}(z_0)\bigr)\\
		&\geq \varepsilon\min\{\alpha,\alpha e^{\sigma(z_0+\eta)}\}>0,
	\end{align*}
	a contradiction. Hence $u_{\varepsilon,\eta}(z)>0$ for all $z\in\mathbb{R}$. By the construction of $\underline{\phi}_2$ and $\underline{\phi}_3$, $v_{\varepsilon,\eta}$ and $w_{\varepsilon,\eta}$ are nonnegative and not identically zero. Since
	\[-d_1v_{\varepsilon,\eta}''+c_1v_{\varepsilon,\eta}'+(a_1+a_2v_{\varepsilon,\eta}+f(u_{\varepsilon,\eta}))v_{\varepsilon,\eta}=a_0w_{\varepsilon,\eta}\ge 0,\quad -d_2w_{\varepsilon,\eta}''+c_1w_{\varepsilon,\eta}'+w_{\varepsilon,\eta}=v_{\varepsilon,\eta}\ge 0,\]
	the strong minimum principle implies that $v_{\varepsilon,\eta}(z)>0$ and $w_{\varepsilon,\eta}(z)>0$ for all $z\in\mathbb{R}$.
\end{proof}

When $c_1=c_v^*$, it follows from $\frac{\rho(\lambda)}{\lambda} \ge c_v^* = \frac{\rho(\lambda_0)}{\lambda_0}$ that $\chi(\lambda) \ge 0$ and $\chi(\lambda_0) = 0$; by the uniqueness of the minimizer of $\chi$ on $[0,\infty)$, we have $\lambda_0 = \hat{\lambda}$. Choose a positive eigenvector $\mathbf{p}=(p_2,p_3)^{\mathsf T}$ of $A(\lambda_0)$ corresponding to the principal eigenvalue $\rho(\lambda_0)$ such that
\[0<p_2,p_3\le\frac{M}{2},\quad 0< p_2\le \frac{c_1^2+4b}{4k(\infty)f'(0)}.\]
From the eigenvector equation $A(\lambda_0)\mathbf{p}=\rho(\lambda_0)\mathbf{p}$ and the criticality condition $\rho'(\lambda_0)=c_1$, we obtain
\begin{equation}\label{(5.26)}
	\begin{aligned}
		(d_1\lambda_0^2-c_1\lambda_0-a_1)p_2 &=-a_0p_3, &\qquad (c_1-2d_1\lambda_0)p_2 &=a_0p_3\gamma,\\
		(d_2\lambda_0^2-c_1\lambda_0-1)p_3 &=-p_2, &(c_1-2d_2\lambda_0)p_3 &=-p_2\gamma,
	\end{aligned}
\end{equation}
where $\gamma=\frac{(c_1-2d_1\lambda_0)p_2}{a_0p_3}$. Set
\[s_2(z)=1-\omega z,\quad s_3(z)=1-\omega(z+\gamma),\quad H_i(z)=p_i s_i(z)e^{\lambda_0z}, \quad i=2,3,\]
where $0<\omega\le\min\left\{\frac{2\lambda_0}{7},\frac{2\sigma}{5},\frac{1}{2(R+|\gamma|)}\right\}$ and $R=\frac{1}{\lambda_0} \ln\frac{2M}{\min\{p_2,p_3\}}$. Take
\[D\ge\max\left\{2,\frac{4(a_2p_2+\alpha f'(0))}{d_1\omega^2}\right\},\quad \xi_2=\frac{1-D^2}{\omega}, \quad \xi_3=\frac{1-D^2}{\omega}-\gamma.\]
Direct computation gives
\[H_i'(z)=p_i e^{\lambda_0z}\big(\lambda_0s_i(z)-\omega\big)\geq p_i e^{\lambda_0z}\big[\lambda_0(1-\omega(R+|\gamma|))-\omega\big]\geq p_i e^{\lambda_0z}\left(\frac{\lambda_0}{2}-\omega\right)>0,\quad z\le R,\ i=2,3,\]
so $H_i$ is increasing on $(-\infty,R]$. Moreover,
\begin{align*}
	H_i(0)&=p_i s_i(0)\leq p_i(1+\omega|\gamma|)\leq\frac{3}{2}p_i\leq\frac{3}{4}M<M,\\
	H_i(R)&=p_i s_i(R)e^{\lambda_0 R}=\frac{2p_i s_i(R)M}{\min\{p_2,p_3\}}\geq\frac{p_i}{\min\{p_2,p_3\}}M\geq M.
\end{align*}
Hence, for each $i=2,3$, there exists a unique $\zeta_i\in(0,R]$ such that $H_i(\zeta_i)=M$. Since $s_i$ is strictly decreasing and $s_i(0)\le\frac{3}{2}<D^2=s_i(\xi_i)$, we have $\xi_i<0$. Define
\[\overline\phi_1(z)=\alpha\min\{1,e^{\sigma z}\},\quad \underline\phi_1(z)=0,\]
and for $i=2,3$,
\[\overline\phi_i(z)=\begin{cases}
	H_i(z), & z<\zeta_i,\\
	M,      & z\ge\zeta_i,
\end{cases}\qquad
\underline\phi_i(z)= \begin{cases}
	p_i e^{\lambda_0z}\bigl(s_i(z)-D\sqrt{s_i(z)}\bigr), & z<\xi_i,\\
	0,                                  & z\ge\xi_i.
\end{cases}\]

\begin{lemma}\label{yl5.5}
	If $c_1= c_v^*$, then system \ref{(6.1)} admits a positive solution $(u_{\varepsilon,\eta},v_{\varepsilon,\eta},w_{\varepsilon,\eta})$ satisfying
	\[\underline{\phi}_1(z+\eta) \leq u_{\varepsilon,\eta}(z) \leq \overline{\phi}_1(z+\eta),\quad \underline{\phi}_2(z+\eta) \leq v_{\varepsilon,\eta}(z) \leq \overline{\phi}_2(z+\eta),\quad \underline{\phi}_3(z+\eta) \leq w_{\varepsilon,\eta}(z) \leq \overline{\phi}_3(z+\eta),\quad z\in \mathbb{R},\]
	and
	\[(u_{\varepsilon,\eta},v_{\varepsilon,\eta},w_{\varepsilon,\eta})(-\infty)=E_0.\]
\end{lemma}
\begin{proof}
	For $z>-\eta$, we have $\overline\phi_1(z+\eta)=\alpha$, and hence
	\begin{align*}
		&\overline\phi_1''(z+\eta)-c_1\overline\phi_1'(z+\eta)-b\overline\phi_1(z+\eta)+k(-z)f\bigl(\overline\phi_1(z+\eta-c_1\tau)\bigr)\overline\phi_2(z+\eta)\\
		{}&+\varepsilon\bigl(\min\{\alpha,\alpha e^{\sigma(z+\eta)}\}-\overline\phi_1(z+\eta)\bigr)\\
		={}&k(-z)f\bigl(\overline\phi_1(z+\eta-c_1\tau)\bigr)\overline\phi_2(z+\eta)-b\alpha\\
		\le{}& k(\infty)f(\alpha)M-b\alpha=0,
	\end{align*}
	so \eqref{(5.19)} holds for $z>-\eta$. For $z<-\eta$, we have $z+\eta-c_1\tau\le z+\eta<0$ and
	\[\overline\phi_2(z+\eta)=H_2(z+\eta)\le H_2(0)=p_2,\]
	whence by the choice of $\sigma,p_2$,
	\begin{align*}
		&\overline\phi_1''(z+\eta)-c_1\overline\phi_1'(z+\eta)-b\overline\phi_1(z+\eta)+k(-z)f\bigl(\overline\phi_1(z+\eta-c_1\tau)\bigr)\overline\phi_2(z+\eta)\\
		{}&+\varepsilon\bigl(\min\{\alpha,\alpha e^{\sigma(z+\eta)}\}-\overline\phi_1(z+\eta)\bigr)\\
		={}&(\sigma^2-c_1\sigma-b)\alpha e^{\sigma(z+\eta)}+k(-z)f\big(\alpha e^{\sigma(z+\eta-c_1\tau)}\big)\overline\phi_2(z+\eta)\\
		\le{}&(\sigma^2-c_1\sigma-b)\alpha e^{\sigma(z+\eta)}+k(\infty)f'(0)\alpha e^{\sigma(z+\eta-c_1\tau)}p_2\\
		={}&\alpha e^{\sigma(z+\eta)}\left[\sigma^2-c_1\sigma-b+k(\infty)f'(0)p_2e^{-\sigma c_1\tau}\right]\\
		\le{}&\alpha e^{\sigma(z+\eta)}\left[-\frac{c_1^2}{4}-b+k(\infty)f'(0)p_2\right]\le 0.
	\end{align*}
	Thus \eqref{(5.19)} holds for all $z\ne -\eta$.

	For $z>\zeta_2-\eta$, we have $\overline\phi_2(z+\eta)=M$, so from $\underline\phi_1=0$ and $f(0)=0$ it follows that
	\begin{align*}
		&d_1\overline\phi_2''(z+\eta)-c_1\overline\phi_2'(z+\eta)+a_0\overline\phi_3(z+\eta)-a_1\overline\phi_2(z+\eta)-a_2\overline\phi_2(z+\eta)^2-f\big(\underline\phi_1(z+\eta)\big)\overline\phi_2(z+\eta) \\
		={}& a_0 \overline{\phi}_3(z+\eta) - a_1 M - a_2 M^2 \\
		\le{}& a_0 M - a_1 M - a_2 M^2 = 0.
	\end{align*}
	For $z<\zeta_2-\eta$, we have $\overline\phi_2(z+\eta)=H_2(z+\eta)$; moreover, since $z+\eta<\zeta_2\le R$, we have $\overline\phi_3(z+\eta)\le H_3(z+\eta)$. By the choice of $\omega,\gamma,\lambda_0,p_2,p_3$ and \eqref{(5.26)},
	\begin{align*}
		&d_1\overline\phi_2''(z+\eta)-c_1\overline\phi_2'(z+\eta)+a_0\overline\phi_3(z+\eta)-a_1\overline\phi_2(z+\eta)-a_2\overline\phi_2(z+\eta)^2-f\big(\underline\phi_1(z+\eta)\big)\overline\phi_2(z+\eta)\\
		={}&d_1H_2''(z+\eta)-c_1H_2'(z+\eta)+a_0\overline\phi_3(z+\eta)-a_1H_2(z+\eta)-a_2H_2(z+\eta)^2\\
		\le{}&e^{\lambda_0(z+\eta)}\big[d_1p_2(\lambda_0^2s_2(z+\eta)-2\lambda_0\omega)-c_1p_2(\lambda_0s_2(z+\eta)-\omega)+a_0p_3s_3(z+\eta)-a_1p_2s_2(z+\eta)\big]\\
		{}& -a_2H_2(z+\eta)^2\\
		={}&e^{\lambda_0(z+\eta)} \big[(d_1\lambda_0^2-c_1\lambda_0-a_1)p_2s_2(z+\eta) +\omega(c_1-2d_1\lambda_0)p_2+a_0p_3s_3(z+\eta) \big] -a_2H_2(z+\eta)^2\\
		={}&a_0p_3 e^{\lambda_0(z+\eta)}(s_3(z+\eta)-s_2(z+\eta)+\omega\gamma)-a_2H_2(z+\eta)^2\\
		={}&-a_2H_2(z+\eta)^2\le 0.
	\end{align*}
	Hence \eqref{(5.20)} holds for all $z\ne\zeta_2-\eta$.

	For $z>\zeta_3-\eta$, we have $\overline\phi_3(z+\eta)=M$, whence
	\[d_2 \overline{\phi}_3''(z+\eta) - c_1 \overline{\phi}_3'(z+\eta) + \overline{\phi}_2(z+\eta) - \overline{\phi}_3(z+\eta) = \overline{\phi}_2(z+\eta) - M \le 0.\]
	For $z<\zeta_3-\eta$, we have $\overline\phi_3(z+\eta)=H_3(z+\eta)$ and $\overline\phi_2(z+\eta)\le H_2(z+\eta)$. By the choice of $\omega,\gamma,p_2,p_3$ and \eqref{(5.26)},
	\begin{align*}
		&d_2 \overline{\phi}_3''(z+\eta) - c_1 \overline{\phi}_3'(z+\eta) + \overline{\phi}_2(z+\eta) - \overline{\phi}_3(z+\eta)\\
		={}&d_2H_3''(z+\eta)-c_1H_3'(z+\eta) +\overline\phi_2(z+\eta)-H_3(z+\eta)\\
		\le{}& e^{\lambda_0(z+\eta)} \big[d_2p_3(\lambda_0^2s_3(z+\eta)-2\lambda_0\omega)-c_1p_3(\lambda_0s_3(z+\eta)-\omega)+p_2s_2(z+\eta)-p_3s_3(z+\eta)\big]\\
		={}&e^{\lambda_0(z+\eta)}\big[(d_2\lambda_0^2-c_1\lambda_0-1)p_3s_3(z+\eta) +\omega(c_1-2d_2\lambda_0)p_3+p_2s_2(z+\eta) \big]\\
		={}&p_2e^{\lambda_0(z+\eta)} (s_2(z+\eta)-s_3(z+\eta)-\omega\gamma)=0.
	\end{align*}
	Thus \eqref{(5.21)} holds for all $z\ne\zeta_3-\eta$.

	Since $\underline{\phi}_1(z)=0$ and $f(0)=0$, we have
	\begin{align*}
		&\underline\phi_1''(z+\eta)-c_1\underline\phi_1'(z+\eta)-b\underline\phi_1(z+\eta)+k(-z)f\big(\underline\phi_1(z+\eta-c_1\tau)\big)\underline\phi_2(z+\eta)\\
		{}&+\varepsilon\big(\min\{\alpha,\alpha e^{\sigma(z+\eta)}\}-\underline\phi_1(z+\eta)\big)\\
		={}&\varepsilon\min\{\alpha,\alpha e^{\sigma(z+\eta)}\}\ge 0,
	\end{align*}
	so \eqref{(5.22)} holds for all $z\in\mathbb{R}$.

	For $z>\xi_2-\eta$, we have $\underline\phi_2(z+\eta)=0$, and therefore
	\begin{align*}
		&d_1\underline\phi_2''(z+\eta)-c_1\underline\phi_2'(z+\eta)+a_0\underline\phi_3(z+\eta)-a_1\underline\phi_2(z+\eta)\\
		{}&-a_2\underline\phi_2(z+\eta)^2-f\big(\overline\phi_1(z+\eta)\big)\underline\phi_2(z+\eta)\\
		={}&a_0\underline\phi_3(z+\eta)\geq 0.
	\end{align*}
	For $z<\xi_2-\eta$, let
	\[\Psi(r)=r-D\sqrt{r}, \quad \Psi'(r)=1-\frac{D}{2\sqrt{r}},\quad \Psi''(r)=\frac{D}{4r^{3/2}}, \quad r>0.\]
	Then $\underline\phi_2(z+\eta)=p_2e^{\lambda_0(z+\eta)}\Psi(s_2(z+\eta))$. Since $z+\eta<\xi_2<0$, we have $s_2(z+\eta)>D^2$, $s_3(z+\eta)>0$, and $\underline\phi_3(z+\eta) \ge p_3e^{\lambda_0(z+\eta)}\Psi(s_3(z+\eta))$. Direct computation shows that
	\begin{align*}
		&\Psi(t)-\Psi(r)-\Psi'(r)(t-r)=D\left(\sqrt{r}-\sqrt{t}+\frac{t-r}{2\sqrt{r}}\right)=\frac{D}{2\sqrt{r}}(\sqrt{t}-\sqrt{r})^2\ge 0,\quad r,t>0,\\
		&\underline\phi_2'(z+\eta)=p_2e^{\lambda_0(z+\eta)} \bigl[\lambda_0\Psi(s_2(z+\eta))-\omega\Psi'(s_2(z+\eta))\bigr],\\
		&\underline\phi_2''(z+\eta)=p_2e^{\lambda_0(z+\eta)} \bigl[\lambda_0^2\Psi(s_2(z+\eta))-2\lambda_0\omega\Psi'(s_2(z+\eta)) +\omega^2\Psi''(s_2(z+\eta)) \bigr].
	\end{align*}
	Combining
	\[f\bigl(\overline\phi_1(z+\eta)\bigr)\le\alpha f'(0)e^{\sigma(z+\eta)},\quad 0<\underline\phi_2(z+\eta)\le H_2(z+\eta)\]
	with the choice of $\omega,\gamma,p_2,p_3,D$, \eqref{(5.26)}, and $s_2(z+\eta)=1-\omega(z+\eta)\le e^{-\omega(z+\eta)}$, we obtain
	\begin{align*}
		&d_1\underline\phi_2''(z+\eta)-c_1\underline\phi_2'(z+\eta)+a_0\underline\phi_3(z+\eta)-a_1\underline\phi_2(z+\eta)\\
		{}&-a_2\underline\phi_2(z+\eta)^2 -f\bigl(\overline\phi_1(z+\eta)\bigr) \underline\phi_2(z+\eta)\\
		\ge{}&e^{\lambda_0(z+\eta)} \Big[(d_1\lambda_0^2-c_1\lambda_0-a_1)p_2\Psi(s_2(z+\eta)) +\omega(c_1-2d_1\lambda_0)p_2\Psi'(s_2(z+\eta))\\
		{}&+d_1p_2\omega^2\Psi''(s_2(z+\eta))+a_0p_3\Psi(s_3(z+\eta))\Big] -a_2H_2(z+\eta)^2 -\alpha f'(0)e^{\sigma(z+\eta)}H_2(z+\eta)\\
		={}&e^{\lambda_0(z+\eta)} \Bigg\{\frac{d_1p_2D\omega^2}{4s_2^{3/2}(z+\eta)}+a_0p_3\big[\Psi(s_3(z+\eta))-\Psi(s_2(z+\eta))-\Psi'(s_2(z+\eta))(s_3(z+\eta)\\
		{}&-s_2(z+\eta))\big]\Bigg\}-a_2H_2(z+\eta)^2 -\alpha f'(0)e^{\sigma(z+\eta)}H_2(z+\eta)\\
		={}&e^{\lambda_0(z+\eta)}\left[\frac{d_1p_2D\omega^2}{4s_2^{3/2}(z+\eta)}+\frac{a_0p_3D}{2\sqrt{s_2(z+\eta)}} (\sqrt{s_3(z+\eta)}-\sqrt{s_2(z+\eta)})^2\right]\\
		{}&-a_2H_2(z+\eta)^2-\alpha f'(0)e^{\sigma(z+\eta)}H_2(z+\eta)\\
		\ge{}&\frac{p_2e^{\lambda_0(z+\eta)}}{s_2^{3/2}(z+\eta)}\left[\frac{d_1D\omega^2}{4}-a_2p_2s_2^{7/2}(z+\eta)e^{\lambda_0(z+\eta)}-\alpha f'(0)s_2(z+\eta)^{5/2}e^{\sigma(z+\eta)}\right]\\
		\ge{}&\frac{p_2e^{\lambda_0(z+\eta)}}{s_2^{3/2}(z+\eta)} \left[\frac{d_1D\omega^2}{4}-a_2p_2-\alpha f'(0)\right]\ge 0.
	\end{align*}
	Thus \eqref{(5.23)} holds for all $z\ne\xi_2-\eta$.

	For $z>\xi_3-\eta$, we have $\underline\phi_3(z+\eta)=0$, whence
	\[d_2\underline\phi_3''(z+\eta)-c_1\underline\phi_3'(z+\eta)+\underline\phi_2(z+\eta)-\underline\phi_3(z+\eta)=\underline\phi_2(z+\eta)\ge 0.\]
	For $z<\xi_3-\eta$, we have $\underline\phi_3(z+\eta)=p_3e^{\lambda_0(z+\eta)}\Psi(s_3(z+\eta))$. Since $z+\eta<\xi_3<0$, we have $s_3(z+\eta)>D^2$, $s_2(z+\eta)>0$, and $\underline\phi_2(z+\eta)\ge p_2e^{\lambda_0(z+\eta)}\Psi(s_2(z+\eta))$. By the choice of $\omega,\gamma,p_2,p_3$ and \eqref{(5.26)},
	\begin{align*}
		&d_2\underline\phi_3''(z+\eta)-c_1\underline\phi_3'(z+\eta)+\underline\phi_2(z+\eta)-\underline\phi_3(z+\eta)\\
		\ge{}&e^{\lambda_0(z+\eta)}\Bigl[(d_2\lambda_0^2-c_1\lambda_0-1)p_3\Psi(s_3(z+\eta)) +\omega(c_1-2d_2\lambda_0)p_3\Psi'(s_3(z+\eta))\\
		{}&+d_2p_3\omega^2\Psi''(s_3(z+\eta))+p_2\Psi(s_2(z+\eta))\Bigr]\\
		={}&e^{\lambda_0(z+\eta)}\left\{\frac{d_2p_3D\omega^2}{4s_3^{3/2}} +p_2\bigl[\Psi(s_2(z+\eta))-\Psi(s_3(z+\eta))-\Psi'(s_3(z+\eta))(s_2(z+\eta)-s_3(z+\eta))\bigr]\right\}\\
		={}&e^{\lambda_0(z+\eta)}\left[\frac{d_2p_3D\omega^2}{4s_3^{3/2}}+\frac{p_2D}{2\sqrt{s_3(z+\eta)}} (\sqrt{s_2(z+\eta)}-\sqrt{s_3(z+\eta)})^2\right]\geq 0.
	\end{align*}
	Hence \eqref{(5.24)} holds for all $z\ne\xi_3-\eta$. The rest of the proof follows verbatim from Lemma \ref{yl5.1}.
\end{proof}
Since $f(0)=0$, when $u=0$ and $\varepsilon=0$, system \ref{(6.1)} reduces to
\begin{equation}\label{(6.2)}
	\begin{cases}
		d_1Y_2''-c_1Y_2'-a_1Y_2+a_0Y_3-a_2Y_2^2=0, & z\in\mathbb{R},\\
		d_2Y_3''-c_1Y_3'+Y_2-Y_3=0, & z\in\mathbb{R}.
	\end{cases}
\end{equation}
When $c_1\geq c_v^*$, the functions $\overline{\phi}_i,\underline{\phi}_i$ ($i=2,3$) constructed above form a pair of upper and lower solutions for system \eqref{(6.2)}. Let $\mathcal{Y}$ denote the set of all $C^2$ entire solutions of \eqref{(6.2)} satisfying
\[\underline\phi_2(z)\le Y_2(z)\le\overline\phi_2(z),\quad \underline\phi_3(z)\le Y_3(z)\le\overline\phi_3(z), \quad z\in\mathbb{R}.\]
By the same argument as in Lemma \ref{yl4.1}, $\mathcal{Y}$ is nonempty.

\begin{lemma}\label{yl5.2}
	Given $0<m<M$ and $L>0$, there exists $R=R(m,L)\ge L$ such that for every $\mathbf{Y}=(Y_2(z),Y_3(z))\in\mathcal{Y}$, there exists $a_{\mathbf{Y}}\in[0,R-L]$ satisfying
	\[\min_{z\in[a_{\mathbf{Y}},a_{\mathbf{Y}}+L]}Y_2(z)>m.\]
\end{lemma}
\begin{proof}
	Set $m_2=\liminf_{z\to\infty}Y_2(z)$ and $m_3=\liminf_{z\to\infty}Y_3(z)$. Applying Lemma \ref{yl4.7} to $Y_2$, there exists a sequence $\{z_n\}$ such that
	\[\lim_{n\to\infty}z_n=\infty,\quad \lim_{n\to\infty}Y_2(z_n)=m_2,\quad \lim_{n\to\infty}Y_2'(z_n)=0,\quad \liminf_{n\to\infty}Y_2''(z_n)\ge 0.\]
	Evaluating the $Y_2$-equation of \eqref{(6.2)} at $z_n$ and taking the limit superior gives
	\begin{equation}\label{(6.3)}
		a_0m_3\le a_0\limsup_{n\to\infty}Y_3(z_n)\le a_1m_2+a_2m_2^2.
	\end{equation}
	Applying Lemma \ref{yl4.7} to $Y_3$, there exists a sequence $\{s_n\}$ such that
	\[\lim_{n\to\infty}s_n=\infty,\quad \lim_{n\to\infty}Y_3(s_n)=m_3,\quad \lim_{n\to\infty}Y_3'(s_n)=0,\quad \liminf_{n\to\infty}Y_3''(s_n)\ge 0.\]
	Evaluating the $Y_3$-equation of \eqref{(6.2)} at $s_n$ and taking the limit superior yields
	\begin{equation}\label{(5.4)}
		m_2\le\limsup_{n\to\infty}Y_2(s_n)\le m_3.
	\end{equation}
	Combining \eqref{(6.3)} and \eqref{(5.4)}, we obtain $a_2m_2(M-m_2)\le 0$. Since $0\le m_2\le M$, either $m_2=0$ or $m_2=M$.

	Define $Q(z)=d_1Y_2'(z)+a_0d_2Y_3'(z)-c_1(Y_2(z)+a_0Y_3(z))$. Then
	\[Q'(z)=(a_1Y_2-a_0Y_3+a_2Y_2^2)+a_0(-Y_2+Y_3)=-a_2Y_2(z)(M-Y_2(z))\le 0.\]
	Choosing $\ell > \max\{a_1 + a_2 M, 1\}$, we see from \eqref{(6.2)} and $0 < Y_2, Y_3 \leq M$ that $d_1 Y_2'' - c_1 Y_2' - \ell Y_2 \leq 0$ and $d_2 Y_3'' - c_1 Y_3' - \ell Y_3 \leq 0$. It follows from Lemma \ref{yl4.5} that there exists $C > 0$ such that
	\begin{equation}\label{(5.5)}
		|Y_2'(z)|\le CY_2(z),\quad |Y_3'(z)|\le CY_3(z).
	\end{equation}
	By the definition of $\mathcal{Y}$, $(Y_2,Y_3)(-\infty)=(0,0)$, so $(Y_2',Y_3')(-\infty)=(0,0)$ and hence $Q(-\infty)=0$. From \eqref{(5.5)} and $0\le Y_2(z),Y_3(z)\le M$, $Q(z)$ is bounded, so $Q(\infty)$ exists. For sufficiently negative $z$, we have $0<Y_2(z)<M$, so $Q'(z)<0$, which implies $Q(z)<0$ and $Q(\infty)<0$. If $m_2=0$, then \eqref{(6.3)} and \eqref{(5.4)} imply $\limsup_{n\to\infty}Y_3(z_n)=0$. Since $Y_3(z)\ge 0$, we obtain $\lim_{n\to\infty}Y_3(z_n)=0$, and by $|Y_3'(z)|\le CY_3(z)$ we also have $\lim_{n\to\infty}Y_3'(z_n)=0$. Evaluating $Q$ at $z_n$ yields
	\[Q(z_n)=d_1Y_2'(z_n)+a_0d_2Y_3'(z_n)-c_1(Y_2(z_n)+a_0Y_3(z_n))\to 0 \quad (n\to\infty),\]
	contradicting $Q(\infty)<0$. Therefore $m_2=M$. Using $Y_3\le M$ and \eqref{(5.4)}, we obtain $m_3=M$. Since $Y_2(z),Y_3(z)\le M$, we have $\limsup_{z\to\infty}Y_2(z)\le M$ and $\limsup_{z\to\infty}Y_3(z)\le M$, so $(Y_2,Y_3)(\infty)=(M,M)$.

	Suppose to the contrary that no such $R$ exists. Then for every integer $n>L$, there exists $(Y_2^{(n)}(z),Y_3^{(n)}(z))\in\mathcal{Y}$ such that
	\[\min_{z\in[a,a+L]}Y_2^{(n)}(z)\le m, \quad \forall a\in[0,n-L].\]
	By the Arzel\`a--Ascoli theorem and a diagonal extraction argument, passing to a subsequence if necessary, we may assume that $(Y_2^{(n)}(z),Y_3^{(n)}(z))\to(\widetilde{Y}_2(z),\widetilde{Y}_3(z))\in\mathcal{Y}$ locally uniformly on $\mathbb{R}$. By the preceding argument, $\lim_{z\to\infty}\widetilde{Y}_2(z)=M$. Since $m<M$, there exists $Z\ge 0$ such that $\widetilde{Y}_2(z)>\frac{M+m}{2}$ for all $z\ge Z$. For sufficiently large $n\ge Z+L$, uniform convergence on $[Z,Z+L]$ yields
	\[\sup_{z\in[Z,Z+L]}|Y_2^{(n)}(z)-\widetilde{Y}_2(z)|<\frac{M-m}{2},\]
	and consequently $\min_{z\in[Z,Z+L]}Y_2^{(n)}(z)>m$, a contradiction. This completes the proof.
\end{proof}

\begin{lemma}\label{yl5.3}
	Suppose that $c_1\ge c_v^*$ and
	\[\delta:=\min_{\lambda\ge 0}\Delta(\lambda,c_1)=\min_{\lambda\ge 0}\left\{\lambda^2-c_1\lambda-b+k(\infty)f'(0)Me^{-\lambda c_1\tau}\right\}>0.\]
	Then there exists $L>0$, independent of $\varepsilon\in(0,1)$ and $\eta\in\mathbb{R}$, such that for any positive solution $(u,v,w)$ of system \ref{(6.1)} satisfying
	\[0 < u(z) \leq \overline{\phi}_1(z+\eta),\quad \underline{\phi}_2(z+\eta) \leq v(z) \leq \overline{\phi}_2(z+\eta),\quad \underline{\phi}_3(z+\eta) \leq w(z) \leq \overline{\phi}_3(z+\eta),\quad z\in \mathbb{R},\]
	the inequality
	\[u''(z)-c_1u'(z)-bu(z)+\left(k(\infty)f'(0)M-\frac{\delta}{2}\right) u(z-c_1\tau)\le 0\]
	cannot hold on any interval of length $L$.
\end{lemma}
\begin{proof}
	For convenience, define
	\[F_\beta(r)=r^2-c_1r-b+\beta e^{-c_1\tau r},\quad r\in\mathbb{R},\]
	where $\beta =k(\infty)f'(0)M-\frac{\delta}{2}=b+\Delta(0,c_1) -\frac{\delta}{2}\ge b+\delta-\frac{\delta}{2}=b+\frac{\delta}{2}>0$. For $r\ge 0$, using $e^{-c_1\tau r}\le 1$, we have
	\[F_\beta(r)=r^2-c_1r-b+\beta e^{-c_1\tau r}=r^2-c_1r-b+k(\infty)f'(0)Me^{-c_1\tau r}-\frac{\delta}{2}e^{-c_1\tau r}\ge\delta-\frac{\delta}{2}e^{-c_1\tau r}\ge\frac{\delta}{2}.\]
	For $r<0$, we have $r^2-c_1r> 0$ and $e^{-c_1\tau r}\geq 1$, so
	\[F_\beta(r)=r^2-c_1r-b+\beta e^{-c_1\tau r}\ge\beta-b\ge\frac{\delta}{2}.\]
	Hence $F_\beta(r)\geq \frac{\delta}{2}$ for all $r\in\mathbb{R}$.

	Since $0 < u(z) \leq \overline{\phi}_1(z+\eta) = \min\{\alpha, \alpha e^{\sigma(z+\eta)}\}$, it follows from \ref{(6.1)} that $u'' - c_1 u' - bu \leq 0$ on $\mathbb{R}$. Applying Lemma~\ref{yl4.5} with $d_0 = 1$ and $\ell = b$, we obtain a constant $\overline{\Lambda} > 0$, independent of $\varepsilon$ and $\eta$, such that $\left|\frac{u'(z)}{u(z)}\right| \leq \overline{\Lambda}$. Take any $L>\frac{2}{\delta}\big(2\overline{\Lambda}+\beta e^{\overline{\Lambda}c_1\tau}\overline{\Lambda}(c_1\tau)^2\big)$, and suppose to the contrary that $u''-c_1u'-bu+\beta u(z-c_1\tau)\le 0$ holds on an interval $[a,a+L]$. Setting $\zeta(z)=\frac{u'(z)}{u(z)}$, we obtain
	\begin{equation}\label{(5.6)}
		\zeta'(z)+\zeta^2(z)-c_1\zeta(z)-b+\beta\exp\left(-\int_{z-c_1\tau}^{z}\zeta(r)\,dr\right)\le 0.
	\end{equation}
	Interchanging the order of integration yields
	\begin{align*}
		\left|\int_a^{a+L}\int_{z-c_1\tau}^{z}\zeta(r)\,dr\,dz-c_1\tau\int_a^{a+L}\zeta(r)\,dr\right| ={}& \left|\int_0^{c_1\tau}\int_{a-t}^{a+L-t}\zeta(r)\,dr\,dt-\int_0^{c_1\tau}\int_a^{a+L}\zeta(r)\,dr\,dt\right|\\
		={}& \left|\int_0^{c_1\tau}\left[\int_{a-t}^{a+L-t}\zeta(r)\,dr-\int_a^{a+L}\zeta(r)\,dr\right]dt\right|\\
		={}& \left|\int_0^{c_1\tau}\left[\int_{a-t}^{a}\zeta(r)\,dr-\int_{a+L-t}^{a+L}\zeta(r)\,dr\right]dt\right|\\
		\le{}& \int_0^{c_1\tau}2\overline{\Lambda} t\,dt=\overline{\Lambda}(c_1\tau)^2.
	\end{align*}
	Applying the elementary inequality $e^x\geq x+1$ ($x\in\mathbb{R}$), we estimate
	\begin{align*}
		& \int_a^{a+L}\exp\left(-\int_{z-c_1\tau}^{z}\zeta(r)\,dr\right)dz\\
		={}& \int_a^{a+L}\left[\exp\left(-\frac{c_1\tau}{L}\int_a^{a+L}\zeta(r)\,dr\right)\exp\left(\frac{c_1\tau}{L}\int_a^{a+L}\zeta(r)\,dr-\int_{z-c_1\tau}^{z}\zeta(r)\,dr\right)\right]dz\\
		\ge{}& \int_a^{a+L}\left\{\exp\left(-\frac{c_1\tau}{L}\int_a^{a+L}\zeta(r)\,dr\right)\left[1+\frac{c_1\tau}{L}\int_a^{a+L}\zeta(r)\,dr-\int_{z-c_1\tau}^{z}\zeta(r)\,dr\right]\right\}dz\\
		={}& \exp\left(-\frac{c_1\tau}{L}\int_a^{a+L}\zeta(r)\,dr\right)\left[L+c_1\tau\int_a^{a+L}\zeta(r)\,dr-\int_a^{a+L}\int_{z-c_1\tau}^{z}\zeta(r)\,dr\,dz\right]\\
		\ge{}& \exp\left(-\frac{c_1\tau}{L}\int_a^{a+L}\zeta(r)\,dr\right)\left[L-\overline{\Lambda}(c_1\tau)^2\right]\\
		\ge{}& L\exp\left(-\frac{c_1\tau}{L}\int_a^{a+L}\zeta(r)\,dr\right)-e^{\overline{\Lambda}c_1\tau}\overline{\Lambda}(c_1\tau)^2.
	\end{align*}
	Integrating \eqref{(5.6)} over $[a,a+L]$ and applying the Cauchy--Schwarz inequality, we deduce that
	\begin{align*}
		0\ge{}& \zeta(a+L)-\zeta(a)+\int_a^{a+L}\zeta^2(z)\,dz-c_1\int_a^{a+L}\zeta(z)\,dz-bL+\beta\int_a^{a+L}\exp\left(-\int_{z-c_1\tau}^{z}\zeta(r)\,dr\right)dz\\
		\ge{}& -2\overline{\Lambda}+\frac{1}{L}\left(\int_a^{a+L}\zeta(z)\,dz\right)^2-c_1\int_a^{a+L}\zeta(z)\,dz-bL+\beta L\exp\left(-\frac{c_1\tau}{L}\int_a^{a+L}\zeta(r)\,dr\right)-\beta e^{\overline{\Lambda}c_1\tau}\overline{\Lambda}(c_1\tau)^2\\
		={}& LF_\beta\left(\frac{1}{L}\int_a^{a+L}\zeta(z)\,dz\right)-2\overline{\Lambda}-\beta e^{\overline{\Lambda}c_1\tau}\overline{\Lambda}(c_1\tau)^2\\
		\ge{}& \frac{\delta L}{2}-2\overline{\Lambda}-\beta e^{\overline{\Lambda}c_1\tau}\overline{\Lambda}(c_1\tau)^2,
	\end{align*}
	that is, $L\le\frac{2}{\delta}\big(2\overline{\Lambda}+\beta e^{\overline{\Lambda}c_1\tau}\overline{\Lambda}(c_1\tau)^2\big)$, yielding a contradiction. This completes the proof.
\end{proof}

Combining Lemmas \ref{yl5.1}--\ref{yl5.3}, we arrive at the following existence result.

\begin{prop}\label{mt5.1}
	If $c_1\geq c_v^*$ and $\min_{\lambda\ge0}\Delta(\lambda,c_1)>0$, then system \eqref{(1.1)} admits a positive forced wave $(\phi_1, \phi_2, \phi_3)$ satisfying
	\[(\phi_1, \phi_2, \phi_3)(-\infty)=E_0.\]
\end{prop}
\begin{proof}
	Choose $0<\theta<1$ sufficiently small such that
	\[(1-\theta)^3k(\infty)f'(0)M>\beta,\]
	where $\beta$ is defined as in the proof of Lemma \ref{yl5.3}.
	For $L>0$ given by Lemma \ref{yl5.3}, set $m=\big(1-\frac{\theta}{2}\big)M$. By Lemma \ref{yl5.2}, there exists $R\geq L$ such that for every $\mathbf{Y}=(Y_2(z),Y_3(z))\in\mathcal{Y}$, there exists $\bar{a}\in[0,R-L]$ satisfying
	\[\min_{z\in[\bar{a},\bar{a}+L]}Y_2(z)>m.\]
	Since $k(\infty)>0$, we can choose $\eta>0$ sufficiently large such that
	\begin{equation}\label{(5.7)}
		k(\eta-z)\ge(1-\theta)k(\infty),\qquad 0\le z\le R.
	\end{equation}

	Take a sequence $\varepsilon_n\to 0^+$, and let $(u_n,v_n,w_n)$ be the positive solution of system $(5.1)_{\varepsilon_n,\eta}$ given by Lemma \ref{yl5.1} or Lemma \ref{yl5.5}. Passing to a subsequence if necessary, we may assume that $(u_n,v_n,w_n)\to(\phi_1,\phi_2,\phi_3)$ locally uniformly on $\mathbb{R}$. Then $(\phi_1,\phi_2,\phi_3)$ satisfies \eqref{(1.3)} and
	\begin{equation}\label{(5.16)}
		0\le\phi_1(z)\le\overline{\phi}_1(z+\eta),\quad 0\leq \underline{\phi}_i(z+\eta)\le\phi_i(z)\le\overline{\phi}_i(z+\eta) \quad (i=2,3),\quad z\in\mathbb{R}.
	\end{equation}
	Letting $z\to-\infty$ gives
	\[(\phi_1, \phi_2, \phi_3)(-\infty)=E_0.\]

	Suppose $\phi_1\equiv 0$. Since $f(0)=0$, $(\phi_2(z),\phi_3(z))$ satisfies \eqref{(6.2)}. Because \eqref{(6.2)} is autonomous, $(\phi_2(z-\eta),\phi_3(z-\eta))$ also satisfies \eqref{(6.2)} and $\underline{\phi}_i(z)\le \phi_i(z-\eta)\le\overline{\phi}_i(z)$ ($i=2,3$), i.e., $(\phi_2(z-\eta),\phi_3(z-\eta))\in\mathcal{Y}$. Setting $\bar{a}=a_{(\phi_2(z-\eta),\phi_3(z-\eta))}$, we have
	\[\min_{z\in[\bar{a},\bar{a}+L]}\phi_2(z-\eta)=\min_{z\in J}\phi_2(z)>m,\]
	where $J=[\bar{a}-\eta,\bar{a}+L-\eta]$. For any $z\in J$, we have $z+\eta\in[\bar{a},\bar{a}+L]\subseteq[0,R]$. Since $v_n\to\phi_2$ uniformly on $J$, for all sufficiently large $n$ we have $\sup_{z\in J}|v_n(z)-\phi_2(z)|<\frac{\theta}{2}M$, and hence
	\[v_n(z)\ge(1-\theta)M,\quad z\in J.\]
	Since $u_n\to\phi_1=0$ uniformly on $J-c_1\tau$, we have $\sup_{z\in J}u_n(z-c_1\tau)\to 0$ as $n\to\infty$. Thus, from $\frac{f(u)}{u}\to f'(0)>0$ as $u\to 0^+$, it follows that for all sufficiently large $n$,
	\[f(u_n(z-c_1\tau))\ge(1-\theta)f'(0)u_n(z-c_1\tau),\quad z\in J.\]
	Moreover, \eqref{(5.7)} implies that
	\[k(-z)=k(\eta-(z+\eta))\ge(1-\theta)k(\infty),\quad z\in J.\]
	Consequently, for all sufficiently large $n$,
	\begin{align*}
		-u_n''(z)+c_1u_n'(z)+bu_n(z)={}& k(-z)f(u_n(z-c_1\tau))v_n(z)+\varepsilon_n(\min\{\alpha,\alpha e^{\sigma(z+\eta)}\}-u_n(z))\\
		\ge{}& k(-z)f(u_n(z-c_1\tau))v_n(z)\\
		\ge{}& (1-\theta)^3k(\infty)f'(0)Mu_n(z-c_1\tau)\\
		\ge{}& \beta u_n(z-c_1\tau), \quad z\in J,
	\end{align*}
	which contradicts Lemma \ref{yl5.3}. Hence $\phi_1\not\equiv 0$. By the construction of $\underline{\phi}_2$ and $\underline{\phi}_3$, we also have $\phi_2,\phi_3\not\equiv 0$. It follows from \eqref{(1.3)} that
	\begin{align*}
		-\phi_1''+c_1\phi_1'+b\phi_1 &=k(-z)f\bigl(\phi_1(z-c_1\tau)\bigr)\phi_2\ge 0,\\
		-d_1\phi_2''+c_1\phi_2' +(a_1+a_2\phi_2+f(\phi_1))\phi_2 &=a_0\phi_3\ge 0,\\
		-d_2\phi_3''+c_1\phi_3'+\phi_3 &=\phi_2\ge 0.
	\end{align*}
	By the scalar strong minimum principle, we conclude that
	\[\phi_i(z)>0,\quad z\in\mathbb{R},\quad i=1,2,3.\qedhere\]
\end{proof}

\subsection{Wave speed of co-invasion forced waves}
\hspace*{\parindent}For the minimal wave speed of co-invasion forced waves of system \eqref{(1.1)}, we have the following result.

\begin{prop}\label{mt4.5}
	System \eqref{(1.3)} admits a bounded positive solution $(\phi_1,\phi_2,\phi_3)$ satisfying \eqref{(1.7)} only if $c_1\geq c_v^*$.
\end{prop}
\begin{proof}
	Set
	\[\zeta_2(z)=\frac{\phi_2'(z)}{\phi_2(z)}, \quad \zeta_3(z)=\frac{\phi_3'(z)}{\phi_3(z)},\quad R(z)=\frac{\phi_3(z)}{\phi_2(z)}.\]
	Then
	\begin{equation}\label{(5.9)}
		\begin{gathered}
			d_1\zeta_2'(z)+d_1\zeta_2^2(z)-c_1\zeta_2(z)-a_1-a_2\phi_2(z)-f(\phi_1(z))+a_0R(z)=0,\\
			d_2\zeta_3'(z)+d_2\zeta_3^2(z)-c_1\zeta_3(z)-1+\frac{1}{R(z)}=0.
		\end{gathered}
	\end{equation}
	For any $z\in\mathbb{R}$, integrating \eqref{(5.9)} over $[z,z+1]$ yields
	\begin{gather*}
		\begin{aligned}
			a_0\int_{z}^{z+1}R(\eta)\,d\eta
			={}&-d_1\int_{z}^{z+1}\zeta_2'(\eta)\,d\eta -d_1\int_{z}^{z+1}\zeta_2^2(\eta)\,d\eta +c_1\int_{z}^{z+1}\zeta_2(\eta)\,d\eta \\
			&+a_1\int_{z}^{z+1}d\eta +a_2\int_{z}^{z+1}\phi_2(\eta)\,d\eta +\int_{z}^{z+1}f(\phi_1(\eta))\,d\eta \\
			={}&-d_1\bigl[\zeta_2(z+1)-\zeta_2(z)\bigr] -d_1\int_{z}^{z+1}\zeta_2^2(\eta)\,d\eta +c_1\int_{z}^{z+1}\zeta_2(\eta)\,d\eta \\
			&+a_1 +a_2\int_{z}^{z+1}\phi_2(\eta)\,d\eta +\int_{z}^{z+1}f(\phi_1(\eta))\,d\eta ,
		\end{aligned}\\
		\int_{z}^{z+1}\frac{1}{R(\eta)}\,d\eta =-d_2\int_{z}^{z+1}\zeta_3'(\eta)\,d\eta -d_2\int_{z}^{z+1}\zeta_3^2(\eta)\,d\eta +c_1\int_{z}^{z+1}\zeta_3(\eta)\,d\eta + 1.
	\end{gather*}
	It follows from \eqref{(3.1)} that
	\[|\zeta_i(z)|\leq \Lambda,\quad z\in\mathbb{R},\ i=2,3.\]
	Combining this with the boundedness of $\phi_i$ ($i=1,2,3$), there exists $C>1$ such that
	\begin{equation}\label{(5.10)}
		\int_{z}^{z+1}R(\eta)\,d\eta\leq C,\quad \int_{z}^{z+1}\frac{1}{R(\eta)}\,d\eta\leq C.
	\end{equation}
	Since
	\[|(\ln R(z))'|=|\zeta_3(z)-\zeta_2(z)|\le |\zeta_2(z)|+|\zeta_3(z)|\le 2\Lambda,\]
	for any $y\in [z,z+1]$ we have
	\[\left| \ln \frac{R(y)}{R(z)} \right|=\left| \int_z^y (\ln R(\eta))'\,d\eta \right|\le 2\Lambda (y-z) \le 2\Lambda,\]
	i.e., $e^{-2\Lambda}R(z)\le R(y)\le e^{2\Lambda}R(z)$ for all $y\in [z,z+1]$. Combining this with \eqref{(5.10)} gives
	\[e^{-2\Lambda}R(z) \leq \int_{z}^{z+1}R(y)\,dy \leq C,\quad e^{-2\Lambda}\frac{1}{R(z)} \leq \int_{z}^{z+1}\frac{1}{R(y)}\,dy \leq C,\]
	that is,
	\[\frac{1}{Ce^{2\Lambda}}\leq R(z)\leq Ce^{2\Lambda},\quad z\in\mathbb{R}.\]
	Consequently, for any $T>0$,
	\[\left| \frac{\ln R(0)-\ln R(-T)}{T} \right|\le \frac{2\ln(Ce^{2\Lambda})}{T}\rightarrow 0 \quad (T\to \infty).\]
	Since
	\[\left|\frac{\ln \phi_i(0)-\ln \phi_i(-T)}{T} \right|=\left| \frac{1}{T}\int_{-T}^0\frac{\phi_i'(z)}{\phi_i(z)}\,dz \right|\le \frac{1}{T}\int_{-T}^0\Lambda\,dz=\Lambda,\quad T>0,\]
	and
	\[\frac{\ln \phi_3(0)-\ln \phi_3(-T)}{T}-\frac{\ln \phi_2(0)-\ln \phi_2(-T)}{T}=\frac{\ln R(0)-\ln R(-T)}{T},\]
	there exist a positive sequence $\{T_n\}$ with $T_n\to\infty$ ($n\to\infty$) and $\mu\in [0,\Lambda]$ such that
	\[\lim_{n\rightarrow \infty} \frac{\ln \phi_i(0)-\ln \phi_i(-T_n)}{T_n}=\mu \quad (i=2,3).\]
	By the Cauchy--Schwarz inequality,
	\[\frac{1}{T_n}\int_{-T_n}^{0}\zeta_i^2(z)\,dz \geq \left(\frac{1}{T_n}\int_{-T_n}^{0}\zeta_i(z)\,dz\right)^2=\left(\frac{\ln\phi_i(0)-\ln\phi_i(-T_n)}{T_n}\right)^2.\]
	Integrating \eqref{(5.9)} over $[-T_n,0]$ therefore yields
	\begin{align}
		\begin{aligned}\label{(5.11)}
			\frac{a_0}{T_n}\int_{-T_n}^{0}R(z)\,dz
			={}&\frac{1}{T_n}\biggl[ -d_1\int_{-T_n}^{0}\zeta_2'(z)\,dz -d_1\int_{-T_n}^{0}\zeta_2^2(z)\,dz +c_1\int_{-T_n}^{0}\zeta_2(z)\,dz\\
			{}&+a_1\int_{-T_n}^{0}dz +a_2\int_{-T_n}^{0}\phi_2(z)\,dz +\int_{-T_n}^{0}f(\phi_1(z))\,dz \biggr]\\
			\leq{}& a_1+c_1\frac{\ln\phi_2(0)-\ln\phi_2(-T_n)}{T_n} -d_1\left( \frac{\ln\phi_2(0)-\ln\phi_2(-T_n)}{T_n} \right)^2\\
			{}&+\frac{1}{T_n}\int_{-T_n}^{0} \bigl[a_2\phi_2(z)+f(\phi_1(z))\bigr]\,dz -\frac{d_1}{T_n} \bigl[\zeta_2(0)-\zeta_2(-T_n)\bigr]:=y_n,
		\end{aligned}\\
		\begin{aligned}\label{(5.12)}
			\frac{1}{T_n}\int_{-T_n}^{0}\frac{1}{R(z)}\,dz
			={}&\frac{1}{T_n}\left[-d_2\int_{-T_n}^{0}\zeta_3'(z)\,dz -d_2\int_{-T_n}^{0}\zeta_3^2(z)\,dz+c_1\int_{-T_n}^{0}\zeta_3(z)\,dz +\int_{-T_n}^{0} dz\right]\\
			\leq{}& 1+c_1\frac{\ln\phi_3(0)-\ln\phi_3(-T_n)}{T_n} -d_2\left( \frac{\ln\phi_3(0)-\ln\phi_3(-T_n)}{T_n} \right)^2\\
			{}&-\frac{d_2}{T_n} \bigl[\zeta_3(0)-\zeta_3(-T_n)\bigr]:=h_n.
		\end{aligned}
	\end{align}
	Since $\zeta_i$ ($i=2,3$) is bounded, we have
	\[\lim_{n\to\infty}\frac{1}{T_n}\bigl[\zeta_i(0)-\zeta_i(-T_n)\bigr]=0.\]
	By $\phi_1(-\infty)=\phi_2(-\infty)=0$, $f(0)=0$, and the continuity of $f$, we have $a_2\phi_2(z)+f(\phi_1(z))\to 0$ as $z\to-\infty$, whence
	\[\lim_{n\to\infty} \frac{1}{T_n}\int_{-T_n}^{0} \bigl[a_2\phi_2(z)+f(\phi_1(z))\bigr]\,dz=0.\]
	Using $R(z)\geq \frac{1}{Ce^{2\Lambda}}>0$ ($z\in\mathbb{R}$) and letting $n\to\infty$ in \eqref{(5.11)} and \eqref{(5.12)}, we obtain
	\[\lim_{n\to\infty} y_n=a_1+c_1\mu-d_1\mu^2\geq 0,\quad \lim_{n\to\infty} h_n=1+c_1\mu-d_2\mu^2\geq 0.\]
	Applying the Cauchy--Schwarz inequality once more gives
	\[a_0=a_0\left( \frac{1}{T_n}\int_{-T_n}^0 \sqrt{R(z)}\,\frac{1}{\sqrt{R(z)}}\,dz \right)^2\le \left( \frac{a_0}{T_n}\int_{-T_n}^0 R(z)\,dz \right) \left( \frac{1}{T_n}\int_{-T_n}^0\frac{1}{R(z)}\,dz \right) \le y_n\cdot h_n.\]
	Letting $n\to\infty$ yields
	\[\big(c_1\mu+a_1-d_1\mu^2\big) \big(c_1\mu+1-d_2\mu^2\big) \ge a_0.\]
	If $\mu=0$, then $a_1\ge a_0$, contradicting $M>0$. Thus $\mu>0$. From the preceding inequalities, the matrix
	\[A(\mu)-c_1\mu I_2 = \begin{pmatrix}
		d_1\mu^2-c_1\mu-a_1 & a_0\\
		1 & d_2\mu^2-c_1\mu-1
	\end{pmatrix}\]
	has nonnegative determinant and nonpositive trace, where $I_2$ is the $2\times 2$ identity matrix. Hence both eigenvalues of $A(\mu)-c_1\mu I_2$ are nonpositive, so $\rho(\mu)-c_1\mu\leq 0$. Therefore,
	\[c_1\ge\frac{\rho(\mu)}{\mu} \ge\inf_{\lambda>0}\frac{\rho(\lambda)}{\lambda} =c_v^*.\qedhere\]
\end{proof}

Regarding the upper speed bound of co-invasion forced waves for system \eqref{(1.1)}, we further obtain the following result.

\begin{prop}\label{mt4.6}
	System \eqref{(1.3)} admits a bounded positive solution $(\phi_1,\phi_2,\phi_3)$ satisfying \eqref{(1.7)} only if $\min_{\lambda\geq 0} \Delta(\lambda,c_1)>0$.
\end{prop}
\begin{proof}
	When $c_1 = 0$, we have
	\[\min_{\lambda \ge 0} \Delta(\lambda, c_1) = \min_{\lambda \ge 0} \{\lambda^2 + f'(0)k(\infty)M - b\} = f'(0)k(\infty)M - b.\]
	If $f'(0)k(\infty)M \le b$, then
	\[\phi_1''(z) = -k(-z)f(\phi_1(z))\phi_2(z) + b\phi_1(z) \ge [b - f'(0)k(\infty)M]\phi_1(z) \ge 0, \quad z \in \mathbb{R}.\]
	This shows that $\phi_1$ is a bounded convex function on $\mathbb{R}$, and hence constant. Since $\phi_1(-\infty) = 0$, we obtain $\phi_1 \equiv 0$, contradicting the positivity of $\phi_1$. Thus $\min_{\lambda \ge 0} \Delta(\lambda, c_1) = f'(0)k(\infty)M - b > 0$.

	We next consider the case $c_1 > 0$. For any $c_1 > 0$, we have
	\[\Delta(\lambda, c_1) \to \infty \quad (\lambda \to \infty), \qquad \frac{\partial \Delta}{\partial \lambda}(0, c_1) = -c_1[1 + f'(0)k(\infty)M\tau] < 0,\]
	so there exists $\xi > 0$ such that $\min_{\lambda \ge 0} \Delta(\lambda, c_1) = \Delta(\xi, c_1)$. Since $\phi_2(-\infty) = 0$, there exists $Z$ such that
	\begin{equation}\label{(5.18)}
		f'(0)k(\infty)\phi_2(z) < b, \quad z \le Z.
	\end{equation}
	Since $\phi_1$ is bounded and $\xi > 0$, we have $e^{-\xi z}\phi_1(z) \to 0$ as $z \to \infty$, so there exists $z^* \ge Z$ such that
	\[e^{-\xi z^*}\phi_1(z^*) = \max_{z \ge Z} e^{-\xi z}\phi_1(z) > 0.\]
	Define $H(z) := \phi_1(z^*)e^{\xi(z - z^*)}$ for $z \in \mathbb{R}$. Then
	\begin{equation}\label{(5.17)}
		\phi_1(z) \le H(z) \quad (z \ge Z), \qquad \phi_1(z^*) = H(z^*).
	\end{equation}
	Set $w(z) := \phi_1(z) - H(z)$. By \eqref{(5.17)} and $\phi_1(-\infty) = H(-\infty) = 0$, we have
	\[w(z) \le 0 \quad (z \ge Z), \qquad w(-\infty) = 0.\]
	Suppose there exists $z_1 < Z$ such that $w(z_1) > 0$. Then $w$ attains a positive maximum on $(-\infty, Z)$; without loss of generality, assume that $w$ attains its maximum at $z_1$. Then
	\[w'(z_1) = 0, \quad w''(z_1) \le 0, \quad w(z_1 - c_1\tau) \le w(z_1),\]
	so \eqref{(5.18)} gives
	\[w''(z_1) - c_1 w'(z_1) - bw(z_1) + f'(0)k(\infty)\phi_2(z_1)w(z_1 - c_1\tau) \le [f'(0)k(\infty)\phi_2(z_1) - b]w(z_1) < 0.\]
	On the other hand, if $\Delta(\xi, c_1) \le 0$, then \eqref{(1.3)} yields
	\begin{align*}
		& w''(z_1) - c_1 w'(z_1) - bw(z_1) + f'(0)k(\infty)\phi_2(z_1)w(z_1 - c_1\tau) \\
		={}& \phi_1''(z_1) - c_1\phi_1'(z_1) - b\phi_1(z_1) + f'(0)k(\infty)\phi_2(z_1)\phi_1(z_1 - c_1\tau) \\
		{}& - [H''(z_1) - c_1 H'(z_1) - bH(z_1) + f'(0)k(\infty)\phi_2(z_1)H(z_1 - c_1\tau)] \\
		={}& f'(0)k(\infty)\phi_2(z_1)\phi_1(z_1 - c_1\tau) - k(-z_1)\phi_2(z_1)f(\phi_1(z_1 - c_1\tau)) \\
		{}& - [\xi^2 - c_1\xi - b + f'(0)k(\infty)\phi_2(z_1)e^{-\xi c_1\tau}]H(z_1) \\
		\ge{}& -\Delta(\xi, c_1)H(z_1) \ge 0,
	\end{align*}
	a contradiction. Hence $w(z) \le 0$ for all $z \in \mathbb{R}$. It follows that
	\[w'' - c_1 w' - bw \ge -f'(0)k(\infty)\phi_2(z)w(z - c_1\tau) \ge 0, \quad z \in \mathbb{R}.\]
	Since $w(z^*) = 0$, the strong maximum principle implies $w(z) \equiv 0$ on $\mathbb{R}$, so $\phi_1(z) = \phi_1(z^*)e^{\xi(z - z^*)}$, contradicting the boundedness of $\phi_1$. Therefore, for $c_1 > 0$, we also have $\min_{\lambda \ge 0} \Delta(\lambda, c_1) = \Delta(\xi, c_1) > 0$.
\end{proof}

By Lemma \ref{yl1.1}, $\min_{\lambda\geq 0} \Delta(\lambda,c_1)>0$ holds if and only if $c_1< c_*$. Hence, whenever $c_v^*<c_*$, $c_*$ is the supremum of admissible speeds for co-invasion forced waves, and this critical value cannot be attained.

\subsection{Multiplicity and front separation of co-invasion forced waves}
\begin{prop}\label{mt5.4}
	Fix $k$, $\tau\ge 0$, and $c_v^*\le c_1<c_*(\tau)$. Then system \eqref{(1.3)} admits uncountably many co-invasion forced waves with speed $c_1$. If $k$ is nonconstant, no two of these waves are spatial translates of each other.
\end{prop}
\begin{proof}
	By the proof of Proposition \ref{mt5.1}, for every sufficiently large $\eta$, there exists a co-invasion forced wave $\Phi^\eta(z)=(\phi_1^\eta(z),\phi_2^\eta(z),\phi_3^\eta(z))$ of \eqref{(1.3)}. When $c_1>c_v^*$, the upper and lower solutions in Lemma \ref{yl5.1} give, for $i=2,3$ and $z\le\nu^{-1}\ln\big(\frac{M}{p_i}\big)-\eta$,
	\[p_ie^{\nu\eta}-Dq_ie^{\mu\eta}e^{(\mu-\nu)z}\leq e^{-\nu z}\phi_i^\eta(z)\leq p_ie^{\nu\eta}.\]
	Since $\mu>\nu$, letting $z\to-\infty$ yields $\lim\limits_{z\to-\infty}e^{-\nu z}\phi_i^\eta(z)=p_i e^{\nu\eta}$, which is strictly increasing in $\eta$.

	When $c_1=c_v^*$, write $s_i(z+\eta)=\omega(-z)+b_i(\eta)$, where $b_2(\eta)=1-\omega\eta$ and $b_3(\eta)=1-\omega(\eta+\gamma)$. By the upper and lower solutions in Lemma \ref{yl5.5}, for $z<\min\{\xi_i-\eta,\zeta_i-\eta,0\}$,
	\[s_i(z+\eta)-D\sqrt{s_i(z+\eta)}\le\frac{e^{-\lambda_0z}\phi_i^\eta(z)}{p_i e^{\lambda_0\eta}}\le s_i(z+\eta).\]
	Dividing by $-z$ and letting $z\to-\infty$, we obtain $\lim\limits_{z\to-\infty}\frac{\phi_i^\eta(z)}{(-z)e^{\lambda_0z}}=\omega p_ie^{\lambda_0\eta}$, which is also strictly increasing in $\eta$. Therefore, there exist uncountably many co-invasion forced waves with speed $c_1$.

	Suppose now that $\Phi^{\eta_1}(z)$ and $\Phi^{\eta_2}(z)$ are two co-invasion forced waves of the same system and that there exists $0\ne\xi\in\mathbb{R}$ such that $\phi_i^{\eta_1}(z)=\phi_i^{\eta_2}(z+\xi)$ for all $z\in\mathbb{R}$ and $i=1,2,3$. From the $\phi_1$-equation of \eqref{(1.3)}, we obtain
	\[[k(-z)-k(-z-\xi)] f(\phi_1^{\eta_1}(z-c_1\tau))\phi_2^{\eta_1}(z)=0,\]
	whence $k(-z)=k(-z-\xi)$ for all $z\in\mathbb{R}$. Consequently,
	\[k(z)=\lim_{n\to\infty}k(z+n|\xi|)=k(\infty),\quad z\in\mathbb{R},\]
	contradicting the assumption that $k$ is nonconstant. This completes the proof.
\end{proof}
    Let $c_n \in [c_v^*, c_*)$ with $c_n \to (c_*)^-$, and let $\Phi^n = (u_n, v_n, w_n)$ be any co-invasion forced wave with speed $c_n$. By Lemma 3.1, we obtain
    \[0 < u_n(z) \leq \alpha, \qquad 0 < v_n(z), w_n(z) \leq M, \qquad z \in \mathbb{R}.\]
    Fix $\ell > \max\{b, a_1 + a_2 M + \alpha f'(0), 1\}$ and set $\mu_1 = 1$, $\mu_2 = d_1$, $\mu_3 = d_2$ as in Section 3. Since $0 < c_n < c_*$, the roots $\lambda_{i,n}^- < 0 < \lambda_{i,n}^+$ of $\mu_i\lambda^2 - c_n\lambda - \ell = 0$ satisfy $\lambda_{i,n}^+ - \lambda_{i,n}^- = \frac{\sqrt{c_n^2 + 4\mu_i\ell}}{\mu_i} < \frac{\sqrt{c_*^2 + 4\mu_i\ell}}{\mu_i}$ for $i = 1, 2, 3$. By the same argument as for \eqref{(3.1)}, we obtain
    \[
    \left|\frac{u_n'(z)}{u_n(z)}\right|, \quad \left|\frac{v_n'(z)}{v_n(z)}\right|, \quad \left|\frac{w_n'(z)}{w_n(z)}\right| \leq \Lambda, \qquad z \in \mathbb{R},
    \]
    where $\Lambda := \max_{i=1,2,3}\frac{\sqrt{c_*^2 + 4\mu_i\ell}}{\mu_i}$ is independent of $n$.

\begin{lemma}\label{yl5.6}
	There exists a constant $C>0$, independent of the choice of wave sequence, such that for any sequence of co-invasion forced waves $\{\Phi^n\}$, one can choose $z_n\in\mathbb{R}$ satisfying
	\[\sup_{|z|\le L_n}|\Phi^n(z_n+z)-E_1|\to 0,\quad \sup_{z\le z_n+L_n}u_n(z)\to 0,\]
	where $L_n=\frac{C}{\sqrt{c_*-c_n}}$. Moreover, if $k(-\infty)<k(\infty)$, then $z_n+L_n\to-\infty$.
\end{lemma}
\begin{proof}
	Since $\Delta(\lambda_*,c_*)=0$, we can choose $\mu>\lambda_*$ such that $\mu^2-c_*\mu<b$. Pick $\gamma$ satisfying $\max\{0,\mu^2-c_*\mu\}<\gamma<b$. Since $c_n\to (c_*)^-$, we have $\mu^2-c_n\mu<\gamma$ for all sufficiently large $n$. Because $v_n(-\infty)=0$, $f(u)\le f'(0)u$, and
	\[\frac{u_n(z-c_n\tau)}{u_n(z)}=\exp\left\{-\int_{z-c_n\tau}^z\frac{u_n'(r)}{u_n(r)}\,dr \right\} \le e^{\Lambda c_n\tau}\le e^{\Lambda c_*\tau},\]
	we have
	\begin{align*}
		0\le{}& b-\frac{u_n''(z)-c_nu_n'(z)}{u_n(z)}=k(-z)v_n(z)\frac{f(u_n(z-c_n\tau))}{u_n(z)}\\
		\le{}& k(\infty)f'(0)e^{\Lambda c_*\tau}v_n(z)\to 0,\quad z\to-\infty,
	\end{align*}
	that is, $\lim\limits_{z\to-\infty}\frac{u_n''(z)-c_nu_n'(z)}{u_n(z)}=b$. Hence there exists $a_n\in\mathbb{R}$ such that
	\[u_n''(z)-c_nu_n'(z)-\gamma u_n(z)>0, \quad \forall z\le a_n.\]
	Setting $H_n(z)=u_n(z)-u_n(a_n)e^{\mu(z-a_n)}$, we obtain
	\[H_n''(z)-c_nH_n'(z)-\gamma H_n(z)=u_n''(z)-c_nu_n'(z)-\gamma u_n(z)-(\mu^2-c_n\mu-\gamma)u_n(a_n)e^{\mu(z-a_n)}>0,\quad z\le a_n.\]
	Together with $H_n(a_n)=H_n(-\infty)=0$, this yields $H_n(z)\leq 0$ for all $z\le a_n$, i.e., $u_n(z)\le u_n(a_n)e^{\mu(z-a_n)}$ for $z\le a_n$. Consequently,
	\[0<e^{-\lambda_*z}u_n(z)\le u_n(a_n)e^{-\mu a_n}e^{(\mu-\lambda_*)z}\rightarrow 0,\quad z\to-\infty.\]
	On the other hand,
	\[0<e^{-\lambda_*z}u_n(z)\le \alpha e^{-\lambda_*z}\rightarrow 0,\quad z\to \infty.\]
	Therefore, for all sufficiently large $n$, $e^{-\lambda_*z}u_n(z)$ attains its maximum at some point $z_n\in\mathbb{R}$.

	Define
	\[P_n(z)=e^{-\lambda_*(z-z_n)}\frac{u_n(z)}{u_n(z_n)},\quad z\in\mathbb{R}.\]
	Then
	\[0<P_n(z)\le P_n(z_n)=1,\quad \frac{u_n'(z_n)}{u_n(z_n)}=\lambda_*,\quad \frac{u_n''(z_n)}{u_n(z_n)}\le\lambda_*^2,\quad \frac{u_n(z_n-c_n\tau)}{u_n(z_n)}\le e^{-\lambda_*c_n\tau}.\]
	Set $F_n(z)=k(\infty)M-k(-z)v_n(z)\ge 0$. Evaluating \eqref{(1.3)} at $z_n$ yields
	\begin{align*}
		0 &=\frac{u_n''(z_n)-c_nu_n'(z_n)}{u_n(z_n)}-b+k(-z_n)v_n(z_n)\frac{f(u_n(z_n-c_n\tau))}{u_n(z_n)}\\
		&\le \lambda_*^2-c_n\lambda_*-b+k(-z_n)v_n(z_n)f'(0)e^{-\lambda_*c_n\tau}\\
		&=\Delta(\lambda_*,c_n)-f'(0)e^{-\lambda_*c_n\tau}F_n(z_n),
	\end{align*}
	i.e., $f'(0)F_n(z_n)\le e^{\lambda_*c_n\tau}\Delta(\lambda_*,c_n)$. Now define
	\[Q_n(z)=P_n(z)+k(\infty)f'(0)M e^{-\lambda_*c_n\tau}\int_0^{c_n\tau}(c_n\tau-t)P_n(z-t)\,dt,\quad z\in\mathbb{R}.\]
	From $\big|\frac{P_n'}{P_n}\big|=\big|\frac{u_n'}{u_n}-\lambda_*\big|\le\Lambda+\lambda_*$, we obtain
	\[e^{-(\Lambda +\lambda_*)t}\le \frac{P_n(z-t)}{P_n(z)}=\exp \left\{ -\int_{z-t}^z\frac{P_n'(s)}{P_n(s)}\,ds \right\} \le e^{(\Lambda +\lambda_*)t},\quad 0\le t\le c_n\tau,\]
	and hence
	\begin{gather*}
		P_n(z)\le Q_n(z)\le P_n(z)\left[1+k(\infty)f'(0)Me^{-\lambda_*c_n\tau}\int_0^{c_n\tau}(c_n\tau -t)e^{(\Lambda +\lambda_*)t}\,dt \right] \le AP_n(z)\le A,\\
		P_n(z-c_n\tau)\ge e^{-(\Lambda +\lambda_*)c_n\tau}P_n(z)\ge \frac{e^{-(\Lambda +\lambda_*)c_n\tau}}{A}Q_n(z), \quad z\in\mathbb{R},
	\end{gather*}
	where $A=1+\frac{1}{2} k(\infty)f'(0)M(c_*\tau)^2 e^{(\Lambda+\lambda_*)c_*\tau}$. Direct calculation via integration by parts gives
	\begin{align*}
		\frac{d^2}{dz^2}\int_0^{c_n\tau}(c_n\tau-t)P_n(z-t)\,dt
		&=\int_0^{c_n\tau}(c_n\tau-t)P_n''(z-t)\,dt\\
		&=-\big[(c_n\tau-t)P_n'(z-t)\big]_0^{c_n\tau}-\int_0^{c_n\tau}P_n'(z-t)\,dt\\
		&=c_n\tau P_n'(z)-P_n(z)+P_n(z-c_n\tau),
	\end{align*}
	so
	\[Q_n''(z)=P_n''(z)+k(\infty)f'(0)M e^{-\lambda_*c_n\tau}\big[c_n\tau P_n'(z)-P_n(z)+P_n(z-c_n\tau)\big],\quad z\in\mathbb{R}.\]
	Consequently,
	\begin{equation}\label{(6.23)}
		\begin{aligned}
			& Q_n''(z)+\frac{\partial \Delta}{\partial \lambda}(\lambda_*,c_n)P_n'(z)+\Delta(\lambda_*,c_n)P_n(z)\\
			={}&P_n''(z)+(2\lambda_*-c_n)P_n'(z)+(\lambda_*^2-c_n\lambda_*-b)P_n(z)+k(\infty)f'(0)M e^{-\lambda_*c_n\tau}P_n(z-c_n\tau)\\
			={}&e^{-\lambda_*c_n\tau}P_n(z-c_n\tau)\left[k(\infty)f'(0)M-k(-z)v_n(z)\frac{f(u_n(z-c_n\tau))}{u_n(z-c_n\tau)}\right]\\
			\ge{}& f'(0)e^{-\lambda_*c_n\tau}F_n(z)P_n(z-c_n\tau)\ge\frac{f'(0)}{A}e^{-(\Lambda+2\lambda_*)c_*\tau} F_n(z)Q_n(z)\ge 0,\quad z\in\mathbb{R}.
		\end{aligned}
	\end{equation}
	Since $\Delta(\lambda_*,c_*)=\partial_\lambda\Delta(\lambda_*,c_*)=0$, the mean value theorem gives
	\begin{align*}
		&\Delta(\lambda_*,c_n)=\Delta(\lambda_*,c_n)-\Delta(\lambda_*,c_*)\le\max_{c\in[c_v^*,c_*]}\left|\frac{\partial\Delta}{\partial c_1}(\lambda_*,c)\right|(c_*-c_n),\\
		&\left|\frac{\partial\Delta}{\partial\lambda}(\lambda_*,c_n)\right|=\left|\frac{\partial\Delta}{\partial\lambda}(\lambda_*,c_n)-\frac{\partial\Delta}{\partial\lambda}(\lambda_*,c_*)\right|\le\max_{c\in[c_v^*,c_*]}\left|\frac{\partial^2\Delta}{\partial c_1\partial\lambda}(\lambda_*,c)\right|(c_*-c_n).
	\end{align*}
	Therefore,
	\begin{align*}
		\frac{\partial\Delta}{\partial\lambda}(\lambda_*,c_n)P_n'(z)+\Delta(\lambda_*,c_n)P_n(z)
		\le{}& \left|\frac{\partial\Delta}{\partial\lambda}(\lambda_*,c_n)\right||P_n'(z)|+|\Delta(\lambda_*,c_n)|P_n(z)\\
		\le{}& \left[(\Lambda+\lambda_*)\left|\frac{\partial\Delta}{\partial\lambda}(\lambda_*,c_n)\right|+|\Delta(\lambda_*,c_n)|\right]P_n(z)\\
		\le{}& (\Lambda+\lambda_*)\left|\frac{\partial\Delta}{\partial\lambda}(\lambda_*,c_n)\right|+|\Delta(\lambda_*,c_n)|\\
		\le{}& \max\{1,\Lambda+\lambda_*\}\left[\left|\frac{\partial\Delta}{\partial\lambda}(\lambda_*,c_n)\right|+|\Delta(\lambda_*,c_n)|\right]\\
		\le{}& D\rho_n,\quad z\in\mathbb{R},
	\end{align*}
	where $D=\big(\max_{c\in[c_v^*,c_*]}\big|\frac{\partial\Delta}{\partial c_1}(\lambda_*,c)\big|+\max_{c\in[c_v^*,c_*]}\big|\frac{\partial^2\Delta}{\partial c_1\partial\lambda}(\lambda_*,c)\big|\big)\cdot \max\{1,\Lambda+\lambda_*\}$ and $\rho_n=c_*-c_n$. Combining this with \eqref{(6.23)} yields
	\begin{equation}\label{(6.24)}
		Q_n''(z)+D\rho_n \ge\frac{f'(0)}{A}e^{-(\Lambda+2\lambda_*)c_*\tau} F_n(z)Q_n(z)\ge 0,\quad z\in\mathbb{R}.
	\end{equation}
	Since $Q_n''(z)\ge-D\rho_n$ and $0<Q_n(z)\leq A$, Taylor's formula gives
	\[A\ge Q_n(z+t) \ge Q_n(z)+tQ_n'(z)-\frac{1}{2}D\rho_nt^2>tQ_n'(z)-\frac{1}{2}D\rho_nt^2,\quad z,t\in\mathbb{R}.\]
	Taking $t=\pm \frac{1}{\sqrt{\rho_n}}$ yields
	\[-\left(A+\frac{D}{2}\right)\sqrt{\rho_n}\leq Q_n'(z)\le \left(A+\frac{D}{2}\right)\sqrt{\rho_n}.\]
	Set $C=\frac{1}{4\big(A+\frac{D}{2}\big)}$, $L_n=\frac{C}{\sqrt{\rho_n}}$, and $I_n=[z_n-2L_n,z_n+2L_n]$. Suppose to the contrary that $\sup_{z\in I_n}F_n(z)\nrightarrow 0$. Since $F_n\ge 0$ and $F_n$ is continuous on $I_n$, there exist $\varepsilon_0>0$ and $t_{n_j}\in I_{n_j}$ such that
	\[F_{n_j}(t_{n_j})=\max_{z\in I_{n_j}}F_{n_j}(z)\ge\varepsilon_0.\]
	By \eqref{(6.24)}, we have
	\begin{equation}\label{(6.26)}
		\begin{aligned}
			0\le{}& \frac{f'(0)}{A}e^{-(\Lambda+2\lambda_*)c_*\tau}\int_0^1F_{n_j}(t_{n_j}+r)Q_{n_j}(t_{n_j}+r)\,dr\\
			\le{}&\int_0^1[Q_{n_j}''(t_{n_j}+r)+D\rho_{n_j}]\,dr= Q_{n_j}'(t_{n_j}+1)-Q_{n_j}'(t_{n_j})+D\rho_{n_j}\\
			\le{}& 2\left(A+\frac{D}{2}\right)\sqrt{\rho_{n_j}}+D\rho_{n_j}\to 0,\quad j\to\infty.
		\end{aligned}
	\end{equation}
	From $Q_n(z_n)\ge P_n(z_n)=1$, it follows that
	\begin{equation}\label{(6.25)}
		Q_n(z)\ge Q_n(z_n)-\left(A+\frac{D}{2}\right)\sqrt{\rho_n}|z-z_n|\ge 1-2\left(A+\frac{D}{2}\right)\sqrt{\rho_n}L_n=1-2\left(A+\frac{D}{2}\right)C=\frac{1}{2},\quad z\in I_n.
	\end{equation}
	In particular, $\frac{1}{2}\leq Q_{n_j}(t_{n_j})\leq A$. Passing to a subsequence if necessary, we may assume $Q_{n_j}(t_{n_j})\to\ell\ge\frac{1}{2}$. Moreover, since
	\[\sup_{0\le r\le 1}|Q_{n_j}(t_{n_j}+r)-Q_{n_j}(t_{n_j})|\le \left(A+\frac{D}{2}\right)\sqrt{\rho_{n_j}}\to 0,\]
	$Q_{n_j}(t_{n_j}+\cdot)$ converges uniformly to $\ell$ on $[0,1]$. Passing to a further subsequence, we may assume that $F_{n_j}(t_{n_j}+\cdot)=k(\infty)M-k(-t_{n_j}-\cdot)v_{n_j}(t_{n_j}+\cdot)$ converges uniformly on $[0,1]$ to a continuous nonnegative function $F$. Then \eqref{(6.26)} yields $\frac{f'(0)\ell}{A}e^{-(\Lambda+2\lambda_*)c_*\tau}\int_0^1F(r)\,dr=0$, so $\int_0^1F(r)\,dr=0$. Hence $0=F(0)=\lim\limits_{j\to\infty}F_{n_j}(t_{n_j})\geq \varepsilon_0$, a contradiction. Therefore $\sup\limits_{z\in I_n}F_n(z)\rightarrow 0$.

	Since $v_n\ge 0$ and $k(-z)\le k(\infty)$, we have
	\[F_n(z)-k(\infty)\big(M-v_n(z)\big)=\big(k(\infty)-k(-z)\big)v_n(z)\ge 0,\]
	whence
	\[\sup_{z\in I_n}|v_n(z)-M|\le \frac{1}{k(\infty)}\sup_{z\in I_n}F_n(z)\rightarrow 0.\]
	Suppose $\sup_{|z|\le L_n}|\Phi^n(z_n+z)-E_1|\nrightarrow 0$. Then there exist $\varepsilon_0>0$ and $\xi_{n_j}\in[z_{n_j}-L_{n_j},z_{n_j}+L_{n_j}]$ such that $|\Phi^{n_j}(\xi_{n_j})-E_1|\geq \varepsilon_0$. Passing to a subsequence if necessary, we may assume that $\Phi^{n_j}(\xi_{n_j}+z)\to (U(z),V(z),W(z))$ locally uniformly on $\mathbb{R}$. Then $V(0)=M$ and $V(z)\le M$, so $V'(0)=0$ and $V''(0)\le 0$. From \eqref{(1.3)}, we deduce
	\begin{align*}
		0=c_*V'(0)={}& d_1V''(0)+a_0W(0)-a_1V(0)-a_2V^2(0)-f(U(0))V(0)\\
		={}& d_1V''(0)+a_0(W(0)-M)-Mf(U(0))\le 0,
	\end{align*}
	which forces $U(0)=0$ and $W(0)=M$. Thus
	\[0=|(U(0),V(0),W(0))-E_1| =\lim_{j\to\infty}|\Phi^{n_j}(\xi_{n_j})-E_1|\ge\varepsilon_0,\]
	a contradiction. Consequently,
	\[\lim_{n\to\infty}\sup_{|z|\le L_n}\big|\Phi^n(z_n+z)-E_1\big|=0.\]
	Set $r_n=z_n+2L_n$; then $P_n(r_n) \ge \frac{1}{A}Q_n(r_n) \ge \frac{1}{2A}$. For $z\le z_n+L_n$, using $P_n\le 1$ and $u_n\le\alpha$, we obtain
	\[u_n(z)=u_n(r_n)e^{\lambda_*(z-r_n)} \frac{P_n(z)}{P_n(r_n)} \le 2A\alpha e^{-\lambda_*L_n},\]
	so $\sup_{z\le z_n+L_n}u_n(z)\to 0$. Moreover, since $r_n\in I_n$, we have
	\[0\le M[k(\infty)-k(-r_n)]\le F_n(r_n)\rightarrow 0,\]
	i.e., $k(-r_n)\to k(\infty)$. If $k(-\infty)<k(\infty)$, then $\{r_n\}$ has no subsequence tending to $\infty$; hence $\{r_n\}$ is bounded above, and thus $z_n+L_n=r_n-L_n\to-\infty$.
\end{proof}

\begin{proof}[Proof of Theorem \ref{dl2.6}]
	Assertion (1) follows from Proposition \ref{mt5.4}, and assertion (2) is given by Lemma \ref{yl5.6}. For $0<\theta<M$ and $\delta>0$, Lemma \ref{yl5.6} implies that for all sufficiently large $n$,
	\[v_n(z_n-L_n)>\theta,\quad \sup_{z\le z_n+L_n}u_n(z)<\delta.\]
	Since $v_n(-\infty)=0<\theta$, the set $S:=\{z:v_n(z)\ge\theta\}$ is bounded below; moreover, $z_n-L_n\in S$, so $x_n\in\mathbb{R}$ and $x_n\le z_n-L_n$. On the other hand, $\{z:u_n(z)\ge\delta\}\subseteq(z_n+L_n,\infty)$, whence $y_n\ge z_n+L_n$ (with the convention $y_n=\infty$ if the set is empty). Therefore,
	\[x_n\le z_n-L_n<z_n<z_n+L_n\le y_n,\qquad y_n-x_n\ge 2L_n\to \infty.\]
	When $k(-\infty)<k(\infty)$, Lemma \ref{yl5.6} yields $z_n+L_n\to-\infty$, and hence $x_n\to-\infty$.
\end{proof}

\section{Asymptotic behavior of forced waves at $\infty$}
\hspace*{\parindent}In what follows, for any solution $(\phi_1,\phi_2,\phi_3)$ of system \eqref{(1.3)}, we denote
\[\phi_i^{-}:=\liminf_{z \rightarrow \infty} \phi_i(z),\quad \phi_i^{+}:=\limsup_{z \rightarrow \infty} \phi_i(z),\quad i=1,2,3.\]

\subsection{Persistence of forced waves}
We first establish the persistence of $\phi_i$ ($i=1,2,3$).

\begin{lemma}\label{yl4.6}
	Any bounded positive solution $(\phi_1,\phi_2,\phi_3)$ of system \eqref{(1.3)} satisfies
	\[\phi_i^-\ge s_\alpha:=M-\frac{f(\alpha)}{a_2}>0,\quad i=2,3.\]
\end{lemma}
\begin{proof}
	Define
	\[P(z)=Q'(z)-c_1H(z),\]
	where $H(z)=\phi_2(z)+a_0\phi_3(z)$ and $Q(z)=d_1\phi_2(z)+a_0d_2\phi_3(z)$. Setting $d_*=\min\{d_1,d_2\}$ and $d^*=\max\{d_1,d_2\}$, we have
	\begin{equation}\label{(5.2)}
		d_*H(z)\le Q(z)\le d^*H(z).
	\end{equation}
	Suppose $\liminf_{z\to \infty}Q(z)=0$. By Lemma \ref{yl4.7}, there exists $\{z_n\}$ such that
	\[z_n\to\infty,\quad Q(z_n)\to 0,\quad Q'(z_n)\to 0 \quad (n \to \infty).\]
	It follows from \eqref{(5.2)} that $H(z_n)\to 0$ as $n\to\infty$, and hence
	\[P(z_n)=Q'(z_n)-c_1H(z_n) \rightarrow 0 \quad (n \to \infty).\]
	Fix $R>0$ and choose $0<\delta<\min\big\{Q(R),\frac{d_1r}{2a_2}\big\}$, where $r=a_0-a_1-f(\alpha)$. Since $Q(z_n)\to 0$ as $n\to\infty$, we may assume $Q(z_n)<\delta$. Define
	\[\xi_n:=\max\{z\in[R,z_n]:Q(z)=\delta\}\]
	(the last point before $z_n$ at which $Q$ crosses the level $\delta$). Then
	\[Q(\xi_n)=\delta,\quad Q'(\xi_n)\le 0,\quad Q(z)<\delta \quad (\xi_n<z\le z_n).\]
	Consequently,
	\[\phi_2(z)\le\frac{Q(z)}{d_1} \le \frac{\delta}{d_1}<\frac{r}{2a_2},\quad z\in [\xi_n,z_n].\]
	From \eqref{(1.3)}, we obtain
	\[P'(z)=-\phi_2(z)\big[a_0-a_1-a_2\phi_2(z)-f(\phi_1(z))\big]\le-\phi_2(z)\big[r-a_2\phi_2(z)\big]\le-\frac{r}{2}\phi_2(z)<0,\quad z\in [\xi_n,z_n].\]
	When $c_1>0$, we deduce
	\[P(z_n)\leq P(\xi_n) =Q'(\xi_n)-c_1H(\xi_n) \le -c_1H(\xi_n) \le -\frac{c_1}{d^*}Q(\xi_n) =-\frac{c_1\delta}{d^*}<0,\]
	contradicting $P(z_n)\to 0$ ($n\to\infty$). When $c_1=0$, the choice of $\delta$ and the expression for $P'(z)$ yield
	\[Q''(z)=P'(z)<0,\quad z\in\{y\in\mathbb{R}:Q(y)\leq\delta\}.\]
	From $Q(z_n)<\delta$ and $Q'(z_n)<0$, it follows that
	\[Q(z)<\delta,\quad Q'(z)\leq Q'(z_n)=P(z_n)<P(\xi_n)=Q'(\xi_n)\le 0,\quad z\geq z_n.\]
	Hence
	\[Q(z)\leq Q(z_n)+Q'(z_n)(z-z_n)\to-\infty,\quad z\to \infty,\]
	contradicting $Q(z)>0$. Therefore,
	\[\liminf_{z\to \infty}Q(z)>0.\]

	By Lemma \ref{yl4.7}, there exists $\{\xi_n\}$ such that
	\[\xi_n\to\infty,\quad \phi_2(\xi_n)\to \phi_2^-,\quad \phi_2'(\xi_n)\to 0 \quad (n \to \infty),\quad \liminf_{n \rightarrow \infty} \phi_2''(\xi_n)\geq 0.\]
	Combining this with Lemma \ref{yl3.5}, we obtain
	\begin{equation}\label{(5.3)}
		\begin{aligned}
			0&=\liminf_{n \rightarrow \infty}\big[d_1 \phi_2''(\xi_n)-c_1 \phi_2'(\xi_n)+a_0\phi_3(\xi_n)-a_1\phi_2(\xi_n)-a_2\phi_2^2(\xi_n)-f(\phi_1(\xi_n))\phi_2(\xi_n)\big]\\
			&\geq a_0\liminf_{n \rightarrow \infty}\phi_3(\xi_n)-a_1\phi_2^--a_2(\phi_2^-)^2-f(\alpha)\phi_2^-.
		\end{aligned}
	\end{equation}
	If $\phi_2^-=0$, then $\liminf_{n \rightarrow \infty}\phi_3(\xi_n)=0$, which implies $\liminf_{n \rightarrow \infty}Q(\xi_n)=0$, a contradiction. Hence $\phi_2^->0$. For $\phi_3^-$, Lemma \ref{yl4.7} gives a sequence $\{\zeta_n\}$ such that
	\[\zeta_n\to\infty,\quad \phi_3(\zeta_n)\to \phi_3^-,\quad \phi_3'(\zeta_n)\to 0 \quad (n \to \infty),\quad \liminf_{n \rightarrow \infty} \phi_3''(\zeta_n)\geq 0.\]
	Evaluating \eqref{(1.3)} at $\zeta_n$ yields
	\[0=\liminf_{n \rightarrow \infty}\big[d_2 \phi_3''(\zeta_n)-c_1 \phi_3'(\zeta_n)+\phi_2(\zeta_n)-\phi_3(\zeta_n)\big]\geq \liminf_{n \rightarrow \infty}\phi_2(\zeta_n)-\phi_3^-,\]
	so $\phi_3^-\geq \phi_2^->0$. Combining this with \eqref{(5.3)} gives $\phi_2^-[a_0-a_1-a_2\phi_2^--f(\alpha)]\leq 0$, whence $\phi_3^-\geq \phi_2^-\geq s_{\alpha}$.
\end{proof}

\begin{lemma}\label{yl4.4}
	If $f'(0)k(-\infty)M>b$, then any bounded positive solution $(\phi_1,\phi_2,\phi_3)$ of system \eqref{(1.3)} satisfies $\phi_1^->0$.
\end{lemma}
\begin{proof}
	Suppose $\phi_1^{-}=0$. Then there exists $z_n \rightarrow \infty$ ($n\to\infty$) such that $\phi_1(z_n) \rightarrow 0$. By \eqref{(3.1)}, we have $\phi_1'(z_n)\to 0$ as $n\to\infty$. Define $\Phi_i^n(z):=\phi_i(z+z_n)$ for $z \in \mathbb{R}$ and $i=1,2,3$. By standard elliptic estimates and the Arzel\`a--Ascoli theorem, passing to a subsequence if necessary, we may assume that
	\[(\Phi_1^n, \Phi_2^n, \Phi_3^n) \rightarrow (\Phi_1, \Phi_2, \Phi_3)\]
	locally uniformly on $\mathbb{R}$. Then $\Phi_1(z)\geq 0$ for $z\in\mathbb{R}$ and $\Phi_1(0)=\lim\limits_{n \rightarrow \infty} \Phi_1^n(0)=\lim\limits_{n \rightarrow \infty} \phi_1(z_n)=0$. From \eqref{(1.3)},
	\[\Phi_1''-c_1\Phi_1'-b\Phi_1= -k(-\infty)f\bigl(\Phi_1(z-c_1\tau)\bigr)\Phi_2 \le 0.\]
	By the strong maximum principle, $\Phi_1 \equiv 0$. Consequently, \eqref{(1.3)} reduces to
	\[\begin{cases}
		d_1\Phi_2''-c_1\Phi_2' +a_0\Phi_3-a_1\Phi_2-a_2\Phi_2^2=0,\\
		d_2\Phi_3''-c_1\Phi_3'+\Phi_2-\Phi_3=0.
	\end{cases}\]
	Arguing as in Lemma \ref{yl3.5}, we obtain
	\[\inf_{z\in\mathbb{R}}\Phi_2(z)\big(a_0-a_1-a_2\inf_{z\in\mathbb{R}}\Phi_2(z)\big)\leq 0,\quad \inf_{z\in\mathbb{R}}\Phi_3(z)\geq \inf_{z\in\mathbb{R}}\Phi_2(z).\]
	By Lemma \ref{yl4.6}, for every $z\in\mathbb{R}$ we have $\Phi_i(z) \ge \liminf\limits_{y\to \infty}\phi_i(y)>0$ ($i=2,3$). By the arbitrariness of $z$,
	\[\inf_{z\in\mathbb{R}}\Phi_i(z) \ge \liminf_{y\to \infty}\phi_i(y)>0, \quad i=2,3,\]
	whence
	\[\inf_{z\in\mathbb{R}}\Phi_3(z)\geq \inf_{z\in\mathbb{R}}\Phi_2(z)\geq M.\]
	On the other hand, Lemma \ref{yl3.5} gives $\Phi_i(z)=\lim\limits_{n \rightarrow \infty} \phi_i(z+z_n)\leq M$ for all $z\in\mathbb{R}$ and $i=2,3$, so $\Phi_2\equiv\Phi_3\equiv M$.

	Choose $\mu$ satisfying $b<\mu<f'(0)k(-\infty)M$. We claim that there exist $Z>0$ and $\delta>0$ such that for all $z\in \{y:y\ge Z,\ \phi_1(y)\le\delta\}$,
	\[k(-z)\phi_2(z)f\bigl(\phi_1(z-c_1\tau)\bigr) \ge\mu\phi_1(z-c_1\tau).\]
	Otherwise, there exists a sequence $\{z_n\}$ such that
	\begin{equation}\label{(5.13)}
		z_n\ge n,\quad 0<\phi_1(z_n)\le\frac{1}{n},\quad k(-z_n)\phi_2(z_n) \frac{f\bigl(\phi_1(z_n-c_1\tau)\bigr)}{\phi_1(z_n-c_1\tau)}<\mu.
	\end{equation}
	By the above argument, passing to a subsequence if necessary, we may assume $(\Phi_1^n,\Phi_2^n,\Phi_3^n) \to (0,M,M)$ locally uniformly on $\mathbb{R}$. Hence
	\[\lim_{n \to \infty}\phi_2(z_n) =\Phi_2(0)=M,\quad \lim_{n \to \infty}\phi_1(z_n-c_1\tau) =\Phi_1(-c_1\tau)=0.\]
	By \textbf{(H4)}, it follows that
	\[\lim_{n \to \infty} k(-z_n)\phi_2(z_n) \frac{f\bigl(\phi_1(z_n-c_1\tau)\bigr)}{\phi_1(z_n-c_1\tau)}= k(-\infty)f'(0)M>\mu.\]
	Thus there exists $N$ such that for all $n>N$,
	\[k(-z_n)\phi_2(z_n) \frac{f\bigl(\phi_1(z_n-c_1\tau)\bigr)}{\phi_1(z_n-c_1\tau)}>\frac{k(-\infty)Mf'(0)+\mu}{2} >\mu,\]
	contradicting \eqref{(5.13)}. This proves the claim.

	Choose $0<\varepsilon<\min\{1,\delta,\phi_1(Z)\}$ sufficiently small. For sufficiently large $N'$, whenever $n \geq N'$, we have $z_n>Z$ and $\phi_1(z_n)<\varepsilon$. Define
	\[\xi_n :=\max\big\{z\in[Z,z_n]:\phi_1(z)=\varepsilon\big\}.\]
	Since $\phi_1(Z)>\varepsilon>\phi_1(z_n)$, the set $\{z\in[Z,z_n]:\phi_1(z)=\varepsilon\}$ is nonempty and compact, so $\xi_n$ is well defined. If there existed $z_0 \in (\xi_n, z_n]$ with $\phi_1(z_0)>\varepsilon$, the intermediate value theorem would yield $\xi_n' \in (z_0, z_n)$ such that $\phi_1(\xi_n')=\varepsilon$, contradicting the definition of $\xi_n$. Thus $0<\phi_1(z) < \varepsilon$ for all $z \in (\xi_n, z_n]$. Moreover,
	\[\phi_1'(\xi_n) = \lim_{h\to 0^+} \frac{\phi_1(\xi_n+h)-\phi_1(\xi_n)}{h}= \lim_{h\to 0^+} \frac{\phi_1(\xi_n+h)-\varepsilon}{h}\leq 0.\]
	By \eqref{(3.1)} and integration by parts,
	\[\varepsilon^2-\phi_1(z_n)^2 =-2\int_{\xi_n}^{z_n}\phi_1(z)\phi_1'(z)\,dz \le 2\int_{\xi_n}^{z_n}\phi_1(z)|\phi_1'(z)|\,dz\le 2\Lambda\int_{\xi_n}^{z_n}\phi_1(z)\,dz.\]
	Integrating the $\phi_1$-equation of \eqref{(1.3)} over $[\xi_n,z_n]$, we obtain
	\begin{align*}
		0 \geq{}& \int_{\xi_n}^{z_n}\phi_1''(z)\,dz -c_1\int_{\xi_n}^{z_n}\phi_1'(z)\,dz +\mu\int_{\xi_n}^{z_n}\phi_1(z-c_1\tau)\,dz -b\int_{\xi_n}^{z_n}\phi_1(z)\,dz \\
		={}& \phi_1'(z_n)-\phi_1'(\xi_n) -c_1\phi_1(z_n)+c_1\varepsilon +\mu\int_{\xi_n-c_1\tau}^{\xi_n}\phi_1(z)\,dz +\mu\int_{\xi_n}^{z_n}\phi_1(z)\,dz \\
		{}& -\mu\int_{z_n-c_1\tau}^{z_n}\phi_1(z)\,dz -b\int_{\xi_n}^{z_n}\phi_1(z)\,dz \\
		={}& \phi_1'(z_n)-\phi_1'(\xi_n) -c_1\phi_1(z_n)+c_1\varepsilon +\mu\int_{\xi_n-c_1\tau}^{\xi_n}\phi_1(z)\,dz \\
		{}& -\mu\int_{z_n-c_1\tau}^{z_n}\phi_1(z)\,dz +(\mu-b)\int_{\xi_n}^{z_n}\phi_1(z)\,dz\\
		\geq{}& \phi_1'(z_n)-c_1\phi_1(z_n) -\mu\int_{z_n-c_1\tau}^{z_n}\phi_1(z)\,dz+(\mu-b)\int_{\xi_n}^{z_n}\phi_1(z)\,dz\\
		\geq{}& \phi_1'(z_n)-c_1\phi_1(z_n) -\mu c_1\tau\max_{\eta\in[-c_1\tau,0]}\phi_1(z_n+\eta)+(\mu-b)\frac{\varepsilon^2-\phi_1(z_n)^2}{2\Lambda}.
	\end{align*}
	Since $\phi_1(z_n+\cdot)\to 0$ locally uniformly, we have $\max_{\eta\in[-c_1\tau,0]}\phi_1(z_n+\eta)\to 0$. Combining this with $\phi_1'(z_n)\to 0$ and letting $n\to\infty$ gives $0\ge\frac{(\mu-b)\varepsilon^2}{2\Lambda}>0$, a contradiction.
\end{proof}

\subsection{Convergence of forced waves}
\begin{prop}\label{mt4.2}
	If $f'(0)k(-\infty)M\leq b$, then any bounded positive solution $(\phi_1,\phi_2,\phi_3)$ of system \eqref{(1.3)} satisfies
	\[(\phi_1, \phi_2, \phi_3)(\infty)=E_1.\]
\end{prop}
\begin{proof}
	Let $L:=\phi_1^+$. By Lemma \ref{yl4.7}, there exists $\{\xi_n\}$ such that
	\[\lim_{n\to\infty} \xi_n=\infty,\quad \lim_{n\to\infty} \phi_1(\xi_n)=\limsup_{z\to\infty} \phi_1(z),\quad \lim_{n \rightarrow \infty}\phi_1'(\xi_n)= 0,\quad \limsup_{n \rightarrow \infty} \phi_1''(\xi_n)\leq 0.\]
	Since $\phi_1(\xi_n-c_1\tau)$ and $\phi_2(\xi_n)$ are bounded, passing to a subsequence if necessary, we may assume
	\[\phi_1(\xi_n-c_1\tau)\to \ell\in[0,L],\quad \phi_2(\xi_n)\to m\in [s_{\alpha},M].\]
	Evaluating \eqref{(1.3)} at $\xi_n$ gives
	\begin{equation}\label{(4.10)}
		b\phi_1(\xi_n)=\phi_1''(\xi_n)-c_1 \phi_1'(\xi_n)+k(-\xi_n)f(\phi_1(\xi_n-c_1\tau))\phi_2(\xi_n).
	\end{equation}
	If $L>0$, then since $g$ is strictly decreasing and $f(u)\leq uf'(0)$, we have $f(u)<f'(0)L$ for $0\leq u\leq L$. When $k(-\infty)=0$, taking the limit superior in \eqref{(4.10)} yields $bL\leq 0$, a contradiction. When $k(-\infty)>0$, taking the limit superior in \eqref{(4.10)} gives
	\[bL\leq k(-\infty)f(\ell)m\leq k(-\infty)Mf(\ell)<f'(0)k(-\infty)ML,\]
	i.e., $b<f'(0)k(-\infty)M$, again a contradiction. Hence $L=0$. Together with $\phi_1(z)>0$, this gives $\phi_1(\infty)=0$.

	For $\phi_2^-$, Lemma \ref{yl4.7} yields a sequence $\{\eta_n\}$ such that
	\[\lim_{n \rightarrow \infty}\eta_n=\infty,\quad \lim_{n \rightarrow \infty}\phi_2(\eta_n)=\phi_2^-,\quad \lim_{n \rightarrow \infty}\phi_2'(\eta_n)= 0,\quad \liminf_{n \rightarrow \infty} \phi_2''(\eta_n)\geq 0.\]
	Evaluating the $\phi_2$-equation of \eqref{(1.3)} at $\eta_n$ gives
	\[c_1 \phi_2'(\eta_n)=d_1 \phi_2''(\eta_n)+a_0\phi_3(\eta_n)-a_1\phi_2(\eta_n)-a_2\phi_2^2(\eta_n)-f(\phi_1(\eta_n))\phi_2(\eta_n).\]
	Taking the limit inferior yields
	\begin{equation}\label{(4.12)}
		0\geq a_0\phi_3^- -a_1\phi_2^- -a_2(\phi_2^-)^2.
	\end{equation}
	Applying a similar argument to the $\phi_3$-equation of \eqref{(1.3)} gives
	\begin{equation}\label{(4.13)}
		\phi_2^-\leq \phi_3^-\leq\phi_3^+\leq\phi_2^+.
	\end{equation}
	From \eqref{(4.12)} and \eqref{(4.13)}, we obtain
	\[a_0\phi_2^- -a_1\phi_2^- -a_2(\phi_2^-)^2=a_2\phi_2^-(M-\phi_2^-)\leq 0.\]
	By Lemma \ref{yl4.6}, $\phi_2^->0$, so $\phi_2^-\geq M$. By Lemma \ref{yl3.5}, $\phi_2^-\leq \phi_2^+\leq M$, whence $\phi_2^-= M$. Applying \eqref{(4.13)} once more gives $\phi_2^-= \phi_3^-=\phi_3^+=\phi_2^+=M$, i.e., $\phi_2(\infty)=\phi_3(\infty)=M$.
\end{proof}

Next, by constructing a Lyapunov functional, we show that when $f'(0)k(-\infty)M>b$ and \textbf{(H3)} holds, any bounded positive solution $(\phi_1,\phi_2,\phi_3)$ of system \eqref{(1.3)} converges to the positive equilibrium $E_*$ as $z\to\infty$.

\begin{prop}\label{mt4.3}
	If $f'(0)k(-\infty)M>b$ and \textbf{(H3)} holds, then any bounded positive solution $(\phi_1,\phi_2,\phi_3)$ of system \eqref{(1.3)} satisfies
	\[(\phi_1, \phi_2, \phi_3)(\infty)=E_*.\]
\end{prop}
\begin{proof}
	Set $f^*=f(u^*)$ and $h(r)=r-1-\ln r$ for $r>0$. Since $f'(0)>0$ and $f$ is nondecreasing, $f(u)>0$ for $u>0$, and hence $f^*>0$. By Lemma \ref{yl3.5}, $0<\phi_1(z)\le\alpha$ and $0<\phi_i(z)\le M$ ($i=2,3$). From \eqref{(1.4)}, $k(\infty)Mf(\alpha)=b\alpha$, and \textbf{(H1)}, \textbf{(H4)}, \textbf{(H6)}, we have
	\begin{align*}
		&f(\alpha)\le \alpha f'(0) <a_2M,\\
		&f(\alpha)=\frac{b\alpha}{k(\infty)M}=\frac{k(-\infty)}{k(\infty)}\frac{\alpha}{M}\frac{f^*}{u^*}\,v^*\le \frac{\alpha f'(0)}{M}\,v^*<a_2v^*,\\
		&\frac{\alpha f^*}{u^*} \le \alpha f'(0)<a_2M=a_2v^*+f^*,\\
		&s_\alpha-\frac{f^*}{a_2}=M-\frac{f(\alpha)}{a_2}-\frac{f^*}{a_2}=\frac{a_2M-f^*-f(\alpha)}{a_2}=\frac{a_2v^*-f(\alpha)}{a_2}>0.
	\end{align*}
	Hence we may choose $\kappa$ such that
	\[\max\left\{\frac{f(\alpha)}{f^*}, \frac{\alpha}{u^*}-1, \frac{v^*}{s_\alpha}\right\}<\kappa<\frac{a_2v^*}{f^*}.\]
	Since $u^*<\alpha$ and $f$ is nondecreasing, $\kappa>\frac{f(\alpha)}{f^*}\ge 1$. Moreover, $\frac{M}{v^*}=1+\frac{f^*}{a_2v^*}<1+\frac{1}{\kappa}<2$, so $1-\kappa(r-1)>0$ for $0<r\le \frac{M}{v^*}$. Define
	\[H(r)=\frac{1}{(1+\kappa)^2}h\left(\frac{1-\kappa(r-1)}{r}\right),\quad 0<r\le \frac{M}{v^*}.\]
	Since $h\ge 0$, we have $H\ge 0$ and $H(1)=0$. Direct differentiation gives
	\[H'(r)=\frac{r-1}{r^2[1-\kappa(r-1)]},\quad H''(r)=\frac{2-r+2\kappa(r-1)^2}{r^3[1-\kappa(r-1)]^2}>0.\]
	Consider the Lyapunov functional
	\begin{align*}
		V(z) ={}& \frac{1}{k(-\infty)} \left[ c_1 u^* h\left(\frac{\phi_1(z)}{u^*}\right) - \left(1 - \frac{u^*}{\phi_1(z)}\right)\phi_1'(z) \right] + \left[c_1 v^* H\left(\frac{\phi_2(z)}{v^*}\right) - d_1H'\left(\frac{\phi_2(z)}{v^*}\right)\phi_2'(z) \right] \\
		{}& + a_0 \left[ c_1 v^* H\left(\frac{\phi_3(z)}{v^*}\right) - d_2H'\left(\frac{\phi_3(z)}{v^*}\right)\phi_3'(z) \right] + f^* v^* \int_{z-c_1\tau}^z h\left(\frac{f(\phi_1(\xi))}{f^*}\right) d\xi.
	\end{align*}
	Then
	\begin{equation}\label{(3.18)}
		\frac{dV(z)}{dz}=-\mathcal{D}(z) +\mathcal{R}(z),
	\end{equation}
	where
	\begin{align*}
		&\begin{aligned}
			\mathcal{D}(z) ={}& -\frac{1}{k(-\infty)} \left[ \left(1 - \frac{u^*}{\phi_1(z)}\right)(c_1\phi_1'(z) - \phi_1''(z)) - \frac{u^*}{\phi_1^2(z)}(\phi_1'(z))^2 \right] \\
			&- \left[H'\left(\frac{\phi_2(z)}{v^*}\right)(c_1\phi_2'(z) - d_1\phi_2''(z)) - \frac{d_1}{v^*}H''\left(\frac{\phi_2(z)}{v^*}\right)(\phi_2'(z))^2 \right] \\
			&- a_0 \left[H'\left(\frac{\phi_3(z)}{v^*}\right)(c_1\phi_3'(z) - d_2\phi_3''(z)) - \frac{d_2}{v^*}H''\left(\frac{\phi_3(z)}{v^*}\right)(\phi_3'(z))^2 \right] \\
			&- f^* v^* \left[ h\left(\frac{f(\phi_1(z))}{f^*}\right) - h\left(\frac{f(\phi_1(z - c_1\tau))}{f^*}\right) \right]+\mathcal{R}(z),
		\end{aligned}\\
		&\mathcal{R}(z) = \frac{k(-z) - k(-\infty)}{k(-\infty)} \left(1 - \frac{u^*}{\phi_1(z)}\right) f(\phi_1(z - c_1\tau)) \phi_2(z).
	\end{align*}
	For convenience, set
	\[x=\frac{\phi_1(z)}{u^*},\quad y=\frac{\phi_2(z)}{v^*},\quad p=\frac{f(\phi_1(z))}{f^*},\quad q=\frac{f(\phi_1(z-c_1\tau))}{f^*}.\]
	By \eqref{(1.3)} and \eqref{(1.4)}, direct computation shows that
	\begin{align*}
		\mathcal{D}(z) ={}& -\frac{1}{k(-\infty)} \left[ \left(1 - \frac{u^*}{\phi_1(z)}\right)\left(k(-\infty)f(\phi_1(z - c_1\tau))\phi_2(z) - b\phi_1(z)\right) - \frac{u^*}{\phi_1^2(z)}(\phi_1'(z))^2 \right] \\
		&- \left[H'\left(\frac{\phi_2(z)}{v^*}\right)\left(a_0\phi_3(z) - a_1\phi_2(z) - a_2\phi_2^2(z) - f(\phi_1(z))\phi_2(z)\right) - \frac{d_1}{v^*}H''\left(\frac{\phi_2(z)}{v^*}\right)(\phi_2'(z))^2 \right] \\
		&- a_0 \left[H'\left(\frac{\phi_3(z)}{v^*}\right)(\phi_2(z) - \phi_3(z)) - \frac{d_2}{v^*}H''\left(\frac{\phi_3(z)}{v^*}\right)(\phi_3'(z))^2 \right] \\
		&- f^* v^* \left[ h\left(\frac{f(\phi_1(z))}{f^*}\right) - h\left(\frac{f(\phi_1(z - c_1\tau))}{f^*}\right) \right] \\
		={}& \frac{u^*}{k(-\infty)} \left(\frac{\phi_1'(z)}{\phi_1(z)}\right)^2 +\frac{d_1}{v^*}H''\left(\frac{\phi_2(z)}{v^*}\right)(\phi_2'(z))^2 +\frac{a_0d_2}{v^*}H''\left(\frac{\phi_3(z)}{v^*}\right)(\phi_3'(z))^2\\
		&+a_0(\phi_2(z)-\phi_3(z)) \left[H'\left(\frac{\phi_2(z)}{v^*}\right)-H'\left(\frac{\phi_3(z)}{v^*}\right)\right] +v^*(a_2v^*-\kappa f^*)(y-1)y H'(y)+f^*v^*E(p),
	\end{align*}
	where
	\[E(p)=-\left(1-\frac{1}{x}\right)(qy-x) +\big(p-1+\kappa(y-1)\big)y H'(y)+h(q)-h(p).\]
	Set $\varepsilon_0=\frac{1}{2}\left(s_\alpha+\frac{v^*}{\kappa}\right)$. Since $\kappa>\frac{v^*}{s_\alpha}$, we have $\frac{v^*}{\kappa}<\varepsilon_0<s_\alpha$. By Lemma \ref{yl4.6}, there exists $Z>0$ such that
	\[\phi_i(z)\ge \varepsilon_0>\frac{v^*}{\kappa}>0,\quad z\ge Z,\quad i=2,3.\]
	Thus $\kappa y>1$ for all $z\ge Z$. From $\frac{\alpha}{u^*}-1<\kappa<\frac{a_2v^*}{f^*}$, we have $0<x<1+\kappa$ and $0<y\le \frac{M}{v^*}<1+\frac{1}{\kappa}$. When $y\ge 1$, $1-(x-1)(y-1)\ge 1-\kappa(y-1)>0$; when $0<y<1$, $1-(x-1)(y-1)=y+x(1-y)>0$. Hence $1-(x-1)(y-1)>0$ in all cases. Using $h\big(\frac{[1-(x-1)(y-1)]q}{x}\big)\ge 0$ and $\ln r\ge 1-\frac{1}{r}$ ($r>0$), we obtain
	\begin{align*}
		E(x)&=h\left(\frac{q}{x}\right)-\frac{(x-1)(y-1)q}{x}+[x-1+\kappa(y-1)]yH'(y)\\
		&=h\left(\frac{q}{x}[1-(x-1)(y-1)]\right)+\ln[1-(x-1)(y-1)]+[x-1+\kappa(y-1)]yH'(y)\\
		&\geq-\frac{(x-1)(y-1)}{1-(x-1)(y-1)}+\frac{[x-1+\kappa(y-1)](y-1)}{y[1-\kappa(y-1)]}\\
		&=\frac{(y-1)^2x(1+\kappa-x)}{y[1-\kappa(y-1)][1-(x-1)(y-1)]}\geq 0.
	\end{align*}
	Since $q\le \frac{f(\alpha)}{f^*}<\kappa$ and $\kappa y>1$, we have $\max\{1,\sqrt{qy}\}\le \kappa y$, and therefore
	\begin{align*}
		h(\sqrt{qy})&=\int_1^{\sqrt{qy}}\frac{r-1}{r}\,dr=(\sqrt{qy}-1)^2\int_0^1\frac{\xi}{1+\xi(\sqrt{qy}-1)}\,d\xi\\
		&\geq\frac{(\sqrt{qy}-1)^2}{\max\{1,\sqrt{qy}\}}\int_0^1\xi\,d\xi=\frac{(\sqrt{qy}-1)^2}{2\max\{1,\sqrt{qy}\}}\geq\frac{(\sqrt{qy}-1)^2}{2\kappa y},\quad z\geq Z.
	\end{align*}
	Using $x+\frac{qy}{x}\ge 2\sqrt{qy}$, we further obtain
	\begin{align*}
		E(1)&=x+\frac{qy}{x}-qy-1+h(q)+\kappa(y-1)yH'(y)\\
		&\ge -(\sqrt{qy}-1)^2+h(q)+\frac{\kappa(y-1)^2}{y[1-\kappa(y-1)]}\\
		&=2h(\sqrt{qy})+q(1-y)+\ln y+\frac{\kappa(y-1)^2}{y[1-\kappa(y-1)]}\\
		&\ge \frac{(\sqrt{qy}-1)^2}{\kappa y}+q(1-y)+\ln y+\frac{\kappa(y-1)^2}{y[1-\kappa(y-1)]}\\
		&=h\left(\frac{1}{y}\right)+\frac{\bigl([1-\kappa(y-1)]\sqrt{qy}-1\bigr)^2}{\kappa y[1-\kappa(y-1)]}\ge 0,\quad z\geq Z.
	\end{align*}
	Direct differentiation gives $E''(p)=-\frac{1}{p^2}<0$. When $x>1$, the monotonicity of $f$ yields $p\ge 1$, while the strict decrease of $g$ gives $p/x<1$, so $1\le p<x$. Similarly, when $0<x<1$, we have $x<p\le 1$. Thus, if $x\ne 1$, setting $\theta=\frac{p-1}{x-1}\in[0,1]$, the concavity of $E$ implies
	\[E(p)=E((1-\theta)\cdot 1+\theta x)\ge (1-\theta)E(1)+\theta E(x) \ge \min\{E(1),E(x)\}, \quad x\ne 1.\]
	If $x=1$, then $p=1$ and $E(p)=E(1)$. Hence
	\[E(p)\ge \min\{E(1),E(x)\}\geq 0,\quad z\geq Z.\]
	Combining this with $H''>0$ and $a_2v^*>\kappa f^*$, we arrive at
	\begin{equation}\label{(3.17)}
		\mathcal{D}(z)\ge v^*(a_2v^*-\kappa f^*)\frac{(y-1)^2}{y[1-\kappa(y-1)]}+a_0(\phi_2(z)-\phi_3(z))\left[H'\left(\frac{\phi_2(z)}{v^*}\right)-H'\left(\frac{\phi_3(z)}{v^*}\right)\right]\geq 0,\quad z\geq Z.
	\end{equation}

	By \eqref{(3.1)},
	\[\frac{\phi_1(z - c_1\tau)}{\phi_1(z)} = \exp\{\ln\phi_1(z - c_1\tau) - \ln\phi_1(z)\} = \exp\left\{ \int_z^{z - c_1\tau} \frac{\phi_1'(\xi)}{\phi_1(\xi)}\,d\xi \right\} \leq e^{c_1\tau\Lambda},\]
	and hence
	\begin{align*}
		|\mathcal{R}(z)| &\leq \frac{k(-z) - k(-\infty)}{k(-\infty)} \left| \left(1 - \frac{u^*}{\phi_1(z)}\right)f(\phi_1(z - c_1\tau))\phi_2(z) \right| \\
		&\leq \frac{k(-z) - k(-\infty)}{k(-\infty)} \left[ f(\phi_1(z - c_1\tau))\phi_2(z) + \frac{u^* f(\phi_1(z - c_1\tau))\phi_2(z)}{\phi_1(z)} \right] \\
		&\leq \frac{k(-z) - k(-\infty)}{k(-\infty)} \left[ f(\alpha)M + u^* M f'(0) \frac{\phi_1(z - c_1\tau)}{\phi_1(z)} \right] \\
		&\leq C_{\mathcal{R}}[k(-z) - k(-\infty)],
	\end{align*}
	where $C_{\mathcal{R}} = \frac{M\left[f(\alpha) + u^* f'(0)e^{c_1\tau\Lambda}\right]}{k(-\infty)}$. By \textbf{(H3)},
	\[\int_Z^\infty |\mathcal{R}(\xi)|\,d\xi\leq C_{\mathcal{R}}\int_Z^\infty[k(-\xi)-k(-\infty)]\,d\xi<\infty.\]
	Integrating \eqref{(3.18)} over $[Z, z]$ and using $\mathcal{D}\ge 0$, we obtain
	\begin{equation}\label{(3.15)}
		\begin{aligned}
			V(z) &= V(Z) - \int_Z^z \mathcal{D}(\xi)\,d\xi + \int_Z^z \mathcal{R}(\xi)\,d\xi \\
			&\leq V(Z) + \int_Z^\infty |\mathcal{R}(\xi)|\,d\xi \leq V(Z) + C_{\mathcal{R}} \int_Z^\infty [k(-\xi) - k(-\infty)]\,d\xi, \quad z \geq Z.
		\end{aligned}
	\end{equation}
	On the other hand, \eqref{(3.1)} gives
	\begin{equation}\label{(3.16)}
		\begin{aligned}
			V(z) &\geq \frac{c_1 u^*}{k(-\infty)} h\left(\frac{\phi_1(z)}{u^*}\right)\\
			&\quad{}-\left| \frac{1}{k(-\infty)}(\phi_1(z) - u^*) \frac{\phi_1'(z)}{\phi_1(z)} + d_1H'\left(\frac{\phi_2(z)}{v^*}\right)\phi_2'(z) + a_0 d_2H'\left(\frac{\phi_3(z)}{v^*}\right)\phi_3'(z) \right| \\
			&\geq \frac{c_1 u^*}{k(-\infty)} h\left(\frac{\phi_1(z)}{u^*}\right) - \frac{1}{k(-\infty)}|\phi_1(z) - u^*|\left|\frac{\phi_1'(z)}{\phi_1(z)}\right|\\
			&\quad{}-d_1\left|\phi_2(z)H'\left(\frac{\phi_2(z)}{v^*}\right)\right|\cdot\left|\frac{\phi_2'(z)}{\phi_2(z)}\right| - a_0 d_2\left|\phi_3(z)H'\left(\frac{\phi_3(z)}{v^*}\right)\right|\cdot\left|\frac{\phi_3'(z)}{\phi_3(z)}\right| \\
			&\geq \frac{c_1 u^*}{k(-\infty)} h\left(\frac{\phi_1(z)}{u^*}\right) - C_0 \geq -C_0, \quad z\geq Z,
		\end{aligned}
	\end{equation}
	where
	\[C_0=\Lambda\left[\frac{\alpha+u^*}{k(-\infty)}+(d_1+a_0d_2)\max_{\varepsilon_0\le r\le M}\left|rH'\left(\frac{r}{v^*}\right)\right|\right].\]
	Therefore,
	\[\int_Z^z \mathcal{D}(\xi)\,d\xi = V(Z) - V(z) + \int_Z^z \mathcal{R}(\xi)\,d\xi \leq V(Z) + C_0 + \int_Z^\infty |\mathcal{R}(\xi)|\,d\xi < \infty.\]
	Letting $z\to\infty$ yields
	\begin{equation}\label{(3.19)}
		\int_Z^\infty \mathcal{D}(\xi)\,d\xi<\infty.
	\end{equation}
	Since $f'(0)k(-\infty)M>b$, Lemma \ref{yl4.4} implies $\liminf_{z\to\infty}\phi_1(z)>0$. By the continuity of $\phi_1$,
	\[\delta_0=\frac{1}{2}\inf_{\xi\ge Z-c_1\tau}\phi_1(\xi)>0,\]
	and hence
	\[\phi_1(z)\ge\delta_0,\quad \phi_1(z-c_1\tau)\ge\delta_0,\qquad z\ge Z.\]
	From the boundedness of $\phi_1,\phi_2,\phi_3$, \eqref{(1.3)}, and \eqref{(3.1)}, $\phi_i'$ and $\phi_i''$ ($i=1,2,3$) are uniformly bounded, so $\phi_i$, $\phi_i'$, and $\phi_1(\cdot-c_1\tau)$ are uniformly continuous. Consequently, $\mathcal{D}(z)$ is uniformly continuous on $[Z,\infty)$, which together with \eqref{(3.19)} implies $\lim\limits_{z\to\infty}\mathcal{D}(z)=0$.

	By \eqref{(3.17)},
	\begin{align*}
		\mathcal{D}(z) &\ge \frac{v^*(a_2v^*-\kappa f^*)}{y[1-\kappa(y-1)]}(y-1)^2=\frac{v^*(a_2v^*-\kappa f^*)}{y[1-\kappa(y-1)]}\left(\frac{\phi_2(z)-v^*}{v^*}\right)^2\\
		&=\frac{a_2v^*-\kappa f^*}{v^*y[1-\kappa(y-1)]}\bigl(\phi_2(z)-v^*\bigr)^2\\
		&\ge \frac{a_2v^*-\kappa f^*}{M(1+\kappa)}\bigl(\phi_2(z)-v^*\bigr)^2\ge 0, \quad z\geq Z,
	\end{align*}
	whence $\lim\limits_{z\to\infty}\phi_2(z)=v^*$. Again by \eqref{(3.17)} and the mean value theorem,
	\[\mathcal{D}(z)\ge a_0(\phi_2(z)-\phi_3(z))\left[H'\left(\frac{\phi_2(z)}{v^*}\right)-H'\left(\frac{\phi_3(z)}{v^*}\right)\right] \ge \frac{a_0}{v^*}\min_{\varepsilon_0\le r\le M}H''\left(\frac{r}{v^*}\right)(\phi_2(z)-\phi_3(z))^2,\quad z\geq Z,\]
	which yields
	\[\lim_{z\to\infty}\phi_3(z)=\lim_{z\to\infty}\phi_2(z)=v^*.\]
	In particular, $y\to 1$ as $z\to\infty$. Suppose $\phi_1(z)\nrightarrow u^*$ as $z\to\infty$. Since $\delta_0\leq\phi_1(z)\leq \alpha$ for $z\geq Z$, there exists a sequence $z_n\to\infty$ such that
	\[\phi_1(z_n)\to u'\in [\delta_0,\alpha]\setminus\{u^*\} \quad (n\to\infty).\]
	Since $f$ is nondecreasing and $g$ is strictly decreasing, we have $\frac{u}{u^*} < \frac{f(u)}{f^*} \leq 1$ for $0 < u < u^*$ and $1 \leq \frac{f(u)}{f^*} < \frac{u}{u^*}$ for $u > u^*$. Because $h$ is decreasing on $(0, 1)$ and increasing on $(1, \infty)$, it follows that $h\big(\frac{u}{u^*}\big) - h\big(\frac{f(u)}{f^*}\big) \geq 0$ for all $u> 0$, with equality if and only if $u=u^*$. Hence $h\big(\frac{\phi_1(z)}{u^*}\big) - h\big(\frac{f(\phi_1(z))}{f^*}\big) \geq 0$. On the other hand, by the choice of $\kappa$ and $1-\kappa(y-1) \ge 1-\kappa\big(\frac{M}{v^*}-1\big)=1-\frac{\kappa f^*}{a_2v^*}>0$, we obtain
	\begin{align*}
		h\left(\frac{\phi_1(z)}{u^*}\right)-h\left(\frac{f(\phi_1(z))}{f^*}\right)&=E(p)-h\left(\frac{q}{x}\right)+\frac{(x-1)(y-1)q}{x}-[p-1+\kappa(y-1)]yH'(y)\\
		&\leq\frac{\mathcal{D}(z)}{f^*v^*}+|y-1|\left[q\left|1-\frac{1}{x}\right|+\frac{1}{y}\left|\frac{p}{1-\kappa(y-1)}-1\right|\right]\\
		&\leq\frac{\mathcal{D}(z)}{f^*v^*}+|y-1|\left[\frac{f(\alpha)}{f^*}\left(1+\frac{u^*}{\delta_0}\right)+\frac{1}{y}\left(1+\frac{f(\alpha)}{f^*[1-\kappa(y-1)]}\right)\right]\\
		&\leq\frac{\mathcal{D}(z)}{f^*v^*}+\kappa|y-1|\left(2+\frac{u^*}{\delta_0}+\frac{\kappa}{1-\kappa f^*/(a_2v^*)}\right),\quad z\geq Z.
	\end{align*}
	By the continuity of $h$, it follows that
	\[0 = \lim_{z \to \infty} \left[h\left(\frac{\phi_1(z)}{u^*}\right)-h\left(\frac{f(\phi_1(z))}{f^*}\right)\right] = \lim_{n \to \infty} \left[h\left(\frac{\phi_1(z_n)}{u^*}\right)-h\left(\frac{f(\phi_1(z_n))}{f^*}\right)\right]=h\left(\frac{u'}{u^*}\right)-h\left(\frac{f(u')}{f^*}\right).\]
	Since $h\big(\frac{u}{u^*}\big) - h\big(\frac{f(u)}{f^*}\big)=0$ has $u^*$ as its unique positive root, we obtain $u'=u^*$, a contradiction. Therefore $\lim\limits_{z\to\infty}\phi_1(z)=u^*$.
\end{proof}

We further show below that even if the restriction $k(-\infty)\geq 0$ in hypothesis \textbf{(H1)} is relaxed, system \eqref{(1.3)} still admits no bounded positive solution approaching $E_0$ as $z\to\infty$.

\begin{prop}\label{mt4.4}
	Suppose the condition $k(-\infty)\geq 0$ in \textbf{(H1)} is replaced by $k(-\infty)\in\mathbb{R}$. Then system \eqref{(1.3)} admits no bounded positive solution $(\phi_1,\phi_2,\phi_3)$ satisfying
	\[(\phi_1, \phi_2, \phi_3)(\infty)=E_0.\]
\end{prop}
\begin{proof}
	Define
	\[P(z):=d_1\phi_2'(z)+a_0d_2\phi_3'(z)-c_1(\phi_2(z)+a_0\phi_3(z)).\]
	It follows from \eqref{(1.3)} that
	\[P'(z)=d_1\phi_2''(z)+a_0d_2\phi_3''(z)-c_1(\phi_2'(z)+a_0\phi_3'(z))=-\phi_2(z)\big[a_0-a_1-a_2\phi_2(z)-f(\phi_1(z))\big].\]
	Since $(\phi_1, \phi_2)(\infty)=(0,0)$, $f(0)=0$, and $a_0-a_1>0$, there exists $z_1>0$ such that
	\[a_0-a_1-a_2\phi_2(z)-f(\phi_1(z))\geq \frac{a_0-a_1}{2},\quad z\geq z_1.\]
	Together with $\phi_2(z)>0$, this implies
	\[P'(z)\leq -\frac{a_0-a_1}{2}\phi_2(z)<0, \quad z\geq z_1.\]
	Set $Q(z)=d_1\phi_2(z)+a_0d_2\phi_3(z)$, so that $Q'(z)=P(z)+c_1(\phi_2(z)+a_0\phi_3(z))$. If there exists $z_2\geq z_1$ such that $P(z_2)<0$, then $P(z)\leq P(z_2)$ for all $z\geq z_2$. Since $c_1\geq 0$ and $(\phi_2,\phi_3)(\infty)=(0,0)$, there exists $z_3\ge z_2$ such that $c_1(\phi_2(z)+a_0\phi_3(z))\leq -\frac{P(z_2)}{2}$ for all $z\geq z_3$. Hence $Q'(z)\leq \frac{P(z_2)}{2}$ for all $z\geq z_3$. Integrating over $[z_3,z]$ gives
	\[Q(z)\leq Q(z_3)+\frac{P(z_2)}{2}(z-z_3).\]
	Letting $z\to \infty$, the right-hand side tends to $-\infty$, contradicting $Q(z)\geq 0$. Thus $P(z)\geq 0$ for all $z\geq z_1$. Consequently, $Q'(z)\geq 0$ for all $z\geq z_1$, so $Q(z)\geq Q(z_1)\geq d_1\phi_2(z_1)>0$ for $z\geq z_1$, contradicting $Q(z)\to 0$ as $z\to\infty$. Therefore $(\phi_1, \phi_2, \phi_3)(\infty)\ne E_0$. This completes the proof.
\end{proof}

Combining Lemmas \ref{yl4.2}, \ref{yl4.3}, \ref{yl4.6}, and \ref{yl4.4} with Propositions \ref{mt4.1} and \ref{mt4.2}--\ref{mt4.4} yields Theorem \ref{dl2.3}. Combining Lemmas \ref{yl4.6} and \ref{yl4.4} with Propositions \ref{mt5.1}--\ref{mt4.6} and \ref{mt4.2}--\ref{mt4.4} yields Theorem \ref{dl2.5}.

\section{Discussion and outlook}
\hspace*{\parindent}In this paper, we have established an exact speed classification for the two types of invasion forced waves in the predator--prey system \eqref{(1.1)} and provided conditions for convergence behind the waves. For co-invasion forced waves, we have further derived a quantitative lower bound on front separation and proved the existence of uncountably many waves at each admissible speed. When $k$ is nonconstant, these waves can be chosen so that no two are spatial translates. From an analytical perspective, the perturbation method proposed in Section 5 is not restricted to this specific three-component stage-structured model, nor does it rely on the particular form of the functional response or the presence of conversion delay; rather, it hinges on combining a zero-lower-solution-preserving perturbation with two structural ingredients: a uniform long-plateau lower bound for the family of candidate prey-only waves, and a strict spectral gap of the linearized predator problem at the prey-only state in the ahead-of-front limiting environment. To illustrate this generality explicitly, we summarize the abstract framework in Appendix A (including the interval-length estimate in Lemma \ref{ylA1}). Applying this framework to the general heterogeneous predator--prey system \eqref{(8.3)} under suitable assumptions, we establish the sharp admissible speed interval for co-invasion forced waves and prove the existence of uncountably many such waves at each admissible speed, no two of which are spatial translates (Theorem \ref{dlA1}). As an immediate consequence, for the classical diffusive Lotka--Volterra predator--prey system \eqref{(8.15)}, co-invasion traveling waves exist if and only if $a > 1 + d_vr/d_u$ and $2\sqrt{d_vr} \leq c < 2\sqrt{d_u(a-1)}$ (Corollary \ref{tlA1}).

Several interesting analytical problems remain open for future investigation. First, Theorem \ref{dl2.6} shows that when $k(-\infty)<k(\infty)$ and $c_n\to (c_*(\tau))^-$, in the wave variable $z=c_n t-x$, both the prey front $x_n$ and the approximate $E_1$-transition interval $[z_n-L_n,z_n+L_n]$ of width $2L_n=2C/\sqrt{c_*(\tau)-c_n}$ diverge to $-\infty$, whereas the position of the predator front $y_n$ relative to the environmental transition zone remains undetermined; for a fixed heterogeneous environment $k$, whether one can select a sequence of co-invasion waves with speeds approaching $c_*(\tau)$ from below that converges locally uniformly, without spatial shifts, to a critical predator-invasion wave from Theorem \ref{dl2.3} is an open question. Second, the lower bound $y_n-x_n\ge 2C(c_*(\tau)-c_n)^{-1/2}$ in Theorem \ref{dl2.6} reflects the double-root degeneracy of the characteristic equation at the critical speed; establishing a matching upper bound for $y_n-x_n$ (when $y_n<\infty$) to confirm whether this order is sharp remains to be investigated. Third, when $k$ is nonconstant, each admissible speed corresponds to uncountably many co-invasion forced waves that are not spatial translates of one another; the asymptotic stability of these waves and the wave selection mechanism for initial data with prescribed leading-edge decay rates and asymptotic coefficients in the associated Cauchy problem are both intriguing questions. Fourth, our proof of behind-wave convergence to the positive coexistence state $E_*$ in Section 6 relies on the integrability hypothesis \textbf{(H3)} on the environmental coefficient, and it would be worthwhile to examine whether this technical condition can be further relaxed.

 \noindent\textbf{Acknowledgments.}
X.Y. Chen was partially supported by National
Natural Science Foundation of China (12571177); J. Wang was partially supported by National Natural Science Foundation of China (12661035); L. Zhang was partially supported by National Natural Science   Foundation of China (12571177, 12171214, 12471164).

\noindent\textbf{Data Availability.}
No new data were created or analyzed in this study.

\noindent\textbf{Declarations}
The authors declare that they have no conflict of interest.

\appendix
\section{Generality of the perturbation method and its application to general predator--prey systems}
\subsection{Overview of the perturbation method}
While the main text focuses on the invasion forced waves of system \eqref{(1.1)} and their wave speed classification, this appendix further examines the general applicability of the perturbation method established in Section 5. In fact, the method does not rely on the stage structure of the prey, the specific form of the functional response, or the presence of conversion delay. For convenience, we denote the component taking the zero lower solution in the upper--lower solution construction by $w$ (corresponding to the predator $u$ in Section 5), and collect the remaining components into $\mathbf{Y}$. The perturbation method of Section 5 relies mainly on the following three core properties.
\begin{description}
	\item[Property (i): Construction of positive perturbed solutions.] Introduce a perturbation term of the form $\varepsilon(\overline{w}-w)$ into the equation for $w$, where $\varepsilon>0$ and $\overline{w}$ is a positive upper solution for $w$. Construct a pair of bounded upper and lower solutions independent of $\varepsilon$ such that the lower solution for $w$ remains zero, the lower solution for $\mathbf{Y}$ is nontrivial, and all upper solutions vanish at the same spatial end. By a Schauder fixed-point argument, we obtain a perturbed solution $(w_\varepsilon,\mathbf{Y}_\varepsilon)$ bounded between this pair of upper and lower solutions. The positivity of $w_\varepsilon$ is guaranteed by the perturbation term together with the strong minimum principle. Taking a sequence $\varepsilon_n\to 0^+$, by the local compactness provided by the system, we extract a locally uniformly convergent subsequence (still denoted by $(w_{\varepsilon_n},\mathbf{Y}_{\varepsilon_n})$) whose limit solution is denoted by $(\widetilde{w},\widetilde{\mathbf{Y}})$. The limit solution $(\widetilde{w},\widetilde{\mathbf{Y}})$ inherits the upper and lower solutions of the perturbed system, and thus vanishes at the same end as the perturbed solutions. For both the perturbed solutions and the limit solution, the positivity of the corresponding components of $\mathbf{Y}_\varepsilon$ and $\widetilde{\mathbf{Y}}$ follows from the nontrivial lower solution together with the strong minimum principle or the uniqueness of solutions to initial value problems.
	\item[Property (ii): Long intervals provided by degenerate semi-trivial waves.] When $w\equiv 0$, in any degenerate semi-trivial wave bounded between the upper and lower solutions in Property (i), $\mathbf{Y}$ connects the extinction state to a positive equilibrium $\mathbf{K}$; hence, for any given $L>0$ and $\theta>0$, there exists $a\in\mathbb{R}$ such that $\|\mathbf{Y}-\mathbf{K}\|<\theta$ on $[a,a+L]$ (in practice, it suffices to control the components entering the $w$-equation). When the system involves a shifting environment, the local uniform compactness of this family of degenerate semi-trivial waves further ensures that $[a,a+L]$ lies uniformly within a finite range independent of the specific wave. Consequently, before passing to the limit $\varepsilon_n\to 0^+$, an appropriate shift of the upper and lower solutions (such as the $\eta$-shift in Section 5) ensures that the environmental coefficient on this finite range satisfies the lower bound required in Property (iii).
	\item[Property (iii): Exclusion of positive solutions on long intervals.] When $\|\mathbf{Y}_\varepsilon-\mathbf{K}\|$ and $w_\varepsilon$ are both sufficiently small and the environmental coefficient satisfies the required lower bound, the nonnegativity of the perturbation term yields a constant-coefficient linear differential inequality $(\ast)$ from the $w_\varepsilon$-equation. If there exists $\Lambda>0$ such that $|w_\varepsilon'/w_\varepsilon|\leq\Lambda$ holds uniformly with respect to $\varepsilon$ (as well as the shift $\eta$ in the shifting-environment case), and if the characteristic function of $(\ast)$ has a strictly positive lower bound on $[-\Lambda,\Lambda]$, then the length of any interval on which a positive solution satisfies $(\ast)$ admits a uniform upper bound independent of $\varepsilon$ (and $\eta$). In Property (ii), choose $L$ larger than this upper bound and select $\theta$ meeting the requirement of $(\ast)$. If the limit solution obtained along $\varepsilon_n\to 0^+$ satisfies $\widetilde{w}\equiv 0$, then by local uniform convergence, for sufficiently large $n$, the positive perturbed solution $(w_{\varepsilon_n},\mathbf{Y}_{\varepsilon_n})$ makes both $\|\mathbf{Y}_{\varepsilon_n}-\mathbf{K}\|$ and $w_{\varepsilon_n}$ sufficiently small on the corresponding long interval provided by Property (ii) (in the delayed case, the estimate on $w_{\varepsilon_n}$ is also applied on the corresponding delay-shifted interval), so that $(\ast)$ holds there, contradicting the choice of $L$. This guarantees that $\widetilde{w}$ is nontrivial and hence strictly positive.
\end{description}

The following lemma provides the upper bound on the interval length required in Property (iii), covering both the discrete-delay case and the non-delayed case ($\tau=0$).
\begin{lemma}\label{ylA1}
	Let $a\in\mathbb{R}$, $d,\beta,L>0$, and $c,b,\tau,\Lambda\geq 0$. Suppose that a positive function $w\in C^1([a-\tau,a+L])\cap C^2([a,a+L])$ satisfies
	\[\left|\frac{w'(z)}{w(z)}\right|\leq\Lambda,\quad z\in[a-\tau,a+L],\]
	and
	\[dw''(z)-cw'(z)-bw(z)+\beta w(z-\tau)\leq 0,\quad z\in[a,a+L].\]
	Set
	\[\Delta(\lambda)=d\lambda^2-c\lambda-b+\beta e^{-\tau\lambda},\qquad \delta=\min_{|\lambda|\leq\Lambda}\Delta(\lambda).\]
	If $\delta>0$, then
	\begin{equation}\label{(8.1)}
		L\delta\leq 2d\Lambda+\beta\Lambda\tau^2e^{\Lambda\tau}.
	\end{equation}
\end{lemma}
\begin{proof}
	Set $\zeta(z)=\frac{w'(z)}{w(z)}$. Then $|\zeta(z)|\leq\Lambda$ for $z\in[a-\tau,a+L]$ and
	\begin{equation}\label{(8.2)}
		d\zeta'(z)+d\zeta^2(z)-c\zeta(z)-b+\beta\exp\left(-\int_{z-\tau}^z\zeta(r)\,dr\right)\leq 0,\qquad z\in[a,a+L].
	\end{equation}
	Let $\bar{\zeta}=\frac{1}{L}\int_a^{a+L}\zeta(z)\,dz$. Using $\int_{z-\tau}^z\zeta(r)\,dr=\int_0^\tau\zeta(z-t)\,dt$ and interchanging the order of integration, we obtain
	\[\begin{aligned}
		&\int_a^{a+L}\int_{z-\tau}^z\zeta(r)\,dr\,dz-L\tau\bar{\zeta}\\
		={}&\int_0^\tau\left[\int_{a-t}^{a+L-t}\zeta(r)\,dr-\int_a^{a+L}\zeta(r)\,dr\right]dt\\
		={}&\int_0^\tau\left[\int_{a-t}^a\zeta(r)\,dr-\int_{a+L-t}^{a+L}\zeta(r)\,dr\right]dt.
	\end{aligned}\]
	By the inequality $e^x\geq 1+x$ and $|\bar{\zeta}|\leq\Lambda$, we further obtain
	\begin{align*}
		&\int_a^{a+L}\exp\left(-\int_{z-\tau}^z\zeta(r)\,dr\right)dz\\
		={}&e^{-\tau\bar{\zeta}}\int_a^{a+L}\exp\left(\tau\bar{\zeta}-\int_{z-\tau}^z\zeta(r)\,dr\right)dz\\
		\geq{}&e^{-\tau\bar{\zeta}}\int_a^{a+L}\left(1+\tau\bar{\zeta}-\int_{z-\tau}^z\zeta(r)\,dr\right)dz\\
		={}&e^{-\tau\bar{\zeta}}\left[L+L\tau\bar{\zeta}-\int_a^{a+L}\int_{z-\tau}^z\zeta(r)\,dr\,dz\right]\\
		={}&e^{-\tau\bar{\zeta}}\left[L-\int_0^\tau\left(\int_{a-t}^a\zeta(r)\,dr-\int_{a+L-t}^{a+L}\zeta(r)\,dr\right)dt\right]\\
		\geq{}&e^{-\tau\bar{\zeta}}\left(L-\int_0^\tau 2\Lambda t\,dt\right)=Le^{-\tau\bar{\zeta}}-\Lambda\tau^2e^{-\tau\bar{\zeta}}\geq Le^{-\tau\bar{\zeta}}-\Lambda\tau^2e^{\Lambda\tau}.
	\end{align*}
	Integrating \eqref{(8.2)} over $[a,a+L]$ and applying the Cauchy--Schwarz inequality, we deduce
	\begin{align*}
		0\geq{}&d\int_a^{a+L}\zeta'(z)\,dz+d\int_a^{a+L}\zeta^2(z)\,dz-c\int_a^{a+L}\zeta(z)\,dz-bL+\beta\int_a^{a+L}\exp\left(-\int_{z-\tau}^z\zeta(r)\,dr\right)dz\\
		\geq{}&d\zeta(a+L)-d\zeta(a)+dL\bar{\zeta}^2-cL\bar{\zeta}-bL+\beta\left(Le^{-\tau\bar{\zeta}}-\Lambda\tau^2e^{\Lambda\tau}\right)\\
		\geq{}&L(d\bar{\zeta}^2-c\bar{\zeta}-b+\beta e^{-\tau\bar{\zeta}})-2d\Lambda-\beta e^{\Lambda\tau}\Lambda\tau^2\\
		={}&L\Delta(\bar{\zeta})-2d\Lambda-\beta e^{\Lambda\tau}\Lambda\tau^2\\
		\geq{}&L\delta-2d\Lambda-\beta e^{\Lambda\tau}\Lambda\tau^2,
	\end{align*}
	which yields \eqref{(8.1)}.
\end{proof}

\subsection{Co-invasion forced waves for a general predator--prey system}
We now apply the perturbation method above to the following predator--prey system:
\begin{equation}\label{(8.3)}
	\begin{cases}
		\partial_tu=d_u\partial_{xx}u+u\big[k(x-ct)F(u,v)-m(u)\big],\\
		\partial_tv=d_v\partial_{xx}v+G(v)-uF(u,v),
	\end{cases}
\end{equation}
where $u$ and $v$ denote the densities of the predator and the prey, respectively, $d_u,d_v>0$, and $c\geq 0$. Setting $z=ct-x$ and $(u,v)(t,x)=(U,V)(z)$, we obtain from \eqref{(8.3)} that
\begin{equation}\label{(8.4)}
	\begin{cases}
		d_uU''-cU'+U\big[k(-z)F(U,V)-m(U)\big]=0,\\
		d_vV''-cV'+G(V)-UF(U,V)=0.
	\end{cases}
\end{equation}
A bounded positive solution $(U,V)$ of \eqref{(8.4)} satisfying $(U,V)(-\infty)=(0,0)$ is called a co-invasion forced wave of system \eqref{(8.3)}. Consider the following hypotheses:
\begin{enumerate}
	\item[\textbf{(A1)}] $k$ is nonnegative, bounded, and continuous on $\mathbb{R}$. Let $k^*=\sup_{\mathbb{R}}k$. For any $L,\theta>0$, there exists $a\in\mathbb{R}$ such that
	\[k(z)>k^*-\theta,\quad z\in[a,a+L].\]
	\item[\textbf{(A2)}] $G$ is locally Lipschitz continuous on $[0,\infty)$. There exists $K>0$ such that $G(0)=G(K)=0$, $G(v)>0$ for $0<v<K$, and $G(v)<0$ for $v>K$. Moreover, there exist $r,C_G,\gamma>0$ such that
	\[0\leq rv-G(v)\leq C_Gv^{1+\gamma},\quad 0\leq v\leq K.\]
	\item[\textbf{(A3)}] $F$ and $m$ are locally Lipschitz continuous on $[0,\infty)^2$ and $[0,\infty)$, respectively. For all $u,v\geq 0$, $F(u,v)\geq 0$, $F(u,0)=0$, $m(u)\geq 0$, and $\lim\limits_{u\to\infty}um(u)=\infty$.
	\item[\textbf{(A4)}] On $[0,\infty)\times[0,K]$, $F(u,v)$ is nonincreasing in $u$ and nondecreasing in $v$, and $m(u)\geq m(0)$ for all $u\geq 0$.
\end{enumerate}
It follows from \textbf{(A2)} that $r=G'(0)$. Set $g_*=k^*F(0,K)-m(0)$. We state the main result for co-invasion forced waves of system \eqref{(8.3)} as follows.
\begin{thm}\label{dlA1}
	Assume that \textbf{(A1)}--\textbf{(A3)} hold. If $g_*>0$ and
	\begin{equation}\label{(8.5)}
		2\sqrt{d_vr}\leq c<2\sqrt{d_ug_*},
	\end{equation}
	then system \eqref{(8.3)} admits uncountably many co-invasion forced waves with speed $c$. If $k$ is nonconstant and $F(u,v)>0$ for $u>0$ and $0<v\leq K$, then these waves are pairwise non-translates of one another.\par
	Every co-invasion forced wave has speed satisfying $c\geq 2\sqrt{d_vr}$. If \textbf{(A4)} is further assumed, then $c^2<4d_ug_*$ also holds. In this case, a co-invasion forced wave exists if and only if $d_vr<d_ug_*$, and the admissible speed interval is given by \eqref{(8.5)}.
\end{thm}
\begin{note}
	Hypothesis \textbf{(H1)} in the main text implies \textbf{(A1)}. In fact, \textbf{(A1)} does not require $k$ to have limits at $\pm\infty$. For instance, take $k(z)=2+\sin\sqrt{|z|}$, so that $k^*=3$. Setting $z_n=(2n\pi+\pi/2)^2$, for any fixed $L>0$, we have
	\[\sup_{z\in[z_n,z_n+L]}|k(z)-3|\leq\sqrt{z_n+L}-\sqrt{z_n}\to 0,\]
	and hence \textbf{(A1)} holds.\par
	The above hypotheses allow $m(0)=0$, for example, $m(u)=u$. Hypothesis \textbf{(A4)} is used only in the proof of the upper bound for the wave speed and does not require monotonicity of $m$.
\end{note}

\subsubsection{Preliminary estimates and necessity of the wave speed bounds}
By the proof of Lemma \ref{yl4.5}, if a bounded positive function $W\in C^2(\mathbb{R})$ satisfies $dW''-cW'-\ell W\leq 0$ with $d,\ell>0$, then
\begin{equation}\label{(8.6)}
	\left|\frac{W'(z)}{W(z)}\right|\leq\frac{c+\sqrt{c^2+4d\ell}}{2d},\quad z\in\mathbb{R}.
\end{equation}
When $m$ is constant, the predator equation need not contain an intraspecific competition term. We therefore first establish the following a priori bound using the predation terms in both equations.
\begin{lemma}\label{ylA2}
	Fix $c\geq 0$. Let $q,h\in C(\mathbb{R})$ satisfy $0\leq q(z)\leq k^*$ and $0\leq h(z)\leq 1$. If $(U,V)$ is a bounded nonnegative solution of the system
	\[\begin{cases}
		d_uU''-cU'+U\big[q(z)F(U,V)-m(U)\big]+h(z)=0,\\
		d_vV''-cV'+G(V)-UF(U,V)=0,
	\end{cases}\]
	then there exists a constant $B>0$, independent of $q$, $h$, and the solution, such that $U(z)\leq B$ and $V(z)\leq K$ for all $z\in\mathbb{R}$.
\end{lemma}
\begin{proof}
	By the same argument as in the proof of Lemma \ref{yl3.5}, there exists a sequence $\{z_n\}$ such that
	\[\sup_{z\in\mathbb{R}}V(z)=\lim_{n\to\infty}V(z_n),\quad |V'(z_n)|\leq\frac{1}{n},\quad V''(z_n)\leq\frac{1}{n}.\]
	From the $V$-equation, we obtain
	\[G(V(z_n))=-d_vV''(z_n)+cV'(z_n)+U(z_n)F(U(z_n),V(z_n))\geq-\frac{d_v+c}{n}.\]
	Letting $n\to\infty$, we deduce $G(\sup_{\mathbb{R}}V)\geq 0$, and hence $V\leq K$. By \textbf{(A2)}, we have
	\[d_v(2K-V)''-c(2K-V)'-r(2K-V)=G(V)-UF(U,V)-r(2K-V)\leq rV-r(2K-V)=2r(V-K)\leq 0.\]
	Applying \eqref{(8.6)} to $2K-V$, we obtain $|V'|\leq C$, where $C=K(c+\sqrt{c^2+4d_vr})/d_v$. Set $\rho=d_v/d_u$ and $W=U+\rho k^*V$. Then
	\begin{equation}\label{(8.16)}
		\begin{aligned}
			d_uW''-cW'={}&d_u(U''+\rho k^*V'')-c(U'+\rho k^*V')=d_uU''-cU'+k^*(d_vV''-c\rho V')\\
			={}&d_uU''-cU'+k^*(d_vV''-cV')+ck^*(1-\rho)V'\\
			={}&-U\big[q(z)F(U,V)-m(U)\big]-h(z)+k^*\big[UF(U,V)-G(V)\big]+ck^*(1-\rho)V'\\
			={}&Um(U)+(k^*-q(z))UF(U,V)-h(z)-k^*G(V)+ck^*(1-\rho)V'\\
			\geq{}&Um(U)-1-k^*rK-ck^*|1-\rho|C\\
			={}&Um(U)-1-k^*(rK+c|1-\rho|C).
		\end{aligned}
	\end{equation}
	By \textbf{(A3)}, we may choose $B>\rho k^*K$ such that $um(u)\geq 2+k^*(rK+c|1-\rho|C)$ whenever $u\geq B-\rho k^*K$. Suppose to the contrary that $\sup_{\mathbb{R}}W>B$. By the same argument as in the proof of Lemma \ref{yl3.5}, there exists a sequence $\{\xi_n\}$ such that
	\[W(\xi_n)>B,\quad W'(\xi_n)\to 0,\quad \limsup_{n\to\infty}W''(\xi_n)\leq 0,\]
	whence $U(\xi_n)=W(\xi_n)-\rho k^*V(\xi_n)>B-\rho k^*K$. It follows from \eqref{(8.16)} that $d_uW''(\xi_n)-cW'(\xi_n)\geq 1$, a contradiction. Therefore $U\leq W\leq B$.
\end{proof}
\begin{prop}\label{mtA1}
	Assume that \textbf{(A1)}--\textbf{(A3)} hold. If $(U,V)$ is a co-invasion forced wave of system \eqref{(8.3)} with speed $c$, then
	\begin{equation}\label{(8.7)}
		c\geq 2\sqrt{d_vr},\qquad \frac{c^2}{4d_u}<\sup_{z\in\mathbb{R}}\big[k(-z)F(U(z),V(z))-m(U(z))\big].
	\end{equation}
	If \textbf{(A4)} is further assumed, then $c^2<4d_ug_*$.
\end{prop}
\begin{proof}
	By Lemma \ref{ylA2}, $0<U\leq B$ and $0<V\leq K$. By \textbf{(A3)}, there exists $C>0$ such that $F(U,V)\leq CV$. Choose $\ell>\max\{BC,\max_{0\leq u\leq B}m(u)\}$; then \eqref{(8.4)} yields
	\[d_uU''-cU'-\ell U\leq 0,\qquad d_vV''-cV'-\ell V\leq 0.\]
	It follows from \eqref{(8.6)} that there exists $\Lambda>0$ such that $|U'/U|\leq\Lambda$ and $|V'/V|\leq\Lambda$. Together with $(U,V)(-\infty)=(0,0)$, this gives $U'(-\infty)=V'(-\infty)=0$.\par
	We first prove $c\geq 2\sqrt{d_vr}$. Set
	\[\zeta(z)=\frac{V'(z)}{V(z)},\qquad Q(z)=\frac{G(V(z))-U(z)F(U(z),V(z))}{V(z)}.\]
	By \textbf{(A2)} and $F(U,V)\leq CV$, we have $Q(-\infty)=r$. From the $V$-equation in \eqref{(8.4)}, we obtain
	\[d_v\zeta'(z)+d_v\zeta^2(z)-c\zeta(z)+Q(z)=0.\]
	For any $T>0$, set $\bar{\zeta}_T=\frac{1}{T}\int_{-T}^0\zeta(z)\,dz$. Integrating the above equation over $[-T,0]$ and applying the Cauchy--Schwarz inequality, we obtain
	\[\begin{aligned}
		0={}&\frac{d_v[\zeta(0)-\zeta(-T)]}{T}+\frac{d_v}{T}\int_{-T}^0\zeta^2(z)\,dz-c\bar{\zeta}_T+\frac{1}{T}\int_{-T}^0Q(z)\,dz\\
		\geq{}&-\frac{2d_v\Lambda}{T}+d_v\bar{\zeta}_T^2-c\bar{\zeta}_T+\frac{1}{T}\int_{-T}^0Q(z)\,dz\\
		\geq{}&-\frac{2d_v\Lambda}{T}-\frac{c^2}{4d_v}+\frac{1}{T}\int_{-T}^0Q(z)\,dz.
	\end{aligned}\]
	Since $\lim\limits_{T\to\infty}\frac{1}{T}\int_{-T}^0Q(z)\,dz=Q(-\infty)=r$, letting $T\to\infty$, we deduce $r-\frac{c^2}{4d_v}\leq 0$, i.e., $c\geq 2\sqrt{d_vr}>0$.\par
	We next prove the second inequality. Since $Q(-\infty)=r>0$, for sufficiently negative $z$, we have
	\[\frac{r}{2}\int_{-\infty}^zV(s)\,ds\leq\int_{-\infty}^zQ(s)V(s)\,ds=cV(z)-d_vV'(z).\]
	Since $V(-\infty)=V'(-\infty)=0$, we can choose $Z$ such that $k^*C\int_{-\infty}^ZV(s)\,ds<\frac{c}{2}$. Set $\xi=\frac{c}{2d_u}$. Because $U$ is bounded and $\xi>0$, we have $e^{-\xi z}U(z)\to 0$ as $z\to\infty$, so there exists $z^*\geq Z$ such that $e^{-\xi z^*}U(z^*)=\max_{z\geq Z}e^{-\xi z}U(z)$. Define
	\[H(z)=U(z^*)e^{\xi(z-z^*)},\quad w(z)=U(z)-H(z).\]
	By the choice of $z^*$, we obtain $w(z)\leq 0$ for $z\geq Z$, and $w(z^*)=w(-\infty)=0$. If there exists $z<Z$ such that $w(z)>0$, then $w$ attains a positive maximum on $(-\infty,Z)$ at some point $z_1$. From $w(z_1)>0$ and $w'(z_1)=0$, it follows that $U'(z_1)=H'(z_1)=\xi H(z_1)<\xi U(z_1)$. Moreover, since $H$ is strictly increasing, for every $z\leq z_1$,
	\[U(z)=w(z)+H(z)\leq w(z_1)+H(z_1)=U(z_1).\]
	Integrating the $U$-equation in \eqref{(8.4)} from $-\infty$ to $z_1$ and using $m\geq 0$ together with the choice of $Z$, we obtain
	\begin{align*}
		\frac{c}{2}U(z_1)=cU(z_1)-\frac{c}{2}U(z_1)<{}&cU(z_1)-d_uU'(z_1)\\
		={}&\int_{-\infty}^{z_1}\big[cU'(z)-d_uU''(z)\big]\,dz\\
		={}&\int_{-\infty}^{z_1}U(z)\big[k(-z)F(U(z),V(z))-m(U(z))\big]\,dz\\
		\leq{}&k^*CU(z_1)\int_{-\infty}^{z_1}V(z)\,dz\\
		\leq{}&k^*CU(z_1)\int_{-\infty}^{Z}V(z)\,dz<\frac{c}{2}U(z_1),
	\end{align*}
	a contradiction. Hence $w(z)\leq 0$ for all $z\in\mathbb{R}$.\par
	Suppose to the contrary that $k(-z)F(U,V)-m(U)\leq\frac{c^2}{4d_u}$ for all $z\in\mathbb{R}$. By \eqref{(8.4)}, we obtain
	\begin{align*}
		d_uw''-cw'={}&d_uU''-cU'-(d_uH''-cH')\\
		={}&-U\big[k(-z)F(U,V)-m(U)\big]-(d_u\xi^2-c\xi)H\\
		={}&-U\big[k(-z)F(U,V)-m(U)\big]+\frac{c^2}{4d_u}H\\
		\geq{}&\frac{c^2}{4d_u}(H-U)=-\frac{c^2}{4d_u}w\geq 0.
	\end{align*}
	Since $w(z^*)=0$, the strong maximum principle implies $w\equiv 0$, so $U(z)=U(z^*)e^{\xi(z-z^*)}$, contradicting the boundedness of $U$. Therefore,
	\[\frac{c^2}{4d_u}<\sup_{z\in\mathbb{R}}\big[k(-z)F(U(z),V(z))-m(U(z))\big].\]
	If \textbf{(A4)} is further assumed, then since $0<V\leq K$, we obtain
	\[\frac{c^2}{4d_u}<\sup_{z\in\mathbb{R}}\big[k(-z)F(U(z),V(z))-m(U(z))\big]\leq k^*F(0,K)-m(0)=g_*,\]
	that is, $c^2<4d_ug_*$.
\end{proof}

\subsubsection{Perturbed system and upper--lower solutions}
In what follows, assume $g_*>0$ and fix $c$ satisfying \eqref{(8.5)}. Let $B$ be the constant given by Lemma \ref{ylA2}, and set
\[\sigma=\frac{c}{2d_u},\quad P(z)=2B\min\{1,e^{\sigma z}\},\quad \psi(u)=\begin{cases}
	1,&0\leq u\leq B,\\
	2-\dfrac{u}{B},&B<u<2B,\\
	0,&u\geq 2B.
\end{cases}\]
For any $0<\varepsilon<\frac{1}{2B}$ and $\eta\in\mathbb{R}$, consider the perturbed system
\begin{equation}\label{(8.8)}
	\begin{cases}
		d_uU''-cU'+U\big[k(-z)\psi(U)F(U,V)-m(U)\big]+\varepsilon\big(P(z+\eta)-U\big)=0,\\
		d_vV''-cV'+G(V)-UF(U,V)=0.
	\end{cases}
\end{equation}
We remark that the cutoff function $\psi$ is introduced so that $P$ satisfies the upper-solution inequality on its constant segment.\par
By \textbf{(A3)}, there exists $C_F>0$ such that $F(u,v)=F(u,v)-F(u,0)\leq C_Fv$ for all $0\leq u\leq 2B$ and $0\leq v\leq K$. Choose $0<p<K$ such that $k^*C_Fp\leq\frac{c^2}{4d_u}$, and set $\chi(\lambda)=d_v\lambda^2-c\lambda+r$.\par
Define $\overline{U}(z)=P(z)$ and $\underline{U}(z)=0$. We now construct $\overline{V}(z)$ and $\underline{V}(z)$ in two cases.

\noindent\textbf{Case 1.} $c>2\sqrt{d_vr}$. Let $\nu<\nu'$ be the two positive roots of $\chi(\lambda)=0$. Following the upper--lower solution construction in Lemma \ref{yl5.1}, choose
\[\nu<\mu<\min\{\nu',(1+\gamma)\nu,\nu+\sigma\},\qquad D\geq\max\left\{p,\frac{C_Gp^{1+\gamma}+2BC_Fp}{-\chi(\mu)}\right\}.\]
Set
\[\xi=\frac{1}{\mu-\nu}\ln\frac{p}{D},\qquad \zeta=\frac{1}{\nu}\ln\frac{K}{p},\]
and define
\[\overline{V}(z)=\min\{K,pe^{\nu z}\},\qquad \underline{V}(z)=\max\{0,pe^{\nu z}-De^{\mu z}\}.\]

\noindent\textbf{Case 2.} $c=2\sqrt{d_vr}$. In this case, $\nu=\frac{c}{2d_v}$ is the double root of $\chi(\lambda)=0$. Following the upper--lower solution construction in Lemma \ref{yl5.5}, choose
\[\begin{aligned}
	R&=\frac{1}{\nu}\ln\frac{2K}{p},\qquad 0<\omega\leq\min\left\{\frac{\nu}{3},\frac{2\gamma\nu}{2\gamma+5},\frac{2\sigma}{5},\frac{1}{2R}\right\},\\
	D&\geq\max\left\{2,\frac{4(C_Gp^\gamma+2BC_F)}{d_v\omega^2}\right\},\qquad \xi=\frac{1-D^2}{\omega}.
\end{aligned}\]
Set $s(z)=1-\omega z$ and $H(z)=pe^{\nu z}s(z)$. For $z\leq R$, we have $s(z)\geq 1/2$, whence $H'(z)=pe^{\nu z}(\nu s(z)-\omega)>0$. Since $H(0)=p<K\leq H(R)$, there exists a unique $\zeta\in(0,R]$ such that $H(\zeta)=K$. Define
\[\overline{V}(z)=\begin{cases}
	H(z),&z<\zeta,\\
	K,&z\geq\zeta,
\end{cases}\qquad \underline{V}(z)=\begin{cases}
	pe^{\nu z}\big(s(z)-D\sqrt{s(z)}\big),&z<\xi,\\
	0,&z\geq\xi.
\end{cases}\]
\begin{lemma}\label{ylA3}
	For any $0<\varepsilon<\frac{1}{2B}$ and $\eta\in\mathbb{R}$, system \eqref{(8.8)} admits a positive solution $(U_{\varepsilon,\eta},V_{\varepsilon,\eta})$ satisfying
	\begin{equation}\label{(8.10)}
		0<U_{\varepsilon,\eta}(z)\leq\min\{B,P(z+\eta)\},\qquad \underline{V}(z+\eta)\leq V_{\varepsilon,\eta}(z)\leq\overline{V}(z+\eta).
	\end{equation}
	Moreover, there exists a constant $\Lambda>0$, independent of $\varepsilon$ and $\eta$, such that
	\begin{equation}\label{(8.11)}
		|U_{\varepsilon,\eta}'(z)|\leq\Lambda U_{\varepsilon,\eta}(z),\qquad |V_{\varepsilon,\eta}'(z)|\leq\Lambda V_{\varepsilon,\eta}(z),\quad z\in\mathbb{R}.
	\end{equation}
\end{lemma}
\begin{proof}
	Set $y=z+\eta$. By the construction above, in both cases we have $\xi\leq 0<\zeta$, $0\leq\underline{V}(y)\leq\overline{V}(y)\leq K$, and $\overline{V}(y)\leq p$ for all $y\leq 0$.\par
	We first verify the upper--lower solution inequalities for the predator component. Let $0\leq v\leq\overline{V}(y)$. When $y<0$, we have $\overline{U}(y)=P(y)=2Be^{\sigma y}$. By $0\leq\psi\leq 1$, $m\geq 0$, and the choices of $\sigma$ and $p$, we obtain
	\[\begin{aligned}
		&d_u\overline{U}''(y)-c\overline{U}'(y)+\overline{U}(y)\big[k(-z)\psi(\overline{U}(y))F(\overline{U}(y),v)-m(\overline{U}(y))\big]+\varepsilon\big(P(y)-\overline{U}(y)\big)\\
		={}&P(y)\big[d_u\sigma^2-c\sigma+k(-z)\psi(P(y))F(P(y),v)-m(P(y))\big]\\
		\leq{}&P(y)\big(d_u\sigma^2-c\sigma+k^*C_Fv\big)\\
		\leq{}&P(y)\left(-\frac{c^2}{4d_u}+k^*C_Fp\right)\leq 0.
	\end{aligned}\]
	When $y>0$, we have $\overline{U}(y)=P(y)=2B$; hence, by $\psi(2B)=0$, we obtain
	\begin{align*}
		&d_u\overline{U}''(y)-c\overline{U}'(y)+\overline{U}(y)\big[k(-z)\psi(\overline{U}(y))F(\overline{U}(y),v)-m(\overline{U}(y))\big]+\varepsilon\big(P(y)-\overline{U}(y)\big)\\
		={}&2B\big[k(-z)\psi(2B)F(2B,v)-m(2B)\big]\\
		={}&-2Bm(2B)\leq 0.
	\end{align*}
	Since $\underline{U}(y)\equiv 0$, for all $z\in\mathbb{R}$, we have
	\[d_u\underline{U}''(y)-c\underline{U}'(y)+\underline{U}(y)\big[k(-z)\psi(\underline{U}(y))F(\underline{U}(y),v)-m(\underline{U}(y))\big]+\varepsilon\big(P(y)-\underline{U}(y)\big)=\varepsilon P(y)>0.\]
	
	We next verify the upper--lower solution inequalities for the prey component. Let $0\leq u\leq P(y)$. When $y<\zeta$, it follows from \textbf{(A2)} and the choice of $\nu$ that
	\[\begin{aligned}
		d_v\overline{V}''(y)-c\overline{V}'(y)+G(\overline{V}(y))-uF(u,\overline{V}(y))
		\leq{}&d_v\overline{V}''(y)-c\overline{V}'(y)+G(\overline{V}(y))\\
		\leq{}&d_v\overline{V}''(y)-c\overline{V}'(y)+r\overline{V}(y)\\
		={}&\begin{cases}
			pe^{\nu y}\chi(\nu),&c>2\sqrt{d_vr},\\
			pe^{\nu y}\big[\chi(\nu)s(y)-\omega\chi'(\nu)\big],&c=2\sqrt{d_vr}
		\end{cases}\\
		={}&0.
	\end{aligned}\]
	When $y>\zeta$, we have $\overline{V}(y)=K$, and hence
	\[d_v\overline{V}''(y)-c\overline{V}'(y)+G(\overline{V}(y))-uF(u,\overline{V}(y))=G(K)-uF(u,K)=-uF(u,K)\leq 0.\]
	When $y>\xi$, we have $\underline{V}(y)=0$, and hence
	\[d_v\underline{V}''(y)-c\underline{V}'(y)+G(\underline{V}(y))-uF(u,\underline{V}(y))=G(0)-uF(u,0)=0.\]
	When $y<\xi$, we have $y<0$, so $P(y)=2Be^{\sigma y}$. We verify the lower-solution inequality for the prey component in the two cases separately.
	
	\noindent\textbf{Case 1.} $c>2\sqrt{d_vr}$. In this case, $0<\underline{V}(y)=pe^{\nu y}-De^{\mu y}\leq pe^{\nu y}$. By \textbf{(A2)}, $\chi(\nu)=0$, and the choices of $\mu$ and $D$, we obtain
	\[\begin{aligned}
		&d_v\underline{V}''(y)-c\underline{V}'(y)+G(\underline{V}(y))-uF(u,\underline{V}(y))\\
		\geq{}&d_v\underline{V}''(y)-c\underline{V}'(y)+r\underline{V}(y)-C_G\underline{V}^{1+\gamma}(y)-C_Fu\underline{V}(y)\\
		\geq{}&d_v\underline{V}''(y)-c\underline{V}'(y)+r\underline{V}(y)-C_G\underline{V}^{1+\gamma}(y)-C_FP(y)\underline{V}(y)\\
		={}&p\chi(\nu)e^{\nu y}-D\chi(\mu)e^{\mu y}-C_G(pe^{\nu y}-De^{\mu y})^{1+\gamma}-2BC_Fe^{\sigma y}(pe^{\nu y}-De^{\mu y})\\
		\geq{}&-D\chi(\mu)e^{\mu y}-C_Gp^{1+\gamma}e^{(1+\gamma)\nu y}-2BC_Fpe^{(\nu+\sigma)y}\\
		={}&e^{\mu y}\left[-D\chi(\mu)-C_Gp^{1+\gamma}e^{[(1+\gamma)\nu-\mu]y}-2BC_Fpe^{(\nu+\sigma-\mu)y}\right]\\
		\geq{}&e^{\mu y}\left[-D\chi(\mu)-C_Gp^{1+\gamma}-2BC_Fp\right]\geq 0.
	\end{aligned}\]
	
	\noindent\textbf{Case 2.} $c=2\sqrt{d_vr}$. In this case, $s(y)>s(\xi)=D^2$, whence
	\[0<\underline{V}(y)=pe^{\nu y}\big(s(y)-D\sqrt{s(y)}\big)\leq pe^{\nu y}s(y).\]
	By $2d_v\nu=c$ and $\chi(\nu)=0$, we obtain
	\[\begin{aligned}
		&d_v\underline{V}''(y)-c\underline{V}'(y)+r\underline{V}(y)\\
		={}&pe^{\nu y}\big[d_v\big(s(y)-D\sqrt{s(y)}\big)''+(2d_v\nu-c)\big(s(y)-D\sqrt{s(y)}\big)'+\chi(\nu)\big(s(y)-D\sqrt{s(y)}\big)\big]\\
		={}&d_vpe^{\nu y}\big(s(y)-D\sqrt{s(y)}\big)''
		=\frac{d_vD\omega^2pe^{\nu y}}{4s^{3/2}(y)}.
	\end{aligned}\]
	Moreover, from $s(y)=1-\omega y\leq e^{-\omega y}$ and the choice of $\omega$, it follows that
	\[s^{\gamma+5/2}(y)e^{\gamma\nu y}\leq e^{[\gamma\nu-(\gamma+5/2)\omega]y}\leq 1,\quad s^{5/2}(y)e^{\sigma y}\leq e^{(\sigma-5\omega/2)y}\leq 1.\]
	By \textbf{(A2)} and the choice of $D$, we therefore obtain
	\[\begin{aligned}
		&d_v\underline{V}''(y)-c\underline{V}'(y)+G(\underline{V}(y))-uF(u,\underline{V}(y))\\
		\geq{}&d_v\underline{V}''(y)-c\underline{V}'(y)+r\underline{V}(y)-C_G\underline{V}^{1+\gamma}(y)-C_Fu\underline{V}(y)\\
		\geq{}&d_v\underline{V}''(y)-c\underline{V}'(y)+r\underline{V}(y)-C_G\underline{V}^{1+\gamma}(y)-C_FP(y)\underline{V}(y)\\
		\geq{}&\frac{d_vD\omega^2pe^{\nu y}}{4s^{3/2}(y)}-C_Gp^{1+\gamma}e^{(1+\gamma)\nu y}s^{1+\gamma}(y)-2BC_Fpe^{(\nu+\sigma)y}s(y)\\
		={}&\frac{pe^{\nu y}}{s^{3/2}(y)}\left[\frac{d_vD\omega^2}{4}-C_Gp^\gamma s^{\gamma+5/2}(y)e^{\gamma\nu y}-2BC_Fs^{5/2}(y)e^{\sigma y}\right]\\
		\geq{}&\frac{pe^{\nu y}}{s^{3/2}(y)}\left[\frac{d_vD\omega^2}{4}-C_Gp^\gamma-2BC_F\right]\geq 0.
	\end{aligned}\]
	In summary, $(\overline{U}(z+\eta),\overline{V}(z+\eta))$ and $(\underline{U}(z+\eta),\underline{V}(z+\eta))$ form a pair of upper and lower solutions of system \eqref{(8.8)} satisfying the one-sided derivative conditions in Lemma \ref{yl5.4}. Hence, by a Schauder fixed-point argument, system \eqref{(8.8)} admits a nonnegative solution $(U_{\varepsilon,\eta},V_{\varepsilon,\eta})$ satisfying
	\[0\leq U_{\varepsilon,\eta}(z)\leq P(z+\eta),\qquad \underline{V}(z+\eta)\leq V_{\varepsilon,\eta}(z)\leq\overline{V}(z+\eta),\quad z\in\mathbb{R}.\]
	Set $q(z)=k(-z)\psi(U_{\varepsilon,\eta}(z))$ and $h(z)=\varepsilon(P(z+\eta)-U_{\varepsilon,\eta}(z))$. Since $0\leq\psi\leq 1$ and $0\leq U_{\varepsilon,\eta}(z)\leq P(z+\eta)\leq 2B$, we have
	\[0\leq q(z)\leq k^*,\qquad 0\leq h(z)\leq 2B\varepsilon<1.\]
	It follows from Lemma \ref{ylA2} that $U_{\varepsilon,\eta}(z)\leq B$, and consequently
	\[0\leq U_{\varepsilon,\eta}(z)\leq\min\{B,P(z+\eta)\},\qquad \underline{V}(z+\eta)\leq V_{\varepsilon,\eta}(z)\leq\overline{V}(z+\eta).\]
	Since $\varepsilon P(z+\eta)>0$ and $\underline{V}\not\equiv 0$, neither $U_{\varepsilon,\eta}$ nor $V_{\varepsilon,\eta}$ vanishes identically. Choosing $\ell>\max\{BC_F,$  $ \max_{0\leq u\leq B}m(u)\}$, we obtain
	\begin{gather*}
		d_uU_{\varepsilon,\eta}''-cU_{\varepsilon,\eta}'-\ell U_{\varepsilon,\eta}
		=-q(z)U_{\varepsilon,\eta}F(U_{\varepsilon,\eta},V_{\varepsilon,\eta})-\big(\ell-m(U_{\varepsilon,\eta})\big)U_{\varepsilon,\eta}-h(z)\leq 0,\\
		d_vV_{\varepsilon,\eta}''-cV_{\varepsilon,\eta}'-\ell V_{\varepsilon,\eta}
		=-G(V_{\varepsilon,\eta})+U_{\varepsilon,\eta}F(U_{\varepsilon,\eta},V_{\varepsilon,\eta})-\ell V_{\varepsilon,\eta}
		\leq(BC_F-\ell)V_{\varepsilon,\eta}\leq 0.
	\end{gather*}
	By the strong minimum principle, $U_{\varepsilon,\eta}(z)>0$ and $V_{\varepsilon,\eta}(z)>0$ for all $z\in\mathbb{R}$. Since the choice of $\ell$ is independent of $\varepsilon$ and $\eta$, \eqref{(8.6)} immediately yields \eqref{(8.11)}.
\end{proof}

\subsubsection{Removal of the perturbation and nontriviality of the predator}
To select an appropriate shift $\eta$, we first establish the following lemma.
\begin{lemma}\label{ylA4}
	For any $0<\theta<K$, there exists $a=a(\theta)>0$ such that every solution $Y$ satisfying
	\[d_vY''(z)-cY'(z)+G(Y(z))=0,\qquad \underline{V}(z)\leq Y(z)\leq\overline{V}(z),\quad z\in\mathbb{R}\]
	obeys $K-\theta<Y(z)\leq K$ for all $z\geq a$.
\end{lemma}
\begin{proof}
	By the strong minimum principle, $Y(z)>0$. Combining this with \eqref{(8.6)}, we obtain $|Y'(z)|\leq CY(z)$, so $Y'$ is bounded and $Y'(-\infty)=0$. Moreover, $(e^{-cz/d_v}Y'(z))'=-\frac{e^{-cz/d_v}}{d_v}G(Y(z))\leq 0$ and $e^{-cz/d_v}Y'(z)\to 0$ as $z\to\infty$, whence $Y'(z)\geq 0$. Set $Q(z)=d_vY'(z)-cY(z)$; then $Q'(z)=-G(Y(z))\leq 0$ and $Q(-\infty)=0$, which implies $-cK\leq Q(z)\leq 0$.\par
	Choose $z_0<0$ sufficiently negative so that $0<p_0:=\underline{V}(z_0)<K-\theta$; then $Y(z)\geq p_0$ for all $z\geq 0$. Take $a>\frac{cK}{\min_{z\in[p_0,K-\theta]}G(z)}$. If $Y(a)\leq K-\theta$, then
	\[cK<a\min_{z\in[p_0,K-\theta]}G(z)\leq\int_0^aG(Y(z))\,dz=Q(0)-Q(a)\leq cK,\]
	a contradiction. By the monotonicity of $Y$, we conclude that $Y(z)\geq Y(a)>K-\theta$ for all $z\geq a$.
\end{proof}
\begin{prop}\label{mtA2}
	Suppose that $g_*>0$ and $c$ satisfies \eqref{(8.5)}. Then system \eqref{(8.3)} admits a family of co-invasion forced waves $\{(U^\eta,V^\eta)\}_{\eta\in J}$ with speed $c$, where $J\subseteq\mathbb{R}$ is a nonempty open interval. For every $\eta\in J$,
	\[0<U^\eta(z)\leq P(z+\eta),\qquad \underline{V}(z+\eta)\leq V^\eta(z)\leq\overline{V}(z+\eta),\quad z\in\mathbb{R}.\]
\end{prop}
\begin{proof}
	Set $\delta:=g_*-\frac{c^2}{4d_u}>0$ and $\beta:=g_*-\frac{\delta}{2}=\frac{c^2}{4d_u}+\frac{\delta}{2}>0$. Then
	\[d_u\lambda^2-c\lambda+\beta=d_u\left(\lambda-\frac{c}{2d_u}\right)^2+\frac{\delta}{2}\geq\frac{\delta}{2}.\]
	Let $\Lambda$ be the constant in \eqref{(8.11)}, and fix $L>\frac{4d_u\Lambda}{\delta}$. For the positive solution $(U_{\varepsilon,\eta},V_{\varepsilon,\eta})$ given by Lemma \ref{ylA3}, it follows from Lemma \ref{ylA1} that the inequality
	\begin{equation}\label{(8.13)}
		d_uU_{\varepsilon,\eta}''-cU_{\varepsilon,\eta}'+\beta U_{\varepsilon,\eta}\leq 0
	\end{equation}
	cannot hold everywhere on any interval of length $L$.\par
	Since $k^*F(0,K)-m(0)=g_*>\beta$ and $F,m$ are continuous, we may choose $\theta>0$ sufficiently small such that
	\begin{equation}\label{(8.12)}
		(k^*-\theta)F(u,v)-m(u)\geq\beta,\qquad 0\leq u\leq\theta,\quad K-\theta\leq v\leq K.
	\end{equation}
	Let $a=a\big(\frac{\theta}{2}\big)>0$ be given by Lemma \ref{ylA4}. By \textbf{(A1)}, there exists $b_0\in\mathbb{R}$ such that $k(z)>k^*-\theta$ for all $z\in[b_0,b_0+L+1]$. Hence, for every $\eta\in(b_0+a+L,b_0+a+L+1)$,
	\begin{equation}\label{(8.14)}
		k(-z)>k^*-\theta,\qquad a-\eta\leq z\leq a+L-\eta.
	\end{equation}
	Fix such an $\eta$, choose $0<\varepsilon_n<\frac{1}{2B}$ with $\varepsilon_n\to 0^+$, and write $(U_n,V_n)=(U_{\varepsilon_n,\eta},V_{\varepsilon_n,\eta})$. By Lemma \ref{ylA3} and \eqref{(8.8)}, the first and second derivatives of $U_n$ and $V_n$ are uniformly bounded. Passing to a subsequence if necessary, we may assume that $(U_n,V_n)\to(U^\eta,V^\eta)$ locally uniformly on $\mathbb{R}$. By \eqref{(8.10)}, $0<U_n(z)\leq B$, and thus $\psi(U_n(z))\equiv 1$ by the definition of $\psi$. Since
	\[0\leq\varepsilon_n(P(z+\eta)-U_n(z))\leq 2B\varepsilon_n\to 0,\]
	we deduce from \eqref{(8.8)} that $(U^\eta,V^\eta)$ satisfies \eqref{(8.4)}. Letting $n\to\infty$ in \eqref{(8.10)}, we obtain
	\[0\leq U^\eta(z)\leq P(z+\eta),\qquad \underline{V}(z+\eta)\leq V^\eta(z)\leq\overline{V}(z+\eta),\quad z\in\mathbb{R}.\]
	Letting $z\to-\infty$, we further obtain $(U^\eta,V^\eta)(-\infty)=(0,0)$.\par
	By $\underline{V}\not\equiv 0$ and the strong minimum principle, $V^\eta(z)>0$ for all $z\in\mathbb{R}$. Suppose to the contrary that $U^\eta\equiv 0$, and set $Y(z)=V^\eta(z-\eta)$. Then
	\[d_vY''(z)-cY'(z)+G(Y(z))=0,\qquad \underline{V}(z)\leq Y(z)\leq\overline{V}(z),\quad z\in\mathbb{R}.\]
	It follows from Lemma \ref{ylA4} and the choice of $a$ that
	\[K-\frac{\theta}{2}<Y(z)\leq K,\quad z\geq a,\]
	and consequently
	\[K-\frac{\theta}{2}<Y(z+\eta)=V^\eta(z)\leq K,\qquad a-\eta\leq z\leq a+L-\eta.\]
	Since $(U_n,V_n)\to(0,V^\eta)$ uniformly on $[a-\eta,a+L-\eta]$, for sufficiently large $n$ and all $z\in[a-\eta,a+L-\eta]$, we have
	\[0<U_n(z)\leq\theta,\qquad K-\theta\leq V_n(z)\leq K.\]
	By \eqref{(8.8)}, \eqref{(8.10)}, \eqref{(8.12)}, \eqref{(8.14)}, and the choice of $\theta$, for all $z\in[a-\eta,a+L-\eta]$, we obtain
	\begin{align*}
		&d_uU_n''(z)-cU_n'(z)+\beta U_n(z)\\
		={}&-U_n(z)\big[k(-z)F(U_n(z),V_n(z))-m(U_n(z))\big]-\varepsilon_n\big(P(z+\eta)-U_n(z)\big)+\beta U_n(z)\\
		\leq{}&-U_n(z)\big[(k^*-\theta)F(U_n(z),V_n(z))-m(U_n(z))\big]+\beta U_n(z)\\
		\leq{}&-\beta U_n(z)+\beta U_n(z)=0.
	\end{align*}
	This shows that \eqref{(8.13)} holds on the interval $[a-\eta,a+L-\eta]$ of length $L$, contradicting the choice of $L$. Hence $U^\eta\not\equiv 0$. Finally, by the strong minimum principle, $U^\eta(z)>0$ for all $z\in\mathbb{R}$.
\end{proof}
\begin{proof}[Proof of Theorem \ref{dlA1}]
	Assume $g_*>0$ and fix $c$ satisfying \eqref{(8.5)}. By Proposition \ref{mtA2}, there exists a nonempty open interval $J\subseteq\mathbb{R}$ such that for every $\eta\in J$, system \eqref{(8.3)} admits a co-invasion forced wave $(U^\eta,V^\eta)$ with speed $c$ satisfying
	\[\underline{V}(z+\eta)\leq V^\eta(z)\leq\overline{V}(z+\eta),\quad z\in\mathbb{R}.\]
	When $c>2\sqrt{d_vr}$, by the definitions of $\overline{V}$ and $\underline{V}$, we obtain
	\[pe^{\nu(z+\eta)}-De^{\mu(z+\eta)}\leq V^\eta(z)\leq pe^{\nu(z+\eta)},\]
	and hence
	\[pe^{\nu\eta}-De^{\mu\eta}e^{(\mu-\nu)z}\leq e^{-\nu z}V^\eta(z)\leq pe^{\nu\eta}.\]
	Since $\mu>\nu$, letting $z\to-\infty$, we deduce
	\[\lim_{z\to-\infty}e^{-\nu z}V^\eta(z)=pe^{\nu\eta}.\]
	When $c=2\sqrt{d_vr}$, by the definitions of $\overline{V}$ and $\underline{V}$, for all $z<\min\{\xi-\eta,0\}$, we have
	\[pe^{\nu(z+\eta)}\big(s(z+\eta)-D\sqrt{s(z+\eta)}\big)\leq V^\eta(z)\leq pe^{\nu(z+\eta)}s(z+\eta),\]
	whence
	\[\frac{s(z+\eta)-D\sqrt{s(z+\eta)}}{-z}\leq\frac{V^\eta(z)}{(-z)pe^{\nu(z+\eta)}}\leq\frac{s(z+\eta)}{-z}.\]
	Since $s(z+\eta)=1-\omega(z+\eta)$, letting $z\to-\infty$, we obtain
	\[\lim_{z\to-\infty}\frac{V^\eta(z)}{(-z)e^{\nu z}}=\omega pe^{\nu\eta}.\]
	In both cases, the limit is strictly increasing in $\eta$; therefore, $V^{\eta_1}\not\equiv V^{\eta_2}$ for any distinct $\eta_1,\eta_2\in J$. Thus system \eqref{(8.3)} admits uncountably many co-invasion forced waves with speed $c$.\par
	We next prove that when $k$ is nonconstant and $F(u,v)>0$ for all $u>0$ and $0<v\leq K$, no two of these co-invasion forced waves are spatial translates of one another. Suppose to the contrary that there exist distinct $\eta_1,\eta_2\in J$ and $h\in\mathbb{R}\setminus\{0\}$ such that
	\[U^{\eta_1}(z)=U^{\eta_2}(z+h),\qquad V^{\eta_1}(z)=V^{\eta_2}(z+h),\quad z\in\mathbb{R}.\]
	From the $U$-equation in \eqref{(8.4)}, we obtain
	\[\big[k(-z)-k(-z-h)\big]U^{\eta_1}(z)F(U^{\eta_1}(z),V^{\eta_1}(z))=0,\quad z\in\mathbb{R}.\]
	Since $U^{\eta_1}(z)>0$ and $0<V^{\eta_1}(z)\leq K$, it follows that $k(-z)=k(-z-h)$ for all $z\in\mathbb{R}$, so $k$ is periodic with period $|h|$. For any $\theta>0$, taking $L=|h|$ in \textbf{(A1)}, we find $a\in\mathbb{R}$ such that
	\[k(z)>k^*-\theta,\quad z\in[a,a+|h|].\]
	By the periodicity of $k$, we obtain
	\[k^*-\theta<\min_{z\in[a,a+|h|]}k(z)=\inf_{z\in\mathbb{R}}k(z)\leq\sup_{z\in\mathbb{R}}k(z)=k^*.\]
	Since $\theta>0$ is arbitrary, we conclude that $k(z)\equiv k^*$, contradicting the assumption that $k$ is nonconstant.\par
	Finally, by Proposition \ref{mtA1}, every co-invasion forced wave of system \eqref{(8.3)} has speed $c\geq 2\sqrt{d_vr}$, and if \textbf{(A4)} holds, then $c^2<4d_ug_*$. Combining this with Proposition \ref{mtA2}, we conclude that system \eqref{(8.3)} admits a co-invasion forced wave if and only if $d_vr<d_ug_*$, and the admissible speed interval is $[2\sqrt{d_vr},2\sqrt{d_ug_*})$. This completes the proof.
\end{proof}

\subsection{Co-invasion traveling waves for the homogeneous Lotka--Volterra predator--prey system}
Assume $a,b,r,d_u,d_v>0$. Taking $F(u,v)=rbv$, $m(u)=1+u$, $G(v)=rv(1-v)$, and $k(x-ct)\equiv\frac{a}{rb}$ in \eqref{(8.3)}, we reduce \eqref{(8.3)} to the classical Lotka--Volterra predator--prey system
\begin{equation}\label{(8.15)}
	\begin{cases}
		\partial_tu=d_u\partial_{xx}u+u(-1-u+av),\\
		\partial_tv=d_v\partial_{xx}v+rv(1-v-bu).
	\end{cases}
\end{equation}
In this case, $k(x-ct)\equiv\frac{a}{rb}$, so \textbf{(A1)} holds with $k^*=\frac{a}{rb}$. From $G(v)=rv(1-v)$ and $rv-G(v)=rv^2$, hypothesis \textbf{(A2)} holds with $K=1$ and $G'(0)=r$. Moreover, $F(u,v)=rbv$ and $m(u)=1+u$ satisfy \textbf{(A3)} and \textbf{(A4)}. Noting that $g_*=k^*F(0,K)-m(0)=a-1$, we immediately obtain the following corollary from Theorem \ref{dlA1}.
\begin{cor}\label{tlA1}
	If $a\leq 1+\frac{d_vr}{d_u}$, then system \eqref{(8.15)} admits no co-invasion traveling wave. If $a>1+\frac{d_vr}{d_u}$, then system \eqref{(8.15)} admits a co-invasion traveling wave with speed $c$ if and only if $2\sqrt{d_vr}\leq c<2\sqrt{d_u(a-1)}$.
\end{cor}

\bibliographystyle{abbrv}
\bibliography{ref5}

\end{document}